\RequirePackage{fix-cm}
\newif\ifjournalformat
\IfFileExists{sn-jnl.cls}{\journalformattrue}{\journalformatfalse}
\ifjournalformat
  \documentclass[pdflatex,sn-mathphys-num]{sn-jnl}
\else
  \documentclass[10pt,a4paper]{article}
  \usepackage[margin=27mm,top=24mm,bottom=26mm]{geometry}
\fi
\usepackage{amsmath,amssymb,amsthm}
\ifcsname th@thmstyleone\endcsname\theoremstyle{thmstyleone}\else\theoremstyle{plain}\fi
\newtheorem{theorem}{Theorem}[section]
\newtheorem{lemma}[theorem]{Lemma}
\newtheorem{corollary}[theorem]{Corollary}
\newtheorem{proposition}[theorem]{Proposition}
\ifcsname th@thmstyletwo\endcsname\theoremstyle{thmstyletwo}\else\theoremstyle{definition}\fi

\newcommand{\R}{\mathbb{R}}
\newcommand{\Sphere}{\mathbb{S}}
\newcommand{\Disk}{\mathbb{D}}
\newcommand{\Int}{\operatorname{int}}
\newcommand{\Lie}{\mathcal L}

\newcommand{\typ}{\mathcal S}

\DeclareMathOperator{\Rea}{Re}
\newtheorem{remark}[theorem]{Remark}
\newcommand{\C}{\mathbb C}
\newcommand{\T}{\mathbb T}

\newcommand{\Ran}{\mathbb R_{\rm an,\exp}}
\newcommand{\A}{\mathcal A}
\newcommand{\B}{\mathcal B}
\newcommand{\eps}{\varepsilon}
\newcommand{\dd}{\,\mathrm d}

\newcommand{\tr}{\operatorname{tr}}
\newcommand{\diag}{\operatorname{diag}}
\newcommand{\av}[1]{\langle #1\rangle}

\ifjournalformat\else
  \usepackage[hidelinks]{hyperref}
\fi
\hypersetup{bookmarksdepth=2,linkcolor=black,citecolor=black}
\makeatletter
\newcommand{\papercontents}{%
  \ifjournalformat\clearpage\else\vspace{2ex}\fi
  \begingroup
  \small
  \renewcommand*{\l@section}[2]{%
    \vskip 3pt plus .2pt
    \@dottedtocline{1}{0pt}{2em}{##1}{##2}}%
  \tableofcontents
  \endgroup
  \ifjournalformat\par\medskip\else\clearpage\fi}
\makeatother
\allowdisplaybreaks[1]
\newcommand{\paperabstract}{%
We ask when an attracting equilibrium admits a Lyapunov
function with prescribed differentiability and definability.
For an analytic planar sink with a characteristic orbit, or a
five-dimensional analytic sink with two incommensurable oscillatory
modes, one contracting direction and an isolated formal action zero,
a power bound on maximal excursion is equivalent to the existence
of strict semialgebraic functions of every prescribed finite
differentiability class. We prove this criterion by resolving
the planar or action dynamics. For a focus admitting a regular
weighted polar reduction, finitely many coefficients of the
inverse angular transfer give an exact test in a fixed o-minimal
structure. The minimum degree of a planar polynomial sink without
a continuous semialgebraic weak Lyapunov function is three.
We also give finite-order damping tests, study neutral tori and
formal common branches, and construct cubic and quartic sinks
in five dimensions for which even exponentially bounded structures
do not suffice.}
\newcommand{\paperkeywords}{Converse Lyapunov theorem, semialgebraic function, planar focus, double Hopf point, invariant torus, maximal excursion}

\begin{document}
\ifjournalformat
\title[Converse Lyapunov theorems for foci and two modes]{Converse Lyapunov Theorems for Planar Singularities and Two Oscillatory Modes}

\author*[1]{\fnm{Magomedyusuf V.} \sur{Gasanov}}
\email{gasanovmv@mgsu.ru}

\affil*[1]{\orgdiv{Department of Higher Mathematics},
  \orgname{Moscow State University of Civil Engineering (National Research University)},
  \orgaddress{\street{26 Yaroslavskoye Shosse}, \city{Moscow}, \postcode{129337},
  \country{Russia}}}
\abstract{\paperabstract}
\maketitle
\else
\title{Converse Lyapunov Theorems for Planar Singularities and Two Oscillatory Modes}
\author{Magomedyusuf V. Gasanov\\[4pt]
\small Department of Higher Mathematics\\
\small Moscow State University of Civil Engineering (National Research University)\\
\small 26 Yaroslavskoye Shosse, Moscow 129337, Russia\\
\small gasanovmv@mgsu.ru}
\date{}
\maketitle
\begin{abstract}
\paperabstract\par\medskip
\end{abstract}
\fi
\raggedbottom

\section{Introduction}\label{intro:converse}

A stable equilibrium can admit a smooth strict Lyapunov function
while admitting no polynomial or analytic one. The converse problem
therefore depends on the class of functions in which it is posed.
For polynomial differential equations one particularly natural
question is whether rational functions suffice locally
\cite{AEK}. Related obstructions and positive results appear in
\cite{BR,AKP,LF,AEKH}. We study two properties of a flow that can
force a negative answer. One is the distance an orbit can travel
away from the equilibrium before returning. The other is the
change in radius during a fraction of a turn, which can carry
information absent from the full return map.

\paragraph{Excursion.}
Let $\Phi_t$ be the flow at a sink, that is, an asymptotically
stable equilibrium, which we place at zero. For small $\delta>0$
consider
\[
  \mathcal E_f(\delta)=\sup\{|\Phi_t(p)|: |p|\le\delta,\ t\ge0\}.
\]
Stability says this quantity tends to zero. A continuous semialgebraic
weak Lyapunov function forces a power bound. Indeed, its positive
minimum and maximum on spheres have leading powers at zero.
Comparison of the initial value with the minimum at a first exit
gives the bound. The converse is more delicate. An orbit that
turns through a large angle can impose conditions on a weak
function even if its maximal excursion is comparable with its
initial radius.

We first analyze a double Hopf spectrum in dimension five. The
quintic sign in Theorem~\ref{thm:twomode} gives a polynomial
certificate of degree at most six in the dissipative case, instability in the opposite
case, and realizations of both behaviors in the degenerate case.
Theorem~\ref{thm:allorders} replaces that sign by the first nonzero
radial coefficient. These results test stability itself.
When stability is known we can also seek a transverse disk by
controlling the motion near neutral tori
(Theorems~\ref{t:th:patch} and~\ref{t:th:dh}).
Theorem~\ref{t:th:zerolinear} includes an example of a spectral
regime with no contracting eigenvalue.

\paragraph{Quantitative converses.}
For an analytic sink with two incommensurable modes and one
contracting direction, mixed formal tori affect the construction
of Lyapunov functions. We give transverse graph
estimates for neutral tori and a reduction of the action plane
that keeps common factors. A trace condition distinguishes common
branches on which a contracting or expanding graph can be used.
We quantify the remaining algebraic degeneracy in jet space and
exclude a fixed Diophantine frequency ratio on a nilpotent branch
(Theorems~\ref{f:size} and~\ref{f:kam}).

With an isolated formal action zero the same resolution gives
a quantitative converse. A power bound on the largest excursion
is necessary and sufficient for strict semialgebraic certificates
of every prescribed finite regularity. The analogous planar result
holds in the presence of a characteristic trajectory
(Theorems~\ref{f:dicho} and~\ref{f:planarthm}). Explicit
integer-coefficient examples distinguish a power bound from a
logarithmic one. In particular, even an invertible linearization
with semisimple $1:1$ resonance and a standard marked section
permits logarithmic excursions. In this example the whole positive
saturation of each sufficiently small ball is globally subanalytically
homeomorphic to a closed ball (Corollary~\ref{add:separation}).
The cubic and quartic fields of
Theorem~\ref{t:th:poly} give a stronger obstruction for exponentially
bounded structures, even under a local bi-Lipschitz change of chart.

\paragraph{Angular transport.}
For a planar focus with a regular weighted polar reduction a
return map determines the stability type. To determine the
regularity of a certificate in the original coordinates we retain
the transfer from the initial ray to each intermediate direction.
When the return displacement has order $m$, the inverse transfer
through degree $m-1$ gives necessary and sufficient conditions
for a continuous weak certificate in any prescribed o-minimal
expansion (Theorem~\ref{thm:finite-transport}). The same conditions
suffice for strict certificates of each prescribed finite class.
Theorem~\ref{thm:nil-obstruction} gives nilpotent examples with
arbitrarily long matching jets and identical leading return
displacement for which the answer differs.

There is also a sharp boundary in the ordinary degree of the planar field. Every planar sink of degree at most two admits a local strict polynomial certificate. An integer cubic already precludes every continuous semialgebraic weak certificate, hence every local rational Lyapunov function in the sense of \cite{AEK} (Theorem~\ref{thm:min-degree}). The proof of the lower bound deals separately with a weak focus, a simple zero eigenvalue and a nilpotent linear part. A quintic example with zero linearization gives additional information about the restricted exponential and about perturbations of its five-dimensional extensions through a fixed five-jet.

\paragraph{Reading guide.}
Section~\ref{subsec:two-modes} starts with finite jets.
Sections~\ref{t:sec:geometry} and~\ref{t:sec:hopf} construct
transverse disks and invariant graphs. The resolution in
Section~\ref{add:actions} is used both in the branch tests of
Sections~\ref{add:finite} and~\ref{f:freq} and in the power
criterion in Section~\ref{f:lyap}. The latter does not require
the arithmetic hypothesis of Section~\ref{f:freq}.
Sections~\ref{f:planar} and~\ref{sec:example} address the planar
problem. Readers interested only in the finite angular test or
the minimum degree can go directly to Section~\ref{sec:example}.
Section~\ref{t:sec:low} gives the stronger five-dimensional
obstructions. Appendix~\ref{sec:periodic} concerns a prescribed
periodic motion.

\subsection{Conventions and geometric consequences}\label{bg:inputs}
Definability allows real parameters in an o-minimal expansion
of the ordered real field \cite{vdD}. We write $\R_{\rm an}$ for
the restricted analytic structure and $\Ran$ for its expansion
by the full exponential. A weak Lyapunov function is positive
definite and nonincreasing on forward solution segments in its
domain. For a strict $C^1$ function we require $dV(f)<0$ away
from the equilibrium. Prescribing each finite $k$ permits a
different function for each $k$. We use $\mathcal G^{>1}$ for
the intersection of the Gevrey classes of all orders $\sigma>1$,
with derivative bounds $CH^j(j!)^\sigma$ of order $j$ on a small
ball and constants allowed to depend on $\sigma$.

We spell out the passage from a Lyapunov estimate to a geometric
conclusion. A trapping domain is a compact neighborhood in the basin
with strictly inward boundary. Write $\typ(f)$ for the diffeomorphism
type of a smooth trapping boundary. Property $(\mathrm L)_f$ denotes
a homeomorphism of a positively invariant open neighborhood onto the open unit
ball, a smooth diffeomorphism off zero, satisfying
\begin{equation}\label{bg:linear}
 h(0)=0,\qquad h(\Phi_t(p))=e^{-t}h(p)\quad(t\ge0).
\end{equation}
We use $s$ for the real dimension of the stable spectral subspace.
For $s=1$ in dimension five, the marked pair consists of a transverse
section and its intersection with a specified local $C^r$ center
manifold, $r\ge3$. The standard pair is a four-sphere with its equator.

\begin{lemma}[From a transverse disk to a conjugacy]\label{bg:lift}
Let a smooth sink have a $C^1$ trapping domain diffeomorphic in class
$C^1$ to the closed disk. Then $(\mathrm L)_f$ holds. For an analytic
field the conjugacy and its inverse may be taken analytic off zero.
In dimension five with $s=1$, a standard $C^1$ trapping disk in the
coordinates of a chosen center graph suffices for both conclusions.
It also gives a standard marked pair and a conjugacy carrying the
chosen graph to the coordinate hyperplane, of class $C^r$ off zero.
The analytic and marked conjugacies may be different.
\end{lemma}

\begin{proof}
A compact $C^1$ transverse disk can be smoothed in a boundary collar.
For instance approximate a $C^1$ defining function with nonvanishing
boundary differential in $C^1$ there. Along a smooth field uniformly
transverse to the old boundary the new zero set is a unique small
$C^1$ graph by the implicit function theorem and compactness.
Translation by the graph height with a collar cutoff identifies
the two sides, and the inward inequality persists. A $C^1$
diffeomorphism between the resulting smooth compact manifolds
can be smoothed \cite[Ch.~2]{HirDT}. Equivalently one can approximate
the original closed-disk embedding directly in $C^1$. For analytic
$f$, take that approximation polynomial on the disk by extending
the embedding to a box and using polynomial approximation with
first derivatives. Embedding and strict transversality are open
conditions.

On the boundary $S$ of the resulting domain choose a spherical
parametrization $\psi:S\to\Sphere^{n-1}$, analytic in the polynomial
case by inverting the boundary embedding. Each nonzero interior
point has a unique representation $\Phi_t(q)$ with $q\in S$, $t>0$.
Indeed attraction is uniform on the compact domain by stability
and a finite cover by sets with fixed entry times. An orbit remaining
there for all negative times would belong to every forward image
of the domain, hence would be zero. Inwardness prevents a repeated
crossing. Now set $h(\Phi_t(q))=e^{-t}\psi(q)$ as in \cite{KS}.
The hitting time and initial point have the asserted regularity by
transversality. Uniform attraction for large $t$ and compactness of
bounded time strips give continuity at zero in both directions.
For two nested trapping domains, normalizing the travel time between
boundaries gives a product collar. Comparing with a common smaller
domain gives independence of the boundary type. Such a smaller domain
can also be obtained by a sufficiently long forward flow of one of
the domains.

For the last assertions write $v$ for displacement from the center
graph. In the straightened coordinates
$\dot u=g(u)+O(|v|)$ and $\dot v=(-\lambda+o(1))v$,
$\lambda>0$, by invariance and spectral splitting. On a small
smoothed central disk take a smooth diffeomorphism $\xi$ to the unit
disk sending zero to zero, and set $a(u)=|\xi(u)|^2$. There are
$\epsilon,c>0$ with $\dot a<-c$ for $1-\epsilon\le a\le1$ and
$|v|\le\delta$ once $\delta$ is small. On the whole product let
$|\dot a|\le M$ and $\dot v/v\le-\lambda/2$ for $v\ne0$. Use the
level
\[
             a(u)+(v/\delta)^{2N}=1,
             \qquad N\lambda\epsilon>M .
\]
On the collar the first summand decreases and the second cannot
increase. On the rest of the level the second contributes at most
$-N\lambda\epsilon$. The level in $(\xi,v/\delta)$ is a smooth
radial graph by strict radial differentiation, with equator $v=0$.
It bounds a standard disk, as is seen by interpolating its radial
function to a constant in an annulus and extending the isotopy.
In physical coordinates this is a $C^r$ section. Use it without
smoothing for the marked assertion, since uniqueness preserves
membership in the graph up to the boundary hit. Apply the first
part separately to obtain the unmarked conclusion.
\end{proof}

We will also use a simple radial test. Suppose a $C^1$ positive
definite function $V$ is nonincreasing at a sink and has positive
derivative along the dilation field $\sum_i d_i x_i\partial_{x_i}$
off zero, where $d_i>0$. Each sufficiently small level in a local
sublevel is a $C^1$ graph over a sphere along these dilations.
The graph bounds a disk by the same annular isotopy. If the level
has flow tangencies, choose a compact band about it, disjoint
from zero, and $T$ so large that $V(\Phi_T(x))<V(x)$ uniformly
there. On a neighborhood of the band put
\[
   V_\epsilon(x)=V(x)+\epsilon\int_0^T V(\Phi_t(x))\,dt .
\]
For $\epsilon>0$ the derivative along $f$ is strictly negative on
the band by the endpoint identity. For small $\epsilon$ the radial
derivative stays positive and the perturbed level stays between the
two original levels by $C^1$ convergence. It therefore supplies the
disk required by Lemma~\ref{bg:lift}. Only a single compact band is
used. No definability of the integral is needed.

\section{Two oscillatory modes on the boundary of cubic stability}\label{subsec:two-modes}

Consider a smooth five-dimensional field with an equilibrium at zero and simple spectrum
\[
 -\lambda,\quad \pm i\omega_1,\quad\pm i\omega_2,\qquad
 \lambda,\omega_1,\omega_2>0 .
\]
Assume finite-order nonresonance: $k_1\omega_1+k_2\omega_2\ne0$ for every $k\in\mathbb Z^2$ with $0<|k_1|+|k_2|\le6$. This holds for irrational frequency ratio and also for a ratio $p/q$ in lowest terms with $p+q>6$. The center has real dimension four. We use the time-preserving finite normal form for a nonresonant double Hopf point. Formulas for the cubic and quintic coefficients in terms of the original field are given in \cite{KuzDH}. For bifurcation diagrams in degenerate double Hopf unfoldings see \cite{MSR}. Here the parameters are fixed at the critical spectrum. We ask when the five-jet forces a strict Lyapunov function and a standard central trapping domain for every choice of higher terms.

Write $z=(z_1,z_2)\in\mathbb C^2$ for the center coordinates and $w\in\R$ for the stable coordinate. Set $x=|z_1|^2$, $y=|z_2|^2$, $R=(x+y+w^2)^{1/2}$. Through order five the full system has the form
\begin{equation}\label{eq:twomode-nf}
\begin{aligned}
 \dot z_1&=z_1\big[i\Theta_1(x,y)-a x-b y-P_1(x,y)\big]+O(R^6),\\
 \dot z_2&=z_2\big[i\Theta_2(x,y)-c x-d y-P_2(x,y)\big]+O(R^6),\\
 \dot w&=w[-\lambda+B(x,y)]+O(R^6).
\end{aligned}
\end{equation}
Here $a,b,c,d$ are real, $P_1,P_2$ are real homogeneous quadratics in the actions $(x,y)$, and $\Theta_j,B$ are real polynomials of degree at most two with $\Theta_j(0)=\omega_j$ and $B(0)=0$. The remainders may depend on all five variables. To see the form of the jet, a monomial $z^\alpha\bar z^\beta w^l$ in the $j$th center equation can be resonant only for $l=0$ by its real frequency part. The imaginary part then gives $(\alpha-\beta-e_j)\cdot\omega=0$, and $|\alpha-\beta-e_j|_1\le6$ gives $\alpha-\beta=e_j$. In the stable equation resonance requires $l=1$ and $\alpha=\beta$. Solving the homological equations through degree five removes all other terms. Taking the degree-five Taylor polynomial of the forward normalizing coordinate map preserves its invertible linear part and the transformed five-jet. Thus the forward map $\Psi$ from the original variables to $(z,w)$ may be chosen polynomial of degree at most five.

For comparison, the cubic contribution to the derivative of $p x+q y$, $p,q>0$, is $-2[pa x^2+(pb+qc)xy+qd y^2]$. If $a,d>0$ and $pb+qc>-2\sqrt{pqad}$, the bracket has a positive minimum on $x+y=1$, $x,y\ge0$. Then $p x+q y+w^2$ is a strict local Lyapunov function. The quintic terms contribute $O((x+y)^3)$ to its derivative, the full remainder contributes $O(R^7)$, and the stable linear term gives $-2\lambda w^2$. We treat the following boundary of this criterion, where the cubic dissipation vanishes on an interior ray.
\begin{equation}\label{eq:twomode-boundary}
 a,d>0,\qquad b,c<0,\qquad ad=bc .
\end{equation}
Put
\[
 \begin{gathered}
 q=b/c,\qquad \ell=-c/a,\qquad E=x+qy,\qquad h=ax+by,\\
 H(x,y)=xP_1(x,y)+qyP_2(x,y).
 \end{gathered}
\]
Here $q,\ell>0$, and $cx+dy=-\ell h$. The line $h=0$ meets the action segment $E=1$, $x,y\ge0$, in the single point
\begin{equation}\label{eq:twomode-k}
 (x_*,y_*)=\frac{(-b,a)}{aq-b},\qquad \kappa=H(x_*,y_*).
\end{equation}

\begin{theorem}[Quintic criterion for two oscillatory modes]\label{thm:twomode}
Assume \eqref{eq:twomode-nf} and \eqref{eq:twomode-boundary}.
\begin{enumerate}
\item If $\kappa>0$, the origin is asymptotically stable. In the original variables it admits a strict polynomial Lyapunov function of degree at most six with positive definite Hessian at zero. The central trapping domain is diffeomorphic to $\Disk^4$, and the full trapping boundary is diffeomorphic to $\Sphere^4$. For each distinguished $C^r$ center manifold as in Section~\ref{bg:inputs}, the conjugacy can carry it to the coordinate hyperplane in class $C^r$ off zero. For analytic $f$, the ordinary conjugacy can be chosen real analytic off zero by Lemma~\ref{bg:lift}.
\item If $\kappa<0$, the equilibrium is Lyapunov unstable for every smooth remainder in \eqref{eq:twomode-nf}.
\item If $\kappa=0$, each fixed normalized five-jet satisfying these hypotheses has polynomial realizations with opposite stability behavior. One is an asymptotically stable equilibrium with a standard central domain and the other is unstable. They may be chosen to differ only in degree seven.
\end{enumerate}
\end{theorem}

\begin{proof}
In the center equations the cubic contribution to $\dot E$ is $-2(x-q\ell y)h=-2h^2/a$. If $\kappa>0$, homogeneity and compactness yield constants $\gamma,\delta>0$ such that
\begin{equation}\label{eq:twomode-coercive}
 h^2/a+H(x,y)\ \ge\ \gamma(h^2+E^3)
 \qquad (x,y\ge0,\ E\le\delta).
\end{equation}
Indeed, on the segment $E=1$ choose a neighborhood of $(x_*,y_*)$ where $H>\kappa/2$. After scaling, $H\ge(\kappa/2)E^3$ in that cone. On its complement $|h|\ge c_0 E$ and $|H|\le C_0 E^3$, so shrinking $\delta$ absorbs $|H|$ into $h^2/(2a)$ and also controls $E^3$ by $h^2$.

For the full normal form take $L=E+w^2$. Its derivative equals
\[
 -2h^2/a-2H-2\lambda w^2+2B(x,y)w^2+O(R^7).
\]
Since $E\asymp |z|^2$, one has $R^7=o(E^3+w^2)$. Thus $\dot L\le-\gamma_1(h^2+E^3+w^2)$ near zero, for some $\gamma_1>0$. For $\widetilde L=L\circ\Psi$ in the original coordinates, equivalence of norms gives $-\Lie_f\widetilde L(X)\ge c|X|^6$. Set $P=T_6\widetilde L$. Since $f(X)=O(|X|)$ and $\nabla(\widetilde L-P)=O(|X|^6)$, the error in the derivative is $O(|X|^7)$. Thus $P$ is strict and has positive definite Hessian. Its sublevels give stability and strict descent gives attraction. In the normal coordinates a chosen $C^r$ center graph has equation $w=\eta(z)$ with $\eta=O(|z|^2)$, $D\eta=O(|z|)$. On that graph the radial derivative of $E+\eta^2$ in the direction $z$ is $2E+O(|z|^4)>0$ away from zero. Each small boundary is therefore a positive $C^r$ radial graph. Interpolation with a concentric round sphere through positive radial graphs is a $C^r$ isotopy in an annulus. Extending it in a collar and fixing a smaller ball identifies the sublevel with a $C^r$ disk. The smoothing and lifting steps of Lemma~\ref{bg:lift} give a smooth central trapping disk and the asserted full and marked section types.

For the instability assertion restrict to a local center graph. The remainder in each center equation is $O(|z|^6)$. Uniformly in the phases the action equations give
\begin{equation}\label{eq:twomode-strip}
 \dot E=-2h^2/a-2H+O(E^{7/2}),\qquad
 \dot h=-2(ax-b\ell y)h+O(E^3).
\end{equation}
In particular $ax-b\ell y\ge mE$ for some $m>0$. We claim that for a sufficiently large fixed $K$ the strip $|h|\le K E^2$ is forward invariant until $E$ reaches a fixed sufficiently small outer value. On either side $h=\pm K E^2$, $\dot E=O_K(E^3)$. If the error in the second equation of \eqref{eq:twomode-strip} is bounded by $C E^3$, the outward derivative satisfies
\[
 \frac{d}{dt}(\pm h-K E^2)\le(-2mK+C)E^3+O_K(E^4).
\]
Choose $K$ first and then the outer value of $E$. The strict negative sign on both sides proves the claim. Within this strip $(x/E,y/E)=(x_*,y_*)+O_K(E)$, hence $H=\kappa E^3+O_K(E^4)$. If $\kappa<0$, \eqref{eq:twomode-strip} gives $\dot E\ge|\kappa|E^3$ after shrinking the strip's outer value. Initial points on $h=0$ exist with arbitrarily small $E>0$. They reach that same outer value in finite time by integration of the scalar inequality. Instability on the invariant center graph gives instability of the full field.

Finally fix any normalized five-jet with $\kappa=0$ and take its exact polynomial truncation in \eqref{eq:twomode-nf}. Add either $-L_0 E^3 z_j$ or $+L_0 E^3 z_j$ in each of the two center equations, with $L_0>0$. These additions have degree seven, preserve the plane $w=0$, and contribute $\mp 2L_0E^4$ to $\dot E$ (negative for the damping choice). Since the homogeneous polynomial $H$ vanishes on the ray $h=0$, it is divisible by $h$. In particular $|H|\le C_1|h|E^2$ on the positive quadrant. The inequality $2C_1|h|E^2\le h^2/a+a C_1^2 E^4$ shows that the damping choice gives $\dot E\le-h^2/a-(2L_0-a C_1^2)E^4$. Adding $w^2$ again gives strict descent and the standard disk conclusion.

For the opposite choice, the strip argument still applies with the same choice of $K$ independent of $L_0$. Indeed the new term in $\dot h$ is $2L_0 E^3h$, of order $O_{K,L_0}(E^5)$ on the sides, and the extra contribution to $2KE\dot E$ has the same order. Only the outer radius needs to decrease after $L_0$ is chosen. Throughout the strip on $w=0$,
\[
 \dot E\ge(2L_0-2K^2/a-2C_1K)E^4 .
\]
Choosing $L_0$ large enough for both constructions proves instability by finite exit as above and completes the proof.
\end{proof}

For example, take $a=d=1$, $b=c=-1$, $P_1=(x+y)^2$ and $P_2=(2\nu-1)(x+y)^2$. Then $h=x-y$, $E=x+y$, $(x_*,y_*)=(1/2,1/2)$ and $\kappa=\nu$. At $\nu=0$ the two quintic polynomials are both nonzero, but their contributions to $\dot E$ cancel on the equal-amplitude ray. The last part of Theorem~\ref{thm:twomode} applies even with these quintic coefficients fixed.

\subsection{The first nonzero radial coefficient at arbitrary finite order}\label{subsec:two-all}
Keep the spectrum and the cubic boundary \eqref{eq:twomode-boundary}. Fix an integer $k\ge2$ and impose nonresonance for $0<|j_1|+|j_2|\le2k+2$. Normalize through degree $2k+1$ by the same real-part and frequency test as in \eqref{eq:twomode-nf}. The truncated center equations have real amplitude terms $-z_j F_j(x,y)$ with $F_j$ polynomials of action degree at most $k$, vanishing at zero. Their linear action terms are $h$ and $-\ell h$, respectively. Higher terms in the smooth field can break both rotations. Finite normal forms and hypernormal forms for double Hopf singularities are developed in \cite{KuzDH,GHS}. We use a scalar nullcline of the truncated action equations to decide stability of the original field.

Write $u=h/E$ for $E>0$. The linear change $(x,y)\mapsto(E,h)$ is invertible. Define $X(u)=x/E$, $Y(u)=y/E$, so that
\[
  X+qY=1,\quad aX+bY=u,\qquad b/q\le u\le a .
\]
In the following formulas put $f_j(E,u)=F_j(EX,EY)/E$, with its polynomial extension to $E=0$. Define
\begin{align}
 A(E,u)&=X f_1+qY f_2, &
 B(E,u)&=aX f_1+bY f_2-uA . \label{eq:AB-null}
\end{align}
For the truncation, $\dot E=-2E^2A$ and $\dot u=-2EB$. Also
\[
 A(0,u)=u^2/a,\qquad
 B(0,u)=(aX-b\ell Y)u-u^3/a,\qquad B_u(0,0)>0.
\]
There is a unique analytic germ $\psi(0)=0$ solving $B(E,\psi(E))=0$. Put $\alpha(E)=A(E,\psi(E))$. This nullcline is defined by the direction equation. The proof below allows trajectories to move across it.

\begin{theorem}[Finite-order stability test]\label{thm:allorders}
If $\alpha(E)=d_m E^m+O(E^{m+1})$, $d_m\ne0$, $1\le m\le k-1$, then the following conclusions hold for every smooth field with the specified normalized jet.
\begin{enumerate}
\item For $d_m>0$ the origin is a sink and has a strict polynomial Lyapunov function of degree at most $2m+4$ with positive definite Hessian in the original coordinates. The full trapping section is $\Sphere^4$, and each distinguished center manifold admits the conjugacy of Section~\ref{bg:inputs}. In center graph coordinates the restricted Lyapunov function has exactly one inverse image of every sufficiently small gradient value on a sufficiently small fixed trapping sublevel.
\item For $d_m<0$ the origin is Lyapunov unstable.
\end{enumerate}
The test uses only the jet through degree $2m+3$ provided the normalization is taken consistently through that order.
\end{theorem}

\begin{proof}
Coefficients of $A$ and $B$ through $E^m$ involve only action terms through degree $m+1$. The implicit equation determines the Taylor coefficients of $\psi$ by successive division by $B_u(0,0)$. Thus it suffices to take $k=m+1$.

For the positive sign, form an analytic function of the actions by setting
\[
  p(E)=\left.-\frac{A_u}{B_u-E\psi' A_u}\right|_{u=\psi(E)},\qquad
  U=E+p(E)\,[h-E\psi(E)] .
\]
The denominator is positive at zero and $p=O(E)$. For the truncation $\dot U=-2E^2 D$, where, with $v=u-\psi(E)$,
\[
 D=\{1-Ep\psi'+(p+Ep')v\}A+pB .
\]
At $u=\psi(E)$ this function has value $(1-Ep\psi')\alpha$ and $u$-derivative $(p+Ep')\alpha$. The terms involving $A_u$ and $B_u$ cancel by the choice of $p$. Uniformly on the compact direction interval, $D_{uu}=2/a+O(E)$, since $D(0,u)=u^2/a$. Taylor's inequality in $u$ and absorption of the linear term now give
\[
        D\ge c_1\big[(u-\psi(E))^2+E^m\big]
\]
for some $c_1>0$. In particular this estimate applies up to both coordinate axes. Truncate $U$, as a function of $x,y$, at total action degree $k$. The omitted gradient in the actions is $O(E^k)$, and the truncated action velocities are $O(E^2)$, so the error in the derivative is $O(E^{k+2})$. Denote the resulting polynomial by $U_k$.

In the full normal coordinates take $U_k+w^2$. Its Hessian is positive definite, and the stable equation contributes $-2\lambda w^2+O(Ew^2)$ apart from the Taylor remainder. All degree-$2k+2$ field remainders contribute $O(R^{2k+3})=o(E^{m+2}+w^2)$ to the derivative. This gives strict descent, hence asymptotic stability. The polynomial forward normalizing map preserves strict descent on pullback and the Hessian remains positive definite. In the original variables $X$, the margin $E^{m+2}+w^2\ge c|X|^{2m+4}$ on a small ball survives the local coordinate change. The Taylor polynomial through degree $2m+4$ keeps the positive Hessian, and truncation changes the Lie derivative by $O(|X|^{2m+5})$ since $f(X)=O(|X|)$. This proves the asserted upper bound. On a $C^r$ center graph the restriction has positive definite Hessian at zero, hence is strictly convex in a small convex coordinate ball. Its gradient is injective there and is a local diffeomorphism at zero. This proves the fiber statement, including nondegeneracy of the inverse images. The Morse lemma or the radial graph argument in Theorem~\ref{thm:twomode} gives the central disk for every such graph. Lemma~\ref{bg:lift} supplies the marked time-preserving conjugacy.

For the negative sign restrict to an invariant center graph. Uniformly in the phases the discarded terms contribute $O(E^{k+3/2})$ to $\dot E,\dot h$. Thus
\[
  \dot E=-2E^2[A+O(E^{m+1/2})],\qquad
  \dot u=-2E[B+O(E^{m+1/2})].
\]
In the tube $|v|\le E^m$, one has $A=\alpha+O(E^{m+1}+E^{2m})$, because $A_u(E,\psi)=O(E)$. On its two faces $B=B_u(0,0)v+O(E|v|+v^2)$. In the derivative of $\pm v-E^m$, divided by $2E$, the terms from moving the center and width are $O(E^{m+1}+E^{2m})$. The leading term on either face is $-B_u(0,0)E^m$, which dominates the phase-dependent remainder. The tube is therefore forward invariant up to a fixed small outer level. Inside it $\dot E\ge |d_m| E^{m+2}$ upon shrinking that level. Points on $v=0$ at arbitrarily small $E$ reach the fixed level in finite time. This proves instability.
\end{proof}

\paragraph{The seventh-order coefficient.}
Here $\alpha'(0)=\kappa$ from \eqref{eq:twomode-k}. When $\kappa=0$, use the degree-seven normal form and set $s_1=-B_E(0,0)/B_u(0,0)$. The coefficient deciding the two signs at the next order is
\begin{equation}\label{eq:septic-dec}
 d_2=\tfrac12 A_{EE}(0,0)+s_1 A_{Eu}(0,0)+s_1^2/a .
\end{equation}
This follows by differentiating $A(E,\psi(E))$ twice and using $A_u(0,0)=0$. In particular the quintic coefficients can shift the stability threshold of the septic term.

For an explicit family take $a=d=1$, $b=c=-1$, $E=x+y$, $h=x-y$, and
\[
 F_1=h+E^2+\gamma Eh+\sigma E^3,\qquad
 F_2=-h-E^2+\gamma Eh+\sigma E^3 .
\]
Use any frequencies satisfying nonresonance through order eight and the stable term $-\lambda w$. Direct substitution gives
\[
 B=(1-u^2)(u+E),\quad A=u^2+(1+\gamma)Eu+\sigma E^2,\quad
 \psi=-E,\quad \alpha=(\sigma-\gamma)E^2 .
\]
For instance, terms $\xi(\operatorname{Re}z_2)^8$ in $\dot z_1$ and $\xi(\operatorname{Re}z_1)^8$ in $\dot w$, $\xi\ne0$, break the displayed independent rotations and the invariance of $w=0$ in these coordinates. Every smooth perturbation preserving the seven-jet is attracting for $\sigma>\gamma$ and unstable for $\sigma<\gamma$. At $\sigma=\gamma$ the unperturbed polynomial field on $w=0$ has invariant two-tori accumulating at zero. Adding $+\beta E^4$ to both $F_j$ leaves $B$ fixed and adds $\beta E^3$ to $\alpha$. Thus either sign can occur at degree nine with the same seven-jet. Here the assertion for these exact polynomial models follows directly from their action equations, and stability under arbitrary perturbations preserving that nine-jet uses nonresonance through order ten.

\begin{corollary}[Analytic action systems]\label{cor:exact-actions}
Suppose the exact center equations have the indicated rotational form with analytic action coefficients and the stable coordinate is $\dot w=-\lambda w$, with center equations independent of $w$. Under \eqref{eq:twomode-boundary}, asymptotic stability is equivalent to positivity of $\alpha(E)$ for all sufficiently small $E>0$. If $\alpha<0$ there is instability. If $\alpha$ vanishes identically the origin is stable and arbitrarily small interior action pairs support invariant two-tori.
\end{corollary}
\begin{proof}
Analyticity gives the sign alternatives. For a finite leading order the action estimates above apply directly, with no frequency assumption needed in these exact coordinates. If $\alpha=0$, then $D$ and $D_u$ vanish on the nullcline and $D_{uu}$ stays uniformly positive. Thus $U+w^2$ is a positive definite weak Lyapunov function. For each small $E>0$ on $u=\psi(E)$ the two actions are positive and stationary. The phases evolve on their product of circles, precluding attraction.
\end{proof}

In the smooth category even the entire formal action series can miss the sign. Starting from the pure cubic pair $(h,-\ell h)$, add the same $\pm\exp(-1/E)$ to both $F_j$ for $E>0$, extended by zero at the origin. Both fields have identical Taylor series. For the plus sign $\dot E=-2h^2/a-2E\exp(-1/E)<0$. For the minus sign the ray $h=0$ is invariant and $\dot E=2E\exp(-1/E)>0$ there, giving finite exit from each nonzero initial radius to a fixed larger radius. This shows why analyticity enters the exhaustive sign alternative in Corollary~\ref{cor:exact-actions}.

\section{Transverse disks near neutral tori}\label{t:sec:geometry}
We now study when a single neutral torus can be included in a
strict trapping boundary. The argument also covers smooth germs
with vanishing formal radial terms, and in dimension five
it need not use any contracting eigenvalue. The estimates will
also be needed in the resolution of the action plane. We use
Lemma~\ref{bg:lift} to pass from the resulting disks to conjugacies.
Here $\T^2=(\R/2\pi\mathbb Z)^2$.

\subsection{Replacing a patch of a small sphere}
Write $R=|x|$, $\theta=x/R$. On a neighborhood of a two-torus in the
sphere of directions take coordinates $(\phi,v)\in\T^2\times B^k$,
$k=n-3\ge1$, with the torus at $v=0$. A fixed smooth angular chart of
this form suffices. We use $y=\log R$ and allow positive changes of
time on the punctured ball. The following statement also applies to an
ellipsoidal radius after a linear coordinate change.
It also works for a weighted radius with smooth product coordinates
off zero, provided each positive smooth radial graph bounds a standard
disk and the sublevels shrink to zero. This last assertion holds for
$R^2=|z_1|^{2k}+|z_2|^2$ on $\C^2$, $k$ a positive integer.
Indeed the dilations $(z_1,z_2)\mapsto(t^{1/k}z_1,tz_2)$ give the
product with the smooth level $R=1$. Every ordinary ray meets that
level transversely once. Interpolate any positive radial graph to a
constant in the dilation coordinates and extend the isotopy in a
compact annulus, fixing the origin.

\begin{theorem}[A transverse disk from a torus]\label{t:th:patch}
On a sufficiently negative end in $y$, suppose the field has a $C^1$
invariant graph $v=h(y,\phi)$, with $h,Dh\to0$ uniformly at that end.
Put $w=v-h$. Assume the following conditions.
\begin{enumerate}
\item In a fixed tube, $\frac{d}{dt}|w|^2<0$ whenever $w\ne0$.
\item On the graph the end $R=0$ is asymptotically stable, uniformly
in the angles. More precisely, every sufficiently negative half-cylinder
has a smaller half-cylinder whose trajectories stay in the former and
tend uniformly to $y=-\infty$ in the chosen time.
\item For every small $\delta>0$ there is a smooth correction
$U_\delta(y,\theta)$, bounded with bounded first derivatives on the
negative end and with $\partial_y U_\delta\to0$ uniformly, such that
$\dot y+\dot U_\delta<0$ at all sufficiently negative $y$ outside
$|v|<\delta$, including the region outside the chart.
\end{enumerate}
Then there are arbitrarily small standard strictly inward disks.
If the field in the original coordinates is smooth at zero with an
equilibrium there, that equilibrium is a sink. Conversely, for a sink
condition 2 holds in physical time whenever the graph is locally invariant
on the end. A changed clock can be used if it runs for infinite positive
time there.
\end{theorem}

\begin{proof}
\emph{A compact transverse surface on the graph.}
Far down the end fix a slice $y=b$. Take a smooth cutoff $\psi(y)$ equal
to one near $b$ and for $y\ge b$, and zero below $b-1$. Write $P_t$ for
the restricted flow. Decrease $b$ first so the entire forward flow of
$y\le b$ stays in the chart. Choose $T$ so $\psi(P_T p)=0$ for every
$p$ with $y\le b$, and set
\[
 V(p)=\int_0^T e^t\psi(P_t p)\dd t,\qquad
 \dot V=-V-\psi .
\]
This $C^1$ function vanishes on a lower half-cylinder by stability and
has positive minimum on $y=b$. Choose a positive level below that
minimum. Its sublevel $L$ in $y\le b$ has a compact transverse boundary
$S$, is positively invariant and contains a full lower end. A defining
function can be smoothed in a compact band preserving all these facts.
This makes $S$ smooth in the base $(y,\phi)$ even if its lift is only
$C^1$.

The flow gives $L\cong S\times[0,\infty)$. In fact, a backward orbit
remaining in $L$ for arbitrarily long times contradicts uniform forward
attraction from $L$. Compact time intervals in $L$ admit backward
continuation as long as the trajectory stays away from $y=-\infty$.
One may take the base velocity bounded on the end, as
in all applications. If necessary first slow the flow by a
smooth positive factor to make it bounded. Such a slowing preserves
uniform attraction by the uniform time bound on each compact band
and stability on the deeper end.
Every component meets the connected lower end, so $S$ is connected.

The inclusion $L\hookrightarrow\T^2\times(-\infty,b]$ induces an
isomorphism on $\pi_1$. Surjectivity follows from a low coordinate
torus. For injectivity, push a loop in $L$ into the lower end by a
common forward time. If the loop was null in the ambient cylinder, the
pushed loop is null in that end by the product structure. Thus $S$ is
a closed orientable surface with fundamental group $\mathbb Z^2$.
It is an incompressible torus in any compact cylinder extending past
it on both sides. By Waldhausen's product theorem
\cite[Proposition 3.1 and Corollary 3.2]{Wald}, the region between a
lower coordinate torus and $S$ is a product. We use the smooth version
via uniqueness of smoothing in dimension three \cite{Moise}. The
product can be prescribed in a lower collar by collar uniqueness.

\emph{Order of the choices.}
Fix $S$ first. Over the upper boundary $S$ the vector field still
points to the $L$ side for $|w|\le 3e$ for some sufficiently small
$e>0$, by compactness, holding $(y,\phi)$ fixed in this extension.
Work in a tube on which condition 1 holds and take $3e$ inside that tube.
Use condition 3 with $\delta=e/4$. For large negative $l$ take the
initial disk $y+U_\delta(y,\theta)\le l$ on this end, including zero.
This is a smooth radial disk by the positive $y$ derivative near the end.
Its boundary is strictly inward except possibly in $|v|<e/4$.
For $|w|\le 2e$ this lower boundary is a graph
$y=b_l(\phi,w)$ in the tube. Indeed the derivative with respect to $y$
of $y+U_\delta(y,\theta(\phi,h(y,\phi)+w))$ is $1+o(1)$ as $y\to-\infty$,
with $e$ and $U_\delta$ now fixed. All these graphs are far below $S$,
and $|h|<e/4$ near them. Hence the lower boundary is strictly inward
where $|w|\ge e$ and on its part outside the tube.

Between the lower graph and $S$, for $|w|\le2e$, take product coordinates
$(p,t,w)$, $p\in\T^2$, $0\le t\le1$, retaining $w$ as the last coordinate.
For clarity, choose a fixed intermediate slice below $S$ and above
all graphs. Use the preceding three-dimensional product above this slice,
and interpolate vertically from each lower graph to the slice below it.
The interpolation can be chosen with unit vertical speed near the slice
by integrating a positive speed with prescribed integral and constant
end values. The coordinates extend slightly beyond the end faces.
They are $C^1$, which suffices here. On $t=1$ we have $\dot t<0$;
on $t=0$ the same holds for $e\le|w|\le2e$.
Throughout $e\le|w|\le2e$ we have $(|w|)^{\cdot}<0$.

\emph{A smooth profile in product coordinates.}
Replace the patch $t=0$ by $t=\beta(|w|)$ with $\beta=1$ up to $e$,
$\beta=0$ from $2e$ on, and $\beta$ decreasing between. Near the end
faces $\dot t<0$ holds on the transition annulus by compactness.
In the remaining region $\gamma\le t\le1-\gamma$, choose $-\beta'$
larger than $\sup|\dot t|/\inf(-(|w|)^{\cdot})$ on the compact annulus.
This is possible by compressing a smooth decreasing step into a short
subinterval of $(e,2e)$, with strictly negative derivative at all
intermediate values. Then
\[
 \frac{d}{dt_{\rm flow}}\big(t-\beta(|w|)\big)
      =\dot t-\beta'(|w|)(|w|)^{\cdot}<0 .
\]
The family $t=\lambda\beta(|w|)$, $0\le\lambda\le1$, gives an isotopy
of the patch fixed near its rim. Explicitly it extends in a slightly
larger product collar by flowing in the $t$ direction with speed
$\beta(|w|)$ times a cutoff equal to one on $[0,1]$. Thus the new domain
is still a disk. Smooth it by the collar procedure above. All choices
can be made in an arbitrarily small punctured neighborhood except for
the interior core, which contains zero.

\emph{Attraction.}
The disks imply stability. Work inside one sufficiently small disk.
A trajectory staying outside a fixed small tube has strictly decreasing
$y+U_\delta$, with a uniform rate on each compact band, so it tends to
zero. Here choose the tube $|w|<e$ with $h$ small enough on the whole
disk that $|w|\ge e$ implies $|v|\ge e/4$. This is possible by taking
$S$ far down the end and using a fixed tube width for this attraction
argument, independent of the width used to build the disk. Take the
disk inside the range of condition 3 for this fixed width.
Once the trajectory enters the tube it stays there.
If it does not tend to zero, stability keeps it on a compact punctured
band. Strict normal decrease then puts its omega-limit set on the graph.
Positive invariance and condition 2 exclude such a nonempty compact
limit set. The argument is unchanged by time changes on compact bands.
\end{proof}

\begin{lemma}[Descent away from a torus]\label{t:le:outside}
Suppose in some positive clock on the punctured neighborhood
\[
 y'=a_0(\theta)+o(1),\qquad \theta'=Y_0(\theta)+o(1)
\]
uniformly as $y\to-\infty$, with smooth leading data.
If every invariant probability of $Y_0$ supported away from the torus
has strictly negative integral of $a_0$, then condition 3 of
Theorem~\ref{t:th:patch} holds.
\end{lemma}
\begin{proof}
Choose a nonnegative smooth $\chi$ positive near the torus and supported
in $|v|<\delta$. Some $C>0$ makes $\int(a_0-C\chi)\dd\mu<0$ for every
invariant probability. Otherwise a weak limit as $C\to\infty$ would
be supported on $\{\chi=0\}$ and have nonnegative $a_0$-average.
For $g=a_0-C\chi$ and the leading angular flow $\varphi_s$, some fixed
$T>0$ makes all length-$T$ averages of $g$ uniformly negative.
Otherwise empirical measures over increasingly long intervals have
an invariant limit contradicting the strict inequality. With
$U=T^{-1}\int_0^T(T-s)g\circ\varphi_s\dd s$,
$g+Y_0U$ is this average. Outside the chosen tube $g=a_0$, so the
uniform error can be absorbed there.
\end{proof}

\subsection{An invariant graph with a vanishing contraction rate}\label{t:sec:graph}

The graph used below does not require solving an equation with
small divisors. We include the details because a time change singular
at the equilibrium could introduce an unbounded angular shear.

\begin{lemma}\label{t:le:graph}
Use $b=(y,\phi)\in\R\times\T^2$ and $v\in\R^k$. Consider
\[
 \dot b=\A(b,v),\qquad \dot v=\B(b,v).
\]
Assume that after extending the system from a negative end to the
entire cylinder, there is a bounded positive smooth function $m(y)$
and a fixed flat product metric for which, on $|v|\le d$, one has
\begin{align}
 &|\A_y^{\rm rad}|\le C m,\quad |\A|\le C,\qquad
     \|D_b\A\|+\|D_v\A\|\le\eps m, \label{t:eq:base}\\
 &\operatorname{sym}D_v\B\le-\lambda m I,\qquad
   \|D_b\B\|\le\eps m,\qquad
   |\B(b,0)|\le \tfrac12\lambda d m .\label{t:eq:normal}
\end{align}
Here $\A_y^{\rm rad}$ denotes the $y$ component, not a derivative,
$\lambda>0$, and $0<\eps<\lambda/20$. Assume $C^2$ coefficients with
$\|D^2\A\|+\|D^2\B\|\le C m$, and
$|\B(b,0)|/m(y)\to0$ uniformly at the negative end.
There is an invariant $C^1$ graph with $|h|\le d/2$, $\|Dh\|\le1$,
$h,Dh\to0$ uniformly at the negative end. In the tube
\[
  \tfrac12 (|v-h|^2)^{\cdot}\le-(\lambda-\eps)m |v-h|^2 .
\]
\end{lemma}

\begin{proof}
Flow the graph $v=0$ forward for time $t$ and denote its graph function
by $h_t$. The ball $|v|\le d/2$ is invariant by \eqref{t:eq:normal}.
While the image is graphical its slope $P=D_b h_t$ satisfies along
characteristics
\[
 P'=\B_b+\B_vP-P\A_b-P\A_vP .
\]
At $\|P\|=1$ the upper right derivative is at most
$(-\lambda+3\eps)m<0$, using the symmetric part in the target metric.
Equivalently the cone $|\delta v|\le|\delta b|$ is forward invariant
for variations. No nonzero tangent variation can project to zero.
Thus the base projection of the time-$t$ image, parametrized by initial
base points, is a local diffeomorphism. It is proper by bounded base
speed for finite time, and homotopic to the identity through the
projected maps. The resulting connected covering has one sheet by
surjectivity on $\pi_1$. This proves global graphicality for every $t$.

For $Q=D_b^2h_t$ differentiate the graph equation
$\partial_t h_t+Dh_t\,\A=\B$ twice. Put $J\xi=(\xi,P\xi)$ and
$L=\A_b+\A_vP$. Along characteristics one obtains
\begin{align*}
 Q'[\xi,\zeta]={}&(\B_v-P\A_v)Q[\xi,\zeta]
   -Q[L\xi,\zeta]-Q[\xi,L\zeta]\\
 &+(D^2\B-PD^2\A)[J\xi,J\zeta].
\end{align*}
Consequently $D^+\|Q\|\le-(\lambda-5\eps)m\|Q\|+C_1m$, giving a uniform
bound since $Q=0$ initially. These derivative equations also follow by
differentiating the finite-time characteristic maps twice, requiring
only two derivatives of the coefficients.

Finally $p=\partial_t h_t$ satisfies $p'=(\B_v-P\A_v)p$ along the
same characteristics and has bounded initial data $\B(b,0)$.
The accumulated clock $\int_0^t m(y(s))\dd s$ tends to infinity
uniformly for final base points on a compact set. Indeed a bounded
clock would keep $y$ in a fixed compact interval by \eqref{t:eq:base},
where $m$ has positive minimum. Thus $p\to0$ locally uniformly.
Take a sequence $t_j\to\infty$ with $h_{t_j}\to h$ in $C^1_{\rm loc}$
by the second derivative estimate. The graph equation passes to the
limit and gives $Dh\,\A=\B$.

Backward characteristics of this graph exist for all finite times by
bounded base velocity, and have infinite accumulated backward clock by
the same argument. In that clock, the estimate on $|h|$ over the last
$L$ units is
\[
 |h(b)|\le (d/2)e^{-\lambda L}
     +\lambda^{-1}\sup_{|y'-y|\le CL,\,\phi'}
                   |\B((y',\phi'),0)|/m(y').
\]
First send $y\to-\infty$ with $L$ fixed, then $L\to\infty$.
The inherited uniform Lipschitz bound on $Dh$ now implies $Dh\to0$
by difference quotients. Subtract the invariance equation at $h$
from the normal equation at $v$ and apply the mean value formula to get
the last inequality.
\end{proof}

\begin{corollary}[A useful normal form]\label{t:co:graph}
Suppose in the torus chart the equations have the form
\begin{align*}
 \dot y&=m(y)\,[F(v)+o(1)],\\
 \dot\phi&=\omega+m(y)\,[G(v)+o(1)],\\
 \dot v&=m(y)\,[B(v)+o(1)]
\end{align*}
where $m=e^{py}$, $p\ge0$, $F(0)=0$, $B(0)=0$ and $DB(0)$ is Hurwitz.
Errors tend to zero in $C^2$ in $(y,\phi,v)$ on a fixed tube.
Then the graph and transverse estimate of Lemma~\ref{t:le:graph} hold
on a sufficiently negative end.
\end{corollary}

\begin{proof}
Choose a constant normal metric making the symmetric part of $DB(0)$
strictly negative, by the Lyapunov matrix equation. Use base lengths
$\sigma|\delta y|$ and $\sigma^2|\delta\phi|$, with $\sigma>0$ small.
The base derivatives in $v$ are then small relative to $m$, as is
the derivative from $y$ to the angular velocities. The leading
$y$-to-$y$ term is $pF(v)$ and the leading base-to-normal term is
bounded by $p|B(v)|/\sigma$ after division by $m$. Shrink the tube
after fixing $\sigma$, then place the cutoff sufficiently far down
the end to control all the errors in these fixed metrics.
To extend, replace every occurrence of $y$ on the right, including
in $m$, by a smooth function $\xi(y)$ equal to $y$ below the cutoff,
constant one unit above it, with $0\le\xi'\le1$ and bounded second
derivative. Use $m(\xi(y))$ as clock. The estimates, including the
second derivative bounds, persist.
\end{proof}

\section{Neutral graphs in the double Hopf problem}\label{t:sec:hopf}
We determine which conclusions follow directly from the specified
damping terms. This permits smooth remainders and, in the graph
criterion, allows attraction itself to be tested. The estimates
distinguish degeneracy of the jet from failure of a transverse
construction.

\subsection{The cubic boundary}
Assume $-\lambda,\pm i\omega_1,\pm i\omega_2$ with $\lambda,\omega_j>0$
and a cubic normal form on a sufficiently differentiable center graph
\begin{equation}\label{t:eq:dh}
\begin{split}
 \dot z_1&=z_1[i\omega_1+iL_1(x,y)-ax-by]+O(|z|^4),\\
 \dot z_2&=z_2[i\omega_2+iL_2(x,y)-cx-dy]+O(|z|^4),\qquad
 x=|z_1|^2,\quad y=|z_2|^2 .
\end{split}
\end{equation}
Here $L_j$ are real linear forms. In this section $y$ denotes an action.
Such a form follows by finite normalization if no nontrivial integer
relation has length at most four. The statement below only requires
the displayed jet. Remainders are Taylor remainders with differentiated
bounds. A smooth field allows a center graph of any prescribed finite
regularity \cite{KuzBook}. The proof works in full finite normal coordinates
and then restricts to any sufficiently differentiable center graph.

\begin{theorem}[Cubic boundary without a radial nondegeneracy assumption]
\label{t:th:dh}
Let the full smooth germ be a sink satisfying \eqref{t:eq:dh}.
If $ad\ne0$, its central trapping domain is a standard four-disk and
the full section is a standard four-sphere. In particular this holds on
\[
 a,d>0,\quad b,c<0,\quad ad=bc
\]
for arbitrary higher terms compatible with attraction, including
phase-dependent terms and terms flat to all orders. For a germ on this
boundary without a prior assumption of attraction, asymptotic
stability is equivalent to attraction and stability of the
negative end on a three-dimensional invariant graph as in
Theorem~\ref{t:th:patch}. No arithmetic condition on $\omega$ beyond
the displayed cubic form enters this assertion.
\end{theorem}

\begin{proof}
\emph{The signs forced by stability.}
If $a<0$, put $r=|z_1|$, $u=|z_2|/r$, and divide the field by $r^2$
on a small cone about the first axis. There
\[
  (\log r)'=-a+O(u^2+r),\qquad
  u'=(a-c)u+O(u^3+r)
\]
on $u>0$. If $a-c\le0$, the cone $u\le r^{1/2}$ is strictly inward on
its lateral face for small $r$. The radial growth forces escape from
arbitrarily small points to a fixed radius. If $a-c>0$, a small fixed
cone $u\le u_0$ is backward invariant on its lateral face, and a
backward orbit inside it has $r\to0$. Its forward segments again
contradict stability. It suffices to use the ratio equation on the
positive lateral face. Exchanging the modes excludes $d<0$.

For $a,d>0$, if some $P,Q>0$ satisfy
$Pb+Qc>-2\sqrt{PQad}$, the quadratic $Px+Qy$ decreases strictly
on the punctured center graph. Such weights exist unless $b,c<0$
and $bc\ge ad$, by varying $\sqrt{P/Q}$. If $b,c<0$, $bc>ad$, put
$u=y/x$ and divide by $x$ on a compact cone of positive ratios.
Then
\[
 (\log x)'=-2(a+bu)+O(\sqrt x),\qquad
 (\log u)'=2[(a-c)+(b-d)u]+O(\sqrt x).
\]
At $u_*=(a-c)/(d-b)>0$, $a+bu_*=(ad-bc)/(d-b)<0$.
A small interval around $u_*$ is forward invariant up to a fixed
outer radius and forces escape, contradicting stability.

\emph{The remaining equality.}
Put $q=b/c$, $\ell=-c/a$, $E=x+qy$, $h_0=ax+by$, $u=h_0/E$,
$R=\sqrt E$ and $Y=\log R$. Write $X_1=x/E$, $X_2=y/E$,
affine functions of $u$. Since $cx+dy=-\ell h_0$,
\begin{align}
 \dot Y&=E[-u^2/a+O(R)],\nonumber\\
 \dot u&=E[-2(aX_1-b\ell X_2)u+2u^3/a+O(R)],\label{t:eq:torus-dh}\\
 \dot\phi_j&=\omega_j+E[L_j(X_1,X_2)+O(R)].\nonumber
\end{align}
The first equation is uniform on the sphere and the last two hold
in the torus chart $|u|<d_0$, $\phi_j=\arg z_j$. In that chart
$X_j$ stay positive. Two derivatives in $(Y,\phi,u)$ preserve the
error order because each derivative of the Cartesian arguments costs
only a factor $O(R)$ and $d/dY=R\,d/dR$.
The normal derivative at $u=0$ is strictly negative. Apply
Corollary~\ref{t:co:graph} with $p=2$. Outside every fixed tube the
first equation is strictly negative near zero, so $U_\delta=0$ works.
A sink on the center graph restricts to a stable attracting end on
the invariant graph. Theorem~\ref{t:th:patch} proves standardness and
the converse dynamical implication there. Stability and attraction
on the center manifold imply the same for the full system by center
reduction \cite{KuzBook}.

\emph{Changing the center graph.}
In fact \eqref{t:eq:dh} holds on every sufficiently regular center graph
in the same full normal coordinates. Normalize the full field through
degree three. The real parts of the resonance equations force the
center terms to be independent of the stable variable, and every
resonant stable term has a stable factor. For a graph of only $C^3$
regularity, restriction of a smooth fourth-order remainder still has
the differentiated bounds through order two by the chain rule, since
the graph and its first two derivatives are bounded and its value is
$O(|z|^2)$. The preceding proof applies separately to it. This proves
the marked assertion without comparing the two embedded disks.
\end{proof}
\subsection{Axial orders and shear estimates}
\begin{lemma}[Finite axial order]\label{t:le:axis}
For a real analytic sink with the preceding spectrum and irrational
$\omega_2/\omega_1$, take any fixed successive formal normalization.
In the center components write the real damping terms as $-z_j F_j(x,y)$.
Both formal series $F_1(x,0)$ and $F_2(0,y)$ have finite order and
positive first coefficient.
\end{lemma}

\begin{proof}
Normalize to arbitrary finite order by removing monomials with nonzero
homological divisor. Irrationality forces the resonant center monomials
to be $z_j x^p y^q$, while the stable equation has a stable factor in
every resonant term. Only these finite operations are needed.

Suppose the first axial series is identically zero. In fixed original
linear eigen-coordinates, start the analytic flow at
$(r,r\xi,r\eta)$ with the first complex coordinate real,
$\xi\in\C$, $\eta\in\R$. Put
\[
  \Delta(r,\xi,\eta,T)
  =r^{-1}\big[\Phi_T(r,r\xi,r\eta)-(r,r\xi,r\eta)\big].
\]
The extension at $r=0$ is analytic. At
$(0,0,0,T_0)$, $T_0=2\pi/\omega_1$, the equations
$\operatorname{Im}\Delta_1=0$, $\Delta_2=0$, $\Delta_3=0$
have invertible derivative in $(T,\xi,\eta)$, with blocks
$\omega_1$, multiplication by $e^{i\omega_2 T_0}-1$, and
$e^{-\lambda T_0}-1$. They determine a unique analytic solution.
The remaining real first component on this solution is analytic in $r$.

The formal change of variables maps the formal axial rotations to
formal periodic motions. More explicitly take initial axial value
$\rho e^{i\vartheta}$, other coordinates zero, and period
$2\pi/\Theta_1(\rho^2,0)$ for the formal axial frequency. Under the
inverse formal change the first coordinate divided by $\rho$ is
$e^{i\vartheta}+O(\rho)$. Solve for its imaginary part to vanish by
formal implicit inversion near $\vartheta=0$, then invert the real
first coordinate $r=\rho+O(\rho^2)$. This gives a formal solution
of all the return equations. To verify the return identity at any
fixed order one may truncate the normalization two degrees further.
The error on a bounded time interval is bounded by the order of the
discarded field terms by variation of constants, and division by $r$
loses just one order. Thus the formal solution agrees term by term
with the analytic implicit solution for the first four real equations.
The last analytic residual has zero Taylor series and vanishes on an
interval, giving actual small periodic orbits. This contradicts
attraction.

For the sign write $F_1(x,0)=A x^m+\cdots$, $A\ne0$, and suppose
$A<0$. Put $r=|z_1|$. Choose an integer $P>2m+2$ so that
\[
  -F_2(x,0)+P F_1(x,0)
\]
has a nonzero leading term at order at most $m$. At most one value of
$P$ is excluded. Normalize the full field through degree $N>P+2m+2$
and restrict to any center graph. In $|z_2|\le r^P$ we have
$\dot r/r=-A r^{2m}+o(r^{2m})>0$. On its lateral face,
\[
 \frac{d}{dt}\log(|z_2|/r^P)
 =-F_2(r^2,0)+P F_1(r^2,0)+O(r^{2P}+r^{N+1-P}),
\]
where the displayed series are truncated at the chosen order.
The face therefore has one strict sign. A negative sign traps
trajectories forward until escape, and a positive sign traps
trajectories backward toward zero. Both contradict stability.
The same proof interchanges the axes.
\end{proof}

\begin{lemma}[Angular shear at unequal weights]\label{t:le:shear}
Corollary~\ref{t:co:graph} with $p=2$ still applies if the angular
equation is replaced by
\[
  \dot\phi=\omega+G_*(Y,v)+E_*(Y,\phi,v),\qquad m=e^{2Y},
\]
where $Y$ denotes the log radius, $G_*$ tends to zero with its first
two derivatives and is independent of the phases, and $E_*=O(m^4)$
with two derivatives. In the $Y,v$ equations assume that the errors
\emph{inside} the brackets are a sum of a phase-independent $o(1)$
in $C^2$ and an $O(m^3)$ in $C^2$.
\end{lemma}
\begin{proof}
Use the extension $Y\mapsto\xi(Y)$ from Corollary~\ref{t:co:graph}
with $m=e^{2\xi(Y)}$. Measure base tangent vectors by the matrix
$S(Y)=\operatorname{diag}(1,m,m)$ in the coordinates $(Y,\phi)$.
The first derivative bounds needed in Lemma~\ref{t:le:graph} become
\[
 \|S\A_bS^{-1}\|+\|S\A_v\|+\|\B_bS^{-1}\|\le\eps m,
 \qquad \operatorname{sym}\B_v\le-\lambda m I.
\]
In fact $S$ multiplies the shear derivatives of $G_*$ by $m$.
The radial derivatives coming from $m F(v)$ are small relative to
$m$ when $v$ is small except possibly the $v$ derivative $m DF(v)$.
For this last term take the normal length $K|\delta v|$ with $K$
large, after choosing a contracting normal metric. Then shrink the
tube so $K|B(v)|$ and $|F(v)|$ are sufficiently small, and finally
move the cutoff down the end. The constants in the second derivative
bounds may depend on $K$. With the output measured by $S$ for the
base and each base input by $S^{-1}$, the raw second derivative
tensors of both right sides are $O(m)$. Two angular inputs cost at
most $m^{-2}$ and occur only in the stated small errors.

For precision, in the slope and Hessian equations of
Lemma~\ref{t:le:graph} measure $P$ by $PS^{-1}$ and $Q$ by
$Q[S^{-1}\cdot,S^{-1}\cdot]$ in the fixed normal metric just chosen.
On a characteristic,
$\|\dot S S^{-1}\|\le2|\dot Y|\le\eps m$ after shrinking again.
Differentiating these measured tensors along the characteristic adds
at most $\eps m$ times the slope norm and $2\eps m$ times the Hessian
norm. Thus the same unit slope cone and uniform measured Hessian bound
hold, choosing $\eps<\lambda/20$. No derivatives of a moving frame
are used in the original coordinate equations for $P,Q$.
The base projection remains proper at each finite time by bounded
unweighted base speeds. The estimates imply ordinary local $C^1$
compactness, since $\|S\|\le1$. The argument for $\partial_t h_t$
uses $\|P\A_v\|\le\|PS^{-1}\|\,\|S\A_v\|$ and is unchanged.
The normal decay estimate uses the same product at fixed base point.
This proves the lemma.
\end{proof}

\subsection{A direct criterion from the cubic damping matrix}
\begin{theorem}[A test using the real cubic damping matrix]\label{t:th:irr}
Suppose $\omega_2/\omega_1$ is irrational and the full germ is a real
analytic sink. Consider the exceptional linear subspace
\begin{equation}\label{t:eq:thin}
              a=b=c=d=0.
\end{equation}
Outside \eqref{t:eq:thin} the following direct construction
gives a standard central four-disk and a standard four-sphere
section. The excluded subspace has codimension four in the space
of real cubic damping matrices. On that subspace the cubic terms
alone give no radial drift in this normal form.
\end{theorem}
\begin{proof}
Theorem~\ref{t:th:dh} treats $ad\ne0$. Let $ad=0$ and $bc\ne0$.
Lemma~\ref{t:le:axis} gives $a,d\ge0$. If $b,c<0$, the same invariant
interval about $u_*=(a-c)/(d-b)$ as above gives instability, also
when one or both diagonal entries vanish. Otherwise choose $P,Q>0$
with $Pb+Qc>0$. Denote the two positive axial leading terms by
$A x^m,D y^l$. For a sufficiently high finite normalization the
dissipation of $Px+Qy$, before the remainder and up to a factor two,
is
\[
  PxF_1+QyF_2
  =P A x^{m+1}(1+O(x))+Q D y^{l+1}(1+O(y))
    +xy[Pb+Qc+O(x+y)] .
\]
This follows by splitting each polynomial into its axial and mixed
contributions. It bounds a positive multiple of
$(x+y)^{1+\max(m,l)}$ from below. A truncation through degree
$N>2+2\max(m,l)$ makes the remainder in the derivative negligible.
This gives a strict quadratic in the finite normal coordinates on
each center graph, hence a standard disk. In fact adding the square
of the stable coordinate in the full normal form gives a strict
function there, by the stable factor and the same remainder estimate.
Its pullback admits a strict polynomial Taylor truncation because the
derivative has a power margin and the linear growth of the vector
field costs no order in that estimate.

\emph{One nonzero diagonal entry and $bc=0$.}
Interchange the modes if necessary, so $a=0$, $d>0$.
Write $F_1(x,0)=A x^m+\cdots$, $A>0$, $m\ge2$ by
Lemma~\ref{t:le:axis}. Set
\[
 k=\min\{m,\operatorname{ord}_x F_2(x,0)\},\qquad
 X=x^k,\quad Z=y,\quad R^2=X+Z,
\]
allowing infinite order in the minimum. Normalize the field through
degree $N>30(k+m+1)$. Now let $F_j$ denote the resulting real
damping polynomials. Write
\begin{align*}
 F_1&=A x^m(1+O(x))+Z[b+O(x+Z)],\\
 F_2&=C X+O(x X)+Z[d+O(x+Z)] ,
\end{align*}
where $C$ is the coefficient at order $k$ on the first axis.
Let $A_0=A$ if $k=m$ and $A_0=0$ otherwise. By construction
$A_0=0$ implies $C\ne0$. In the truncated system
\[
 \dot X=-2kX F_1,\qquad \dot Z=-2Z F_2 .
\]
The leading damping matrix in $(X,Z)$ has rows
$(k A_0,k b)$ and $(C,d)$. The estimates below apply to the actual
center dynamics. Indeed the center field error is $O(R^{(N+1)/k})$
since $|z|\le C_1R^{1/k}$, so its contribution to either action
derivative is $o(X x^m+Z^2)$ uniformly, using
$X x^m+Z^2\ge c_1 (X+Z)^{1+m/k}$ for small $R$.
On a compact interior ratio interval, differentiation in
$(\log R,\phi,Z/X)$ up to twice preserves the field error bound
by the chain rule, since $z_1=R^{1/k}$ times a smooth factor and
$z_2=R$ times a smooth factor. Forming log-radius, ratio and phase
velocities costs at most $O(R^{-1})$ in the field error there.

If $A_0>0$ and positive weights make the leading quadratic
dissipation strictly positive, use $P X+Q Z$ and absorb the higher
terms. Its positive levels bound standard disks by weighted dilation.
If $A_0=0$ and $P k b+Q C>0$ for some positive weights, the same
function works. In this case the dissipation before the factor two is
\[
  P k A X x^m(1+O(x))+XZ[Pk b+QC+O(x+Z)]
             +Q Z^2[d+O(x+Z)] ,
\]
which also handles the first axis. If $b,C<0$ and $bC>A_0d$,
the positive-ratio interval argument of Theorem~\ref{t:th:dh}
applies with $u=Z/X$ and the new matrix. Its limiting root is
$(kA_0-C)/(d-kb)$ and there is strict outward growth of $X$ in
the clock $\dd\sigma=X\dd t$. Thus this case is impossible.

The remaining possibilities are
\[
 \text{(i)}\quad A_0>0,\quad b,C<0,\quad bC=A_0d,
 \qquad
 \text{(ii)}\quad A_0=b=0,\quad C<0 .
\]
In either case $\lambda_*=-C/d>0$ and $A_0+b\lambda_*=0$.
In the chart $u=Z/X$ near $\lambda_*$,
\[
 \frac{\dot u}{R^2}=
 \frac{2u}{1+u}\,[k A_0-C+(kb-d)u]+o(1).
\]
The derivative at $\lambda_*$ of the leading right side is strictly
negative. Also $\dot{\log R}/R^2$ has a phase-independent smooth
leading term vanishing at $\lambda_*$. The phases have constant
leading velocities plus phase-independent polynomials in the
actions vanishing at zero and the small field errors estimated above.
Thus Lemma~\ref{t:le:shear} applies to $v=u-\lambda_*$.

For (i) use $P_0=X+(kb/C)Z$ as a squared comparison radius.
Its leading dissipation is a positive multiple of
$(Z-\lambda_* X)^2$, hence strict outside every fixed tube.
For (ii) take
\[
              P_0=X+\beta\frac{(Z-\lambda_* X)^2}{X+Z}.
\]
Choose $\beta>0$ sufficiently small that $(P_0)_X\ge1/2$ by boundedness
of the degree-zero derivative of the fraction on $X+Z=1$.
Moreover
\[
 (P_0)_Z=\beta\frac{(Z-\lambda_*X)((2+\lambda_*)X+Z)}{(X+Z)^2}.
\]
Off any fixed tube, $(P_0)_Z Z F_2\ge c_\delta Z(X+Z)$ for all
sufficiently small radii. The contribution $k(P_0)_X X F_1$ is
at least $c X x^m-o(1)XZ$ because $b=0$. Together these dominate
the discarded field terms also at $Z=0$. Both choices of $P_0$
are positive away from zero and homogeneous of degree one in
$(X,Z)$. Hence $U_\delta=\tfrac12\log(P_0/(X+Z))$ is a smooth
angular correction in the weighted chart. Theorem~\ref{t:th:patch}
now gives a standard central disk in both cases.

\emph{Both diagonal entries zero and just one nonzero cross term.}
By symmetry take $b\ne0$, $c=0$. If $b>0$, the positive mixed
coefficient argument at the start of this proof applies without
change. Suppose $b=-B<0$. Put
\[
 F_1(x,0)=A x^m+\cdots,\qquad F_2(0,y)=D y^l+\cdots ,
 \qquad A,D>0,\quad m,l\ge2.
\]
Again let $k=\min(m,\operatorname{ord}_x F_2(x,0))$,
$X=x^k$, $Z=y$, and $R^2=X+Z$. Use a normalization with
$N>30(k+m+l+1)$. Now
\begin{align}
 F_1&=A x^m(1+O(x))-Z[B+O(x+Z)],\nonumber\\
 F_2&=C X+O(xX)+D Z^l(1+O(Z))+O(x Z).\label{t:eq:lastrow}
\end{align}
The last error is obtained by factoring $xy$ from the mixed
polynomial terms. As above set $A_0=A$ for $k=m$ and zero otherwise.
If $C<0$, the scaled interval argument has attracting positive root
$(k A_0-C)/(k B)$ with strictly positive growth of $X$ there.
Indeed $(\log(Z/X))^{\cdot}/X$ tends to
$2(kA_0-C-kBu)$ at fixed $u=Z/X$, and $\dot X/X^2$ at the root
tends to $-2C>0$. This contradicts stability.

If $C>0$, choose $P_0=X+qZ$ with $q C>k B$.
If $C=0$, then $k=m$, and we take
\[
 \lambda_*=B/A,\qquad
 P_0=Z+\beta\frac{(X-\lambda_*Z)^2}{X+Z},
\]
where $\beta>0$ is small enough that $(P_0)_Z\ge1/2$.
In the second case the limiting ratio $u_*=A/B$ is neutral
radially and strictly attracting in $u$, since the leading term of
$\dot u/R^2$ is $2ku(A-Bu)/(1+u)$.
The estimates preceding case (i) give Lemma~\ref{t:le:shear} near
that torus. We prove descent outside each fixed tube about it.
In the first case the estimates hold on the entire punctured ball.

The term $O(xZ)$ in \eqref{t:eq:lastrow} may be larger than either
pure term in $F_2$. To control it use
\[
             P_*=e^{-Kx}P_0,\qquad K>0 .
\]
Before the field remainder, the dissipation $-e^{Kx}\dot P_*/2$
is exactly
\[
     k(P_0)_X X F_1+(P_0)_Z Z F_2-KxP_0 F_1 .
\]
For $C>0$ the first two terms together are bounded below by
\[
       c_0(Xx^m+XZ+Z^{l+1})-C_0 x Z^2
\]
by the choice of $q$ and \eqref{t:eq:lastrow}. For $C=0$ the same
bound holds off a fixed tube, with constants allowed to depend on
the tube. Indeed,
\[
  (P_0)_X=\beta\frac{(X-\lambda_* Z)(X+(2+\lambda_*)Z)}{(X+Z)^2}
\]
has the sign of $A X-B Z$ and is bounded away from zero there.
Its contribution is bounded below by $c_\delta X(X+Z)$, absorbing
the $O(xX)Z$ error; the pure $Z$ term contributes at least
$c Z^{l+1}$.

In both cases $P_0$ is comparable to $X+Z$. Therefore the last
term satisfies
\[
       -K x P_0 F_1\ge c_1 K x Z^2-C_1 K x (X+Z)x^m .
\]
Since $x^m\le X$ for small $x$, take $K$ large first and then
shrink the radius to absorb the last negative term in
$Xx^m+XZ$. The field remainder contributes
$o(Xx^m+Z^{l+1})$ by the choice of $N$ and the bounded first
derivatives of $P_0$ in $(X,Z)$ away from the origin. This proves
strict descent on the asserted region.

For $C>0$ the small levels of $P_*$ are weighted radial graphs.
For $C=0$ the correction
$\tfrac12\log(P_0/(X+Z))-Kx/2$ satisfies condition 3 of
Theorem~\ref{t:th:patch}, since $x$ and its first derivatives in
weighted log-radius and angular coordinates are $O(R^{2/k})$.
The constant $K$ may be chosen separately for each tube, after
the graph is fixed. This completes the last nonzero cubic case.
\end{proof}

\subsection{Higher orders when the cubic damping vanishes}

For the next result a neutral angular ratio may be repelling.
We explain the extra geometric step, since simply changing the
sign of the transverse inequality in Theorem~\ref{t:th:patch} would
give the wrong sign on its lateral face.

\begin{lemma}[An expanding normal coordinate]\label{t:le:expand}
Suppose a sink in dimension four has a torus chart as in
Theorem~\ref{t:th:patch}, with a scalar coordinate $w=v-h$ and
an invariant graph as there. Suppose in the chart
\[
  (\log|w|)^{\cdot}\ge c m(Y)\quad (w\ne0),\qquad
  |\dot Y|\le C m(Y),\quad Y=\log R ,
\]
where $m$ is positive and continuous. Suppose in this chart a small
radial disk is strictly inward for $\delta/2\le |w|\le 2\delta$, and the radial
boundary is a graph in $Y$ for fixed $(\phi,w)$ on $|w|\le 2\delta$.
Then its patch in $|w|\le\delta$ can be replaced by a strictly inward
patch without changing the smooth disk type. All work takes place in
the end where the inequalities hold.
\end{lemma}
\begin{proof}
Use the transverse torus $S$ on $w=0$ from the first part of the proof
of Theorem~\ref{t:th:patch}. Choose it so far down the end that forward
orbits starting on a small two-sided base collar of $S$, lifted to
small $|w|$, stay strictly below the minimum radius of the outer
boundary. This follows from stability. For $|w|\le e$ with $e>0$
small, the constant patch $S$ bounds the lower end transversely
inward. Take $e<\delta/4$.

On each sign of $w$ use $s=|w|$ as increasing time between $e$
and $\delta$. All points in this collar at $e$ reach $\delta$.
Otherwise the bound on $\dot Y$ and the finite integral of $m$ forced
by the first inequality would keep $Y$ bounded, contradicting
positivity of $m$ on compact intervals. Finite-time continuation
uses the original smooth flow on the punctured neighborhood.
Let $P_{s,e}$ be the resulting hit maps on the collar. These are
$C^1$ diffeomorphisms onto their images by transversality. Take collar
tori $S_a$, $S_0=S$, with $a$ increasing outwards. For
$e\le s\le\delta$ use the tori
\[
                   S(s)=P_{s,e}(S_{\alpha(s)}),
        \qquad \alpha(e)=0,\quad\alpha'(s)>0,
\]
where $\alpha$ remains inside the collar. In the transported
coordinates the interior is $a\le\alpha(s)$ and the field increases
$s$ with $a$ constant, so this wall is strictly inward.
Near $s=e$ the fixed patch used for $s\le e$ is, in the same
transported coordinates, a graph $a=g(p,s)$ with $g(p,e)=0$ and
$g_s>0$ by strict inwardness. Smooth the joined graph near $e$
by convolution in $s$ with a nonnegative kernel, cutting the change
off in two fixed smaller bands away from the seam. The weak $s$
derivative has a positive lower bound near the seam, and on the
cutoff bands the approximation is $C^1$ close. The smoothed family
therefore remains strictly inward.

At $s=\delta$ include the region between $S(\delta)$ and the outer
radial boundary in that slice as a face. Its interior side is
$s\ge\delta$, exactly the required sign. To verify the topology,
the tori $S(s)$ together with the central constant family form an
isotopy in the base cylinder, entirely below a fixed slice which
itself is below the outer boundary. Extend the isotopy to the base
ambiently, supported below that slice and on a compact band. This
can also be done by successive small normal graphs in collars over
a finite partition of the parameter interval. Use its inverse at
each $w$, extending the family slightly beyond $\pm\delta$.
It preserves $w$, fixes the outer boundary near its graph and makes
the inner tori constant. Between the fixed $S$ and the outer graph
one now has product coordinates $(p,t,w)$, $0\le t\le1$, by
Waldhausen's theorem and vertical interpolation as before, with
$t=0$ at $S$ and $t=1$ at the outer boundary.

The piecewise boundary consists of $t=0$ for $s\le\delta$, the
vertical face $s=\delta$, and $t=1$ for $s\ge\delta$.
Round it by a smooth increasing step $t=\beta(s)$ from zero to one
in a short interval about $\delta$. Near the two end faces
$\dot t<0$ by strict inwardness there, while on the middle compact
band $\dot s>0$ and one can make $\beta'$ as large as required.
Thus $\dot t-\beta'\dot s<0$. Interpolation of this graph to
$t=1$ gives the disk isotopy, followed by $C^1$ smoothing.
For precision concerning regularity, before extending the isotopy
one can approximate the parametrized family of tori in the base in
$C^1$ jointly in the two torus variables and $w$, keeping it constant
near zero. Embedding of the compact trace with the $w$ coordinate
retained and strict inwardness both persist, as does separation from
the outer slice. One can thus use smooth isotopy extension in the
base \cite{HirDT}. All subsequent changes back to the original
chart are $C^1$.
\end{proof}

\begin{theorem}[Simple interior ratios at any leading order]
\label{t:th:higher}
Consider a smooth double Hopf sink as in Section~\ref{t:sec:hopf}
with irrational frequency ratio. Suppose the first nonzero homogeneous
terms of the pair of formal damping series have common action degree
$j\ge2$, allowing one degree-$j$ component to be zero. Denote these
terms by $P_1,P_2$. With $t=x/(x+y)$ put
\[
 A(t)=tP_1(t,1-t)+(1-t)P_2(t,1-t),\qquad
 B(t)=2t(1-t)(P_2-P_1)(t,1-t).
\]
Assume $A(0),A(1)>0$. If every interior zero of $B$ at which
$A=0$ is simple, the central disk is standard. No lower bound on
the radial drift on the corresponding invariant graphs is required.
For an analytic sink, an endpoint with $A=0$ is also allowed if
$B'$ is nonzero there.
\end{theorem}

\begin{proof}
Here an additional detail is needed if $A<0$ at a multiple zero of
$B$. We first exclude that possibility. Normalize through an
arbitrarily large finite degree. For $R^2=x+y$ and $Y=\log R$,
in time $\dd\sigma=R^{2j}\dd t_{\rm phys}$ one has
\[
     Y_\sigma=-A(t)+O(R),\qquad t_\sigma=B(t)+O(R)
\]
uniformly, including the endpoints. If $B(t_0)=0$ and $A(t_0)<0$,
then $Y_\sigma$ has a uniform positive lower bound nearby.
For $B'(t_0)>0$ a fixed small interval about $t_0$ is backward
invariant at its sides. For $B'(t_0)\le0$ the interval
$|t-t_0|\le R^{1/2}$ is forward invariant at its moving sides,
since the leading outward derivative is nonpositive to first order
and the width increases at rate at least $c R^{1/2}$.
Either case contradicts stability as in Theorem~\ref{t:th:dh}.

The neutral ratios now form a finite list. If $B$ is identically
zero there can be no neutral ratio under the simplicity assumption.
Otherwise use disjoint torus charts about them. In each chart apply
Lemma~\ref{t:le:shear} with $m=e^{2jY}$ in physical time; the proof
is identical with the constant $2$ in $m'/m$ replaced by $2j$.
The phase-independent frequency corrections are $O(R^2)$ with two
derivatives and the discarded phase terms meet the required powers
by normalization through degree $20j+10$. For $B'>0$ reverse time
for this graph construction only. It gives the expanding inequality
of Lemma~\ref{t:le:expand} in forward time. Negative $B'$ gives
normal attraction. In the charts $|\dot Y|\le C R^{2j}$.

Choose arbitrarily small prescribed neighborhoods of the interior
neutral ratios. Elsewhere we need a smooth scalar correction $U(t)$.
At each point with $B\ne0$ choose a constant slope $L$ with
$-A+LB<0$ locally. Where $B=0$ and $A>0$ take $L=0$.
Near an allowed zero endpoint, say $t=0$, choose $L$ with
$-A'(0)+LB'(0)<0$. Then $-A+LB\le-c t$ there. Combine slopes by
a smooth partition of unity, using just the chosen constant on a
smaller endpoint interval, and integrate the resulting derivative
to obtain $U$. In the interior neighborhoods the slope is unrestricted
away from the region on which descent is needed. The leading inequality
has a uniform margin on the relevant compact sets away from the zero
endpoints.

For the endpoint refinement take the normalization order from the
outset large enough for the following calculation. By
Lemma~\ref{t:le:axis} write $F_2(0,y)=D y^l+\cdots$ with $D>0$, $l>j$.
In the truncated equations the derivative of $Y+U(t)$ in the scaled
time is a polynomial in $R^2$ with smooth coefficients in $t$.
Its constant term is $-A+LB$. At $t=0$ its remaining part is
$-D R^{2(l-j)}(1+O(R^2))$ and the difference of this remaining part
from its value at zero is $O(tR^2)$ by the mean value theorem.
The discarded terms contribute $O(R^{N-2j})$ uniformly, including
the axes, after normalization through degree $N$. Taking $N>2l+2$
proves strict descent up to $t=0$. The endpoint $t=1$ is treated
in the coordinate $1-t$. Thus the fast phases cause no loss of sign.

For attracting ratios choose the upper transverse tori first and
their thin widths as in Theorem~\ref{t:th:patch}. For expanding ratios
fix small widths in their charts. Apply the preceding correction for
still smaller neighborhoods. Take the radial disk $Y+U(t)\le l$
far enough down the end so its boundary is below all the chosen
attracting caps and strictly inward outside the selected tubes.
In graph coordinates it is a graph in $Y$ because $Dh\to0$.
Use Theorem~\ref{t:th:patch}'s local replacement at each attracting
ratio and Lemma~\ref{t:le:expand} at each expanding one. All changes
are in disjoint angular charts, so the boundary obtained this way
is strictly inward and bounds a standard disk.
\end{proof}

An example with a repelling neutral ratio is given by the homogeneous
cubics specified on $x+y=1$ by
\[
 P_1=(2t-1)^2-(1-t)(2t-1),\qquad
 P_2=(2t-1)^2+t(2t-1).
\]
Homogenize to degree three by multiplying the right sides by
$(x+y)^3$ after substitution. Then $A=(2t-1)^2$ and the mixed ratio
is repelling. Adding $(x+y)^4$ to both damping polynomials in the
exact action system makes the origin attracting.

\begin{corollary}[Degeneracy left by the two damping tests]
\label{t:co:residual}
For an analytic double Hopf sink with irrational frequency ratio,
failure of the sufficient tests in Theorems~\ref{t:th:irr} and~\ref{t:th:higher} requires a zero real cubic matrix
and, at the first nonzero homogeneous damping order, some
$t_*\in[0,1]$ satisfying
\[
        A(t_*)=B(t_*)=B'(t_*)=0 .
\]
In particular $P_1$ and $P_2$ must have a common zero on the
closed action segment. At an interior such point their first
derivatives along the segment must also agree.
\end{corollary}
\begin{proof}
Combine Theorem~\ref{t:th:irr} with Lemma~\ref{t:le:axis}, which guarantees
that a finite first nonzero order exists and gives nonnegative endpoint
values. Failure of the hypotheses of Theorem~\ref{t:th:higher} gives the three
equalities. At an endpoint $B'=0$ implies $P_1=P_2$ there; in the
interior this follows from $B=0$. Now use $A=0$ and differentiate
$B$ at interior points.
\end{proof}

\begin{remark}
The mixed equality case in Theorem~\ref{t:th:dh} cannot be decided by
any fixed finite truncation uniformly over the class. In the exact
cubic system on that boundary add the same real term
$\pm E^M z_j$ to the center velocities, with $M$ arbitrarily large,
and append $\dot w=-w$. The minus sign gives strict decay of $E$.
For the plus sign the mixed ray is invariant and expands. Replacing
$E^M$ by $e^{-1/E}$ yields the same contrast with identical infinite
jets in the smooth class. The geometric theorem is conditional on
attraction. It does not assert existence of an analytic sink with
identically zero formal mixed drift.
\end{remark}

\subsection{A five-dimensional application with no stable eigenvalue}\label{t:sec:five}

Here $s=0$, so no stable spectral factor is available. The following
test uses the same three-dimensional graph.

\begin{theorem}\label{t:th:zerolinear}
Let $z_1,z_2\in\C$, $w\in\R$, $x=|z_1|^2$, $y=|z_2|^2$,
$E=x+y+w^2$, $h_0=x-y$. Take a smooth germ
\begin{align*}
 \dot z_1 &= z_1[i\omega_1+iL_1(x,y,w^2)-h_0-\gamma w^2]+O(E^2),\\
 \dot z_2 &= z_2[i\omega_2+iL_2(x,y,w^2)+h_0-\gamma w^2]+O(E^2),\\
 \dot w &= -\gamma E w+O(E^2),
\end{align*}
where $\gamma>0$, $L_j$ are real linear forms, and $\omega_j$ are
arbitrary real constants, including both zero. Each sink of this form
has standard section, even with arbitrary phase-dependent higher terms.
Asymptotic stability is equivalent to asymptotic stability of the
negative end on the invariant graph
of Corollary~\ref{t:co:graph}.
\end{theorem}

\begin{proof}
Put $R=\sqrt{E}$, $u=h_0/E$, $v=w/R$, $Y=\log R$. Directly,
\[
 \dot Y=-E[u^2+\gamma v^2(2-v^2)+O(R)] .
\]
For the normal pair divide the derivatives by $E$. Since
$\dot h_0=-2(x+y)h_0-2\gamma w^2h_0+O(R^5)$, the result is
\[
 \begin{pmatrix}\dot u\\ \dot v\end{pmatrix}/E=
 \begin{pmatrix}
 -2(1-v^2)u-2\gamma v^2 u+2u[u^2+\gamma v^2(2-v^2)]\\
 -\gamma v+v[u^2+\gamma v^2(2-v^2)]
 \end{pmatrix}+O(R).
\]
Its derivative at $(0,0)$ in the limiting equations is
$\operatorname{diag}(-2,-\gamma)$. The angular frequencies have
the required form since $x/E=(1-v^2+u)/2$, $y/E=(1-v^2-u)/2$.
Use Corollary~\ref{t:co:graph} with $p=2$ and Theorem~\ref{t:th:patch}
with $U_\delta=0$. Both implications follow.
\end{proof}

The zero-frequency version includes attracting examples whose
higher-order dissipation is invisible in all jets in the smooth class.
For instance add $-e^{-1/E}z_j$ in both complex equations, interpreted
as zero at zero. In the analytic class one may use $-E^M z_j$ for
arbitrarily large $M$. The theorem requires no specified sign order
in either case.

\section{Formal action branches and the trace test}\label{add:actions}
For distinct frequencies a rotating disk suffices for the
diffeomorphism problem. A different construction is needed for
a family of transverse boundaries with prescribed definability.
We develop it by resolving the action field. In the presence of
a transverse common branch it gives a trapping disk with a patch
modeled on an invariant torus. If the formal action zero is
isolated in the positive quadrant, it gives a whole family
and controls the maximal excursion.

\subsection{The branch condition}
Consider a germ of a real analytic vector field $f$ on $\R^5$ at an
asymptotically stable equilibrium with spectrum
\begin{equation}\label{f:spec}
 -\lambda,\quad \pm i\omega_1,\quad \pm i\omega_2,\qquad
 \lambda,\omega_1,\omega_2>0,\quad\omega_2/\omega_1\notin\mathbb Q.
\end{equation}
Fix a successive time-preserving formal Poincar\'e--Dulac normalization
with identity linear part in eigen-coordinates. Its formal equations are
\begin{equation}\label{f:nf}
 \dot z_i=z_i(i\Omega_i(x,y)-F_i(x,y)),\qquad
 \dot w=w\,L(x,y),\qquad (x,y)=(|z_1|^2,|z_2|^2).
\end{equation}
Here $\Omega(0)=\omega$, $F(0)=0$, $L(0)=-\lambda$ and the series are
real. Indeed equality of real parts in each resonance forces stable
degree zero in the center equations and one in the stable equation.
Rational independence gives the remaining assertion. Only finite
normalizations will be applied to the actual dynamics. See
\cite{GHS} for the formal double Hopf setting.

Write
\begin{equation}\label{f:trace}
 V=(-2xF_1,-2yF_2),\qquad
 T=\tr DV=-2(F_1+F_2+x\partial_x F_1+y\partial_y F_2).
\end{equation}
A positive formal arc is a pair $\gamma=(x(t),y(t))\in
(t\R[[t]])^2$ with both leading coefficients strictly positive.
Ramification of the parameter is allowed. All vanishing conditions on
an arc below mean identities of formal series. We call a trapping domain
a compact neighborhood in the basin with strictly inward smooth boundary.
For the central domain, smoothness is measured in center coordinates
on a sufficiently differentiable local center graph.

\begin{theorem}[A transverse construction in the absence of a nilpotent branch]\label{f:main}
The construction of a central disk by transverse arcs and graph
patches applies unless there exists a positive formal arc $\gamma$ with
\begin{equation}\label{f:bad}
             F_1\circ\gamma=F_2\circ\gamma=T\circ\gamma=0 .
\end{equation}
In the absence
of \eqref{f:bad} every sufficiently small central trapping domain is
diffeomorphic to $\Disk^4$, the full section is diffeomorphic to $\Sphere^4$,
and there is a local time-preserving conjugacy to $\dot X=-X$,
a homeomorphism smooth with smooth inverse off zero.
\end{theorem}

On a common arc $DV(\gamma)\gamma'=0$. Thus \eqref{f:bad} says that
$DV$ is nilpotent there, over the formal Laurent series field. The
condition is independent of the chosen tangent-to-identity formal
normalization. In fact an intertwining change between normal forms
is resonant, inductively by degree since the linear homological
operator is semisimple and brackets of resonant terms are resonant.
On actions it induces $(xU_1,yU_2)$ with positive constant units and
conjugates the two action fields. Their Jacobians at formal zeros are
similar, and the frequencies agree there after substitution, since
the time derivatives of the phase corrections vanish there.

\begin{theorem}[Size in jet space]\label{f:size}
For each $N\ge1$ the degree-$N$ jets of $(F_1,F_2)$ satisfying
\eqref{f:bad} are contained in a real algebraic subset of codimension
at least $2N$ in the space of pairs with zero constant terms.
For jets arising from sinks the two positive axial signs improve the bound to $2N+1$. Both bounds hold as well in the space of $(2N+1)$-jets of full vector fields
with the fixed linear part in \eqref{f:spec}.
\end{theorem}

\begin{theorem}[Fixed-frequency exclusion]\label{f:kam}
Assume also $|k\cdot\omega|\ge\gamma_0|k|^{-\tau}$ for
$0\ne k\in\mathbb Z^2$, with $\gamma_0>0$, $\tau>0$.
On every arc satisfying \eqref{f:bad} one necessarily has
\begin{equation}\label{f:twist}
    (\omega_1\Omega_2-\omega_2\Omega_1)\circ\gamma\ne0 .
\end{equation}
In particular, a formally constant frequency ratio excludes every
nilpotent positive common branch under this arithmetic hypothesis.
\end{theorem}

The test in Theorem~\ref{f:main} uses $(F_1,F_2,T)$. A branch
satisfying \eqref{f:bad} prevents its use, without implying
nonstandardness of the section. Theorems~\ref{f:size} and~\ref{f:kam}
concern the branch itself. We prove them in Sections~\ref{add:finite}
and~\ref{f:freq}, respectively.

\subsection{The resolved quadrant}
We use the finite axial order and signs proved in Lemma~\ref{t:le:axis}
and the graph estimates of Lemmas~\ref{t:le:graph} and~\ref{t:le:shear}.
Put $Q=\{x,y\ge0\}$ and $r=x+y$. Both $x,y$ here are squared
amplitudes, so an arc meeting the axes transversely can be lifted
without differentiating either phase on an axis. Normalization through
a sufficiently large finite degree gives, on any local $C^3$ center
graph in the normal coordinates,
\begin{equation}\label{f:err}
   (\dot x,\dot y)=V_{\rm tr}(x,y)+O(r^M)
\end{equation}
for any prescribed integer $M$, with $V_{\rm tr}$ the corresponding
truncation. The error need not be a function of $x,y$. The estimate
is uniform up to the axes since the extra term in $\dot x$ is
$2\operatorname{Re}(\overline z_1\,\mathrm{error}_1)$ and similarly for
$y$. A smooth field has center manifolds of any prescribed finite
regularity \cite{KuzBook}. Restricting the full Taylor remainder to a
$C^3$ graph with bounded derivatives preserves the differentiated
Taylor bounds through order two by the chain rule.

We describe the resolution used below. A blow-up in $Q$ is taken with
real oriented directions. Over the origin the part in the closure of
the positive quadrant is an interval $E$ subdivided into faces. Indeed
the first blow-up gives an interval, and blowing up a boundary point
or a corner replaces that point by another interval of directions.
The strict transforms of the two axes meet the two ends of $E$. Off
$E$ the projection $\pi$ is a diffeomorphism to $Q\setminus\{0\}$
locally over zero. In charts near a face $u=0$ we have
$r\circ\pi=u^a$ times a positive unit. At a corner between two
exceptional faces it is $u^av^b$ times a positive unit, $a,b>0$.
This follows in the first charts from $x+y$ on the positive quadrant
and then by pulling back monomials. Coordinates at the original axes
are chosen so their strict transforms remain coordinate lines.

\begin{lemma}[Resolution with the common factor retained]\label{f:res}
Assume that \eqref{f:bad} fails. After finitely many point blow-ups
there is the following description near $E$. We may divide the lifted
field by positive powers of the exceptional coordinates in the
interior, or multiply by such powers. In the description below, an
ordinary chart admits a smooth model $Z$ after this time change.
The true action velocities differ from the model by $O(u^D)$ on a
single face or $O((uv)^D)$ at a corner of two exceptional faces, for
arbitrarily large prescribed $D$, using a single sufficiently high
finite normalization.
\begin{enumerate}
\item Some faces are everywhere transverse in the reduced clock.
They are disjoint. At an end of such a face the neighboring face or
axis is invariant for the model.
\item On the other faces the model is tangent. Outside finitely many
points its restriction is nonvanishing. An ordinary singular point
has at least one nonzero eigenvalue. If one eigenvalue is zero, the
induced scalar field on the corresponding formal center curve has a
nonzero finite leading term. This includes corners of two invariant
faces and endpoints on invariant axes.
\item Each remaining point is interior to an invariant face. In
a chart $u>0$, $|v|<d$, $Y=\log u$, there is an integer $k\ge1$
such that in physical time
\begin{equation}\label{f:branch}
  \dot Y=u^k O(u),\qquad \dot v=u^k(c v+O(u)),\qquad
  \dot\phi=\omega+G(u,v)+\mathrm{error},\quad c\ne0 .
\end{equation}
Here $\phi=(\arg z_1,\arg z_2)$, the displayed $O(u)$ terms apart
from arbitrarily high order errors are phase independent,
$G\to0$, and these bounds hold through two derivatives in $(Y,v,\phi)$.
All phase-dependent errors can be made $O(u^D)$ in these norms.
\end{enumerate}
\end{lemma}

\begin{proof}
Factor the formal action field as $V=H W$ with $W$ relatively prime
in its two components. By Lemma~\ref{t:le:axis} neither axis divides
$H$, and $H$ is also a greatest common divisor of $F_1,F_2$ up to
a unit. The axes are invariant for $W$.

Apply Seidenberg's reduction theorem \cite{Sei} in its formal
version \cite[Theorem~2.2]{LHformal} to the saturated foliation
of $W$ over $\C$. We choose centers compatibly with conjugation.
Indeed a nonreal center and its conjugate are disjoint points, so
the two local modifications commute. We blow up both before
continuing. A real center has real blow-up charts.
Retain real sectors in the lifted quadrant. The reduced singularities
have two nonzero eigenvalues with ratio outside $\mathbb Q_{>0}$,
or one nonzero and one zero. The latter have finite order on the
formal center curve. Otherwise both components vanish on that curve,
contrary to saturation. For clarity, if the nonzero eigenvalue is
tangential, diagonalize the linear part respecting the invariant face.
The formal center graph is obtained recursively, solving with the
nonzero eigenvalue at every degree. If its scalar flow vanishes, its
graph equation makes the transverse velocity vanish as well.
The same reasoning applies with the roles interchanged.
On an invariant face both eigenvalues are real.

Resolve simultaneously the reduced support of $H$ and the axes,
separating the strict branches from corners and from each other by
further point blow-ups \cite{Wall}. This use of plane curve resolution
is formal. Equivalently one separates the finitely many Puiseux
series by their finite contact orders and resolves each branch using
the Euclidean algorithm on its characteristic exponents. At the end,
a strict branch meeting the lifted real quadrant is real and has a
positive formal parametrization. Nonreal conjugate branches have
already separated. A point blow-up of a regular foliation creates
a reduced saddle, and at a reduced singularity the two eigenvalue
pairs in the eigencharts are $(a,b-a)$ and $(a-b,b)$, omitting
regular points. Thus these extra blow-ups preserve reduction and
produce invariant new components.

We spell out the treatment of noninvariant exceptional components.
Separate intersections of two such components by one blow-up.
On each old noninvariant component the normal component has finitely
many zeros, since the restrictions after point blow-ups are analytic
in the direction variable and are not identically zero. Blow up a
zero until transversality holds along the old component. In local
coordinates $s,t$ with that component $t=0$, write the field $(P,Q)$
and use $t=s z$. If its order is $\nu$ at the point, the transformed
normal component on $z=0$ is $Q(s,0)/s^\nu$ after reducing by
$s^{\nu-1}$. A reduced singularity has $\nu=1$, and the contact
order drops. At a regular tangency $\nu=0$ the next point is a
reduced singularity, so the drop occurs at the next step. These
operations terminate. If a strict branch of $H$ still meets a
noninvariant component, blow up that intersection so its strict
transform meets an invariant component away from the old one.
The old component stays transverse there in its own chart.

It remains to examine a strict branch of $H$. In the formal coordinates
of a smooth point of $E$ let $u=0$ be the exceptional face and $s=0$
the branch. Along it the trace of the original action field is
$W(H)$ since $V=HW$. By the failure of \eqref{f:bad} this is a
nonzero formal series on the branch. Hence the branch occurs with
multiplicity one and the saturated foliation is not tangent to it
as a formal curve. These assertions are unchanged on lifting over
the Laurent series field, since $\pi$ is invertible there and the
removed monomials are units there. Locally the lifted action field
therefore has the form
\[
 u^h s\,U(u,s)
   \big(P(u,s)\partial_u+Q(u,s)\partial_s\big),
 \qquad U(0,0)\ne0,\quad Q(u,0)=c_0 u^b+\cdots,\quad c_0\ne0 ,
\]
where $h$ is integral and $b\ge0$. Use $s=u^l v$ with $l>b+1$.
This denotes $l$ successive blow-ups along the branch. Straightening
$s$ beforehand uses only its polynomial jet through order $l$:
the true formal center of this last chart may differ by $O(u)$ in
$v$, which has no effect on the leading equations. The $Y$ velocity
is divisible by $u^{h+l-1}$, and the $v$ velocity has leading term
$u^{h+b} U(0,0)c_0v$. In fact the contribution from differentiating
$u^{-l}$ is $-lv\dot Y$. The exponent $h+b$ is the order in $u$ of
the nonzero trace along the branch, by similarity at a zero of a
vector field before any clock change. It is positive since $DV(0)=0$.
This gives \eqref{f:branch}. The reduced foliation there is regular
along the face. The strict branch lies at a separate point of the new
interval. Any additional corners are of the ordinary kind above.

Here are details on passing from these formal calculations to estimates.
All charts of the projection can be chosen analytic, using point
centers and finite translations. Entries of $(D\pi)^{-1}$ have only
finite monomial poles on exceptional components by the Jacobian
formula for a blow-up. Local clock factors can be taken to be signed
monomials with the sign chosen positive in the quadrant, absorbing
units in the field. Thus for any fixed $D$ truncation of the original
series sufficiently far leaves an error divisible, in the formal
calculation, by $u^D$ or by $(uv)^D$. Indeed the pullback of the
maximal ideal is generated by the indicated monomial for $r$.
The transformed polynomial model after division is analytic: the
vanishing of every required low normal Taylor coefficient is an
identity on the face. One may equivalently use the convergent
Laurent expansion of this finite model. It has the same restricted
fields, and at ordinary singularities it has the same finite jets
through any fixed order chosen before truncation. It preserves the
strict transforms of the axes. All nonvanishing units and finite
center orders needed above are thus retained. The bound for the
actual velocities follows directly from \eqref{f:err} and the same
pole estimates. No division by a physical axis is used for that bound.

In the last chart of \eqref{f:branch}, each of $x,y$ is a positive
power of $u$ times a positive analytic unit, by resolution of the
axes. Forming the phases and taking two derivatives in $(Y,v,\phi)$
therefore costs at most fixed powers of $u^{-1}$. The normalized
polynomial angular terms are phase independent and tend to $\omega$
with the stated differentiated estimates. The compact interval $E$
requires only finitely many charts, so a common finite order suffices.
\end{proof}

\subsection{Joining local transverse arcs}\label{add:arcs}
The goal is a single smooth embedded arc in $Q$ joining the axes.
Over the finite set of points of type \eqref{f:branch} we initially
allow a loss of transversality. We prescribe the exceptional coordinate
on the arc there and will repair its lift in four dimensions.
A transverse arc here is strictly inward for every actual phase.
Throughout this section $Z$ is the finite model in the indicated
positive clock. Signs are unchanged in physical time.

\subsubsection{Single-face singularities}
Use $u=0$ for the face and let
\[
  Z u=u A(u,v),\qquad Z v=\beta v+O(u+v^2),\qquad \alpha=A(0,0).
\]
At an axis endpoint $v=0$ represents an invariant physical axis
for the model. There is only one side in $v$. First suppose
$\alpha\ne0$. At an endpoint the axial sign gives $\alpha<0$.
At an interior point $\alpha>0$ would contradict stability. Indeed
for $\beta\le0$ the moving sides $|v|=u^{1/2}$ are forward inward
since the half-width increases at rate at least $c u^{1/2}$ there,
while the outward velocity is at most $O(u)$. This gives escape
from arbitrarily small $u$ to a fixed outer slice. For $\beta>0$
the sides of a small fixed interval in $v$ are backward inward,
and a backward trajectory tends to $u=0$. Reversing its segments
also contradicts stability. These tests hold for \eqref{f:err} by
Lemma~\ref{f:res}. If $\alpha<0$ take $u$ constant as transverse arc.

Suppose $\alpha=0$, so $\beta\ne0$. By a linear shear in $v$ write
the linear part as $\beta v\partial_v$. At an endpoint no shear
is needed. The following elementary calculation also applies at
corners. There is a polynomial $P$ with zero constant term such that
for $U=u\exp P$,
\begin{equation}\label{f:semi}
 Z\log U=c u^m+O(u^{m+1})+\operatorname{sign}(c)v^{2m}
                     +O((u+|v|)^{2m+1}),\qquad c\ne0 .
\end{equation}
To see this, cancel all monomials containing $v$ in $A+ZP$ in
successive degrees. On $u^i v^j$ with $j>0$ the operator at that
degree is multiplication by $j\beta$. The first nonzero remaining
pure power is $c u^m$. It exists since restriction to the formal
center graph $v=\psi(u)=O(u^2)$ gives the scalar logarithmic
velocity there times $1+O(u)$. Now prescribe the term
$\operatorname{sign}(c)v^{2m}$ at degree $2m$ and stop. The remainder
is $o(u^m+v^{2m})$. This construction depends on a finite jet.
Errors $O(u^D)$ in the velocities give $O(u^{D-1})$ in
\eqref{f:semi}, which is harmless for sufficiently large $D$.

At an endpoint $c<0$ by Lemma~\ref{t:le:axis}. At an interior
point $c>0$ gives escape: for $\beta<0$ use forward time on a small
fixed $v$-interval, and for $\beta>0$ use backward time. In the first
case $\dot U\ge c_1 U^{m+1}$ until escape. In the second the same
estimate with reversed sign implies convergence to zero in backward
time. All continuation statements on the lifted charts use compactness
on closed bands away from $E$. Reaching the limiting face in finite
physical time would violate uniqueness at the equilibrium. Thus
$c<0$ and small levels of $U$ are strictly inward graphs over $v$.

\subsubsection{Corners of two exceptional faces}
Let $u,v>0$ and $Z=(u A,v B)$ for two invariant faces.
Write $\alpha=A(0,0)$ and $\beta=B(0,0)$. If either is negative,
choose $p,q>0$ with $p\alpha+q\beta<0$. Small arcs
$u^pv^q=\epsilon$ in the corner square are strictly inward.
Errors in the logarithmic derivative are
$O((uv)^D(u^{-1}+v^{-1}))$. Two positive eigenvalues are impossible
by backward invariance of a small square and decrease of both
coordinates in backward time.

The remaining case, up to exchange, is $\alpha>0$, $\beta=0$.
The restriction $B(0,v)=c v^m+\cdots$ has finite order. Apply
\eqref{f:semi} with variables exchanged to obtain $V_*=v e^P$.
If $c>0$ the small region cut out by upper bounds for $u,V_*$
is backward invariant with $u$ decreasing to zero. This contradicts
stability. If $c<0$ then for the actual velocities
\[
   (\log V_*)^{\cdot}\le-c_1(v^m+u^{2m}),\qquad
   |(\log u)^{\cdot}|\le C .
\]
In this case use levels of
\begin{equation}\label{f:exp}
                 D_*=\log u-K V_*^{-m}.
\end{equation}
For $K$ large its derivative is strictly negative. To verify the
shape of the arc, use the coordinates $(u,V_*)$ in a small square.
The level $D_*=-L$ is the decreasing graph
$u=\exp(-L+K V_*^{-m})$, meeting both far sides for large $L$.
Its two end heights tend to zero and it approaches the union of
the two faces uniformly. In particular no common algebraic rate of
approach to the two faces has been assumed.

If $u=0$ is transverse, its reduced $u$ velocity must be negative.
Otherwise a trajectory starting on a small inner slice near an
interior point crosses to a fixed outer slice in bounded reduced
time with bounded tangential displacement, violating stability.
At a corner with invariant neighbor $v=0$ the model has $Z v=v B$
and $Z u\le-c_2<0$. Small levels of $uv$ in a sufficiently narrow
square are strictly inward by the same logarithmic test.
At an axis endpoint on a transverse face use $u$ constant.

\subsubsection{Acyclic matching}
Use disjoint small closed blocks around the singular points, corners,
axis endpoints, and points of type \eqref{f:branch}. At an endpoint
which is regular and transverse use the preceding constant arc.
In a block of type \eqref{f:branch} use
\begin{equation}\label{f:bend}
          \log u+\operatorname{sign}(-c)\,v^2=\log\epsilon ,
\end{equation}
so the derivative divided by $u^k$ is $-2|c|v^2+O(u)$ and is
strictly negative outside any fixed smaller interval about zero.
The exceptional strips for this interval will be chosen in
Section~\ref{f:patchsection}. For each block the family has a free
parameter tending to zero (use $1/L$ for \eqref{f:exp}). Its endpoints
on the adjacent regular strips have positive normal heights tending
to zero. Boundary cuts of the blocks are chosen transverse to $E$,
for instance the sides of the indicated squares. Each local arc
meets its cuts transversely for small parameters.

On a compact intervening strip of a tangent face use a longitudinal
coordinate $s\in[0,1]$ in the direction of the reduced flow and a
normal coordinate $a$. The cuts are the end fibers. For the actual
velocities $\dot s\ge c_0>0$ and $|\dot a/a|\le C$ in a common
clock for small $a>0$. Thus $a=h(s)$ is strictly inward if
$(\log h)'>C/c_0$. It suffices that the downstream height be
larger than the upstream one by a fixed factor. Use exponential
interpolation. On a transverse strip $\dot a\le-c_0$, $|\dot s|\le C$,
so linear interpolation between any two sufficiently small heights
works. Changes of positive clock on overlapping charts have no effect
on these sign tests.

There is no cyclic constraint on the heights. The blocks and strips
occur in order along an interval, even when the complex resolution
has branching. Direct each tangent strip from upstream to downstream.
Choose all sink vertices of this finite directed graph first, then
proceed in reverse topological order, making the new block small
enough for each already prescribed downstream height. A vertex with
two outgoing edges merely has to meet two upper bounds. The two
endpoints of a single block need not be independently prescribed.
This works below any finite list of positive upper bounds on the
parameters.

At a cut both neighboring arcs are graphs in the strip coordinates
near the joint, with the smaller normal coordinate on the inside.
The inward condition is an open linear inequality on the slope at
each fixed point and phase. The common strict margin extends to a
small compact neighborhood of the joint by continuity. Smooth a
piecewise graph there by convolution with a nonnegative kernel and
cut off on smaller smooth subintervals away from the joint.
Convexity of the slope inequality and $C^1$ closeness on the cutoff
bands preserve strictness. This is done away from the exceptional
intervals in \eqref{f:bend}.

\paragraph{Topology of the initial lift.}
Projection gives an embedded arc in the quadrant with one transverse
endpoint on each axis. Its union with the two axis segments to zero
bounds a planar disk. Its inverse image under
$(z_1,z_2)\mapsto (|z_1|^2,|z_2|^2)$ is a standard four-disk.
Indeed, the planar domain with three marked corners is
diffeomorphic, as a manifold with corners, to a triangle taking
the two axial sides to the corresponding sides. To construct
this map choose product coordinates at each corner and match
the three open sides by collar maps agreeing with those coordinates
near the endpoints. Extend over the remaining smooth inner disk
by the classification of smooth surfaces and extension of an
orientation preserving circle diffeomorphism over a disk (interpolate
its increasing lift to a rotation in a collar). In the quadrant this
map has the form $(x A(x,y),y B(x,y))$ with smooth positive factors
by division along the two faces and invertibility there. It lifts
to $(z_1\sqrt A,z_2\sqrt B)$ with inverse obtained in the same way.
The lift of the triangle is an ellipsoid. This argument uses no
four-dimensional Schoenflies assumption.

\subsection{Replacing the exceptional patches}\label{f:patchsection}
We finish the proof of Theorem~\ref{f:main}. Only the finitely many
charts \eqref{f:branch} still require work. Their lifted angular
coordinates are genuine tori, even for branches approaching an axis
to high order. All replacements below remain within disjoint chart
interiors. We give details because the matching just proved supplies
a transverse arc only outside the central part of each chart.

\subsubsection{Invariant graph and a transverse torus}
Use $m=u^k$. Lemma~\ref{t:le:shear} applies after
replacing $Y$ by $kY/2$, and reversing time for its construction if
$c>0$. It gives a $C^1$ invariant graph $v=h(Y,\phi)$, with $h,Dh\to0$
as $Y\to-\infty$. Put $w_*=v-h$. In a fixed smaller chart one has
\begin{equation}\label{f:estm}
 |\dot Y|\le C m,\qquad
 \operatorname{sign}(c)(\log|w_*|)^{\cdot}\ge c_0 m
 \quad(w_*\ne0)
\end{equation}
in forward physical time. The restriction to the graph attracts
uniformly toward the negative end and is stable there. Indeed the
physical action size is comparable to $u^a$ throughout this chart
with $a>0$. Stability prevents exit through its upper end for
sufficiently low graph points, and $h$ is small on the whole end.
Uniform convergence follows from uniform attraction on compact
neighborhoods in the basin.

Here is a compact transverse torus on that graph, written in the
base $\T^2\times\R$. Choose a low upper slice $Y=b$, a smooth
nonnegative cutoff $\psi$ equal to one for $Y\ge b$ and zero for
$Y\le b-1$, and $T_0$ so large that $\psi(P_{T_0}p)=0$ for all
$Y(p)\le b$, where $P$ denotes the graph flow. Put
\[
    J(p)=\int_0^{T_0} e^t\psi(P_t p)\dd t,\qquad
                  \dot J=-J-\psi \quad(Y\le b).
\]
The function vanishes on a full lower end and has positive minimum
at $Y=b$. A small positive sublevel in $Y\le b$ has compact
transverse boundary $S$. Smooth its defining function in a compact
band preserving the inward sign. The resulting lower domain $L$
is a product $S\times[0,\infty)$ by the flow. Indeed, remaining in
$L$ for arbitrarily long backward time contradicts uniform forward
attraction from $L$. Bounded $Y$ speed prevents a finite backward
escape down the end. Every component meets the connected lower
end, hence $S$ is connected.

The inclusion $L\to\T^2\times(-\infty,b]$ induces an isomorphism
on fundamental groups. A low torus gives surjectivity. Any loop
in $L$ null in the ambient cylinder can be pushed into the full
lower end by a common forward time, where it is still null by the
product structure of the cylinder. Thus $S$ is a closed orientable
surface with group $\mathbb Z^2$, hence an incompressible torus.
By Waldhausen \cite[Proposition 3.1 and Corollary 3.2]{Wald} it is
parallel to a coordinate torus in a compact cylinder containing it.
The region to either distant coordinate slice is a product, smoothly
by three-dimensional smoothing and collar uniqueness \cite{Moise,HirDT}.

\subsubsection{Attracting patch}
If $c<0$ choose $S$ first. Its constant extension in $w_*$ remains
strictly inward for $|w_*|\le3e$ for some small $e>0$. Take the
matching arc \eqref{f:bend} sufficiently far below $S$ that $|h|<e/4$
there and the arc is strictly inward for $|v|\ge e/4$. For fixed
$(\phi,w_*)$ it is a graph in $Y$ since $D h\to0$.
Between this lower graph and $S$ use product coordinates $(p,t,w_*)$,
$p\in\T^2$, $t\in[0,1]$, with $S$ at $t=1$. Indeed insert an
intermediate slice, use the fixed product above it and interpolate
vertically below it, with a fixed speed in a collar of the slice.
Such interpolation is obtained by integrating a positive speed
with prescribed integral. Use a slightly enlarged product at the
end faces.

Replace $t=0$ by $t=\beta(|w_*|)$ with $\beta=1$ up to $e$ and
$\beta=0$ from $2e$ on. On the transition annulus $\dot t<0$
near both end faces. On its remaining compact middle part
$(|w_*|)^{\cdot}<0$ by \eqref{f:estm}. Compress a smooth decreasing
step with nonzero derivative at intermediate values into a short
subinterval of $(e,2e)$ so that $-\beta'$ there exceeds
$\sup|\dot t|/\inf(-(|w_*|)^{\cdot})$ whenever $\beta$ lies in the
middle range. Thus $\dot t-\beta'(|w_*|)(|w_*|)^{\cdot}<0$ everywhere
on the step. Interpolation of the height back to zero gives an
isotopy relative to the rim.

\subsubsection{Expanding patch}
For $c>0$ first fix a small $\delta$ and take \eqref{f:bend} so low
that its lift is inward for $\delta/2\le |w_*|\le2\delta$.
Choose $S$ now, far below the graph of that arc. By stability,
orbits from a small two-sided base collar of $S$ lifted at small
$|w_*|$ stay below a fixed slice which lies below the outer graph,
as long as they remain in the chart. The constant patch $S$ remains
inward for $|w_*|\le e$ with $0<e<\delta/4$.

On either side put $s=|w_*|$. All these collar points starting at
$s=e$ reach $s=\delta$. Otherwise \eqref{f:estm} bounds $\int m\dd t$
and hence $|Y-Y(0)|$, which gives a positive lower bound on $m$,
a contradiction. The hit maps $P_{s,e}$ of this collar are $C^1$
diffeomorphisms onto their images by transversality in the original
chart. Parametrize the collar by tori $S_a$, $a$ increasing outward,
$S_0=S$. For $e\le s\le\delta$ use the tori
\[
     S(s)=P_{s,e}(S_{\alpha(s)}),\qquad \alpha(e)=0,\quad\alpha'>0 ,
\]
where $\alpha$ stays within the collar. In transported coordinates
the interior is $a\le\alpha(s)$ and the field increases $s$ with
$a$ constant. This gives strict inwardness. Near $e$ the fixed patch
in the same coordinates is a graph $a=g(p,s)$ with $g_s>0$ by
its strict sign. Convolution in $s$ near the seam, cut off on smooth
bands, preserves the positive lower bound on the derivative.

This family, including the constant central part, is an isotopy
of tori in the base below the separating slice. One may approximate
the family jointly in $C^1$, keeping it constant near $w_*=0$.
Embedding of the compact trace retaining $w_*$ and strict inwardness
persist. By isotopy extension straighten the family to $S$ using
a change of base coordinates depending on $w_*$, supported below
the slice and in a compact band. Extend a little beyond $\delta$.
The change fixes the outer graph and preserves $w_*$. Between the
straightened tori and the outer graph take product coordinates as
above, now with $t=0$ at the inner tori and $t=1$ outside. Replace
the intervening vertical wall at $s=\delta$ by a smooth increasing
step $t=\beta(s)$ from zero to one. The sign is
$\dot t-\beta'(s)\dot s<0$ by strictness near both ends and
$\dot s>0$ on the compact middle band, compressing the step as
before. Interpolation to $t=1$ proves that the change preserves
the disk type. The product isotopies in both cases extend in enlarged
collars, for example by vertical translation with cutoff.

\begin{proof}[Conclusion of Theorem~\ref{f:main}]
All choices before matching impose only upper bounds on the block
sizes, by the order of choices in the two constructions. After
matching and the local replacements, the full central boundary is
$C^1$, strictly inward and bounds a standard disk. The initial
blocks, upper tori and all replacement regions can be placed in any
prescribed neighborhood of zero. Smooth in a compact collar and use
the collar comparison and lifting in Lemma~\ref{bg:lift}.
\end{proof}

\section{Finite tests and the dimension of branch jets}\label{add:finite}
\begin{proposition}[A finite test at some order]\label{f:test}
Under the axial conclusions of Lemma~\ref{t:le:axis}, the absence
of \eqref{f:bad} is equivalent to the following condition. For some
integers $N\ge K\ge1$ and $c>0$, the degree-$N$ truncations satisfy
\begin{equation}\label{f:testineq}
 |F_{1,N}|+|F_{2,N}|+|T_N|\ge c (x+y)^K
           \qquad (x,y\ge0,\ 0<x+y\ll1).
\end{equation}
In particular the test at a specified $N,K$ is a real algebraic
decision problem with quantifiers. There is no proposed uniform
upper bound on the required order.
\end{proposition}
\begin{proof}
A formal arc violating the conclusion can be truncated to real
polynomial arcs of arbitrarily high order. If $x+y$ has order $s$
along it, each term on the left of \eqref{f:testineq} on a sufficiently
long truncation is $O(t^{(N+1)s})$. This is impossible.

Conversely, factor the three series as $H_0(U_1,U_2,U_3)$, with the
$U_i$ having no common irreducible factor. The ideal they generate
contains a power of the maximal ideal: if proper it has height two
in the two-dimensional factorial power series ring, hence Artinian
quotient. Thus $(x+y)^d=\sum C_i U_i$ for some formal $C_i$, and
all sufficiently long polynomial truncations of the $U_i$ have
sum of absolute values at least $c_1 (x+y)^d$ on $Q$ by truncating
this identity. If $H_0$ is a nonunit, resolve it together with the
axes. No strict branch can meet the closed lifted quadrant over the
origin, since the axes are excluded and such a branch would give
\eqref{f:bad}. In each chart the pullback is an exceptional monomial
times a formal unit. On compact pieces of the faces its leading
coefficient is analytic and bounded away from zero. The same holds
for sufficiently long polynomial truncations by the monomial
argument of Lemma~\ref{f:res}. Since $r$ pulls back to a monomial
with positive exponents on the exceptional faces, the truncations
of $H_0$ satisfy a lower bound $c_2 r^e$ for some $e$. Multiply
these estimates and absorb errors $O(r^{N+1})$ in the three products
by increasing $N$ beyond $d+e$. This proves the equivalence.
\end{proof}

\begin{proof}[Proof of Theorem~\ref{f:size}]
Let $d_j=(j+1)(j+2)/2$. The ambient dimension of the pair is
$2(d_N-1)$. A nonconstant positive arc defines a height-one prime
kernel in $\R[[x,y]]$: after ramification it has a Puiseux equation,
and it is not the maximal ideal. Hence a common irreducible real
factor $H$ vanishes on the arc. Suppose first that its order $l$
satisfies $2\le l\le N$. The parameters for $H$ and two cofactors,
before removing unit freedom, have dimension
$d_N-d_{l-1}+2d_{N-l}$. The group of units through order $N-l$
acts freely by multiplication on the $H$ jet and inverse multiplication
on both cofactors. Freeness follows by comparing the first nonzero
term of $(U-1)H$. Thus every fiber of the multiplication map has
dimension at least $d_{N-l}$. The codimension of the image is at least
\[
        d_N+d_{l-1}-d_{N-l}-2=l(N+2)-2\ge 2N+2.
\]
If $l>N$ both jets vanish.

For $l=1$, exchange the axes if needed and absorb a unit to write
\[
   F_i=(y-\varphi(x))G_i,\qquad
   \varphi=x^m e(x),\quad e(0)>0,\quad m\ge1 .
\]
The graph is not an axis. The trace condition is exactly
\begin{equation}\label{f:tangent}
  G_2(x,\varphi(x))=\big(m+x e'(x)/e(x)\big)\,
                            G_1(x,\varphi(x)).
\end{equation}
If $m>N$ the jets are divisible by $y$, giving codimension $2N$.
Otherwise $\varphi$ has $N-m+1$ free coefficients through degree
$N$. Equation \eqref{f:tangent} through degree $N-m$ uses only these
coefficients and determines the $N-m+1$ pure $x$ coefficients
of $G_2$ through that degree. The two cofactors have degree at most
$N-1$ for counting purposes. Thus the image dimension is at most
$2d_{N-1}$, again giving codimension $2N$.

There is a further restriction for sinks. By \eqref{f:tangent},
$G_2(0)=mG_1(0)$. A nonzero $G_1(0)$ gives opposite leading signs
on the axes, by $F_1(x,0)=-\varphi(x)G_1(x,0)$ and
$F_2(0,y)=yG_2(0,y)$. Hence both constants vanish. This saves at
least one additional parameter for $m\le N$ and two for $m>N$.
In particular the cubic damping matrix must vanish. All the counts
use finite polynomial or rational parametrizations on semialgebraic
sets. Passing to real Zariski closures preserves the dimension bound
\cite{BCR}. There are only finitely many cases at each order.

Finally fix the convention of zero resonant generators in the
successive homological equations. At each odd degree $2j+1$ the new
real resonant coefficients are independent linear coordinates on
that homogeneous piece plus polynomials in lower degrees. In
particular varying $-z_i x^a y^b$ for $a+b=j$ varies the indicated
coefficient independently. Keeping the complementary coordinates
makes this a triangular polynomial change of jet coordinates, since
all divisors are fixed nonzero constants where used. Pullback
preserves the bounds. This proves both estimates.
\end{proof}

\paragraph{Finite resonances and finite evidence.}
The proof when $(F_1,F_2)$ alone satisfy a power lower bound
uses no torus replacement. Once a resolved model, its finite sign
tests, and the requisite remainder order are specified, the same
argument applies to any germ having that finite normal form, even if
resonances occur later. No arithmetic condition beyond that finite
normal form is needed in this application. The dimension estimate
is in the ambient jet space, without any presumption of a density
theorem relative to the subset of sinks.

\paragraph{Example beyond the simple-ratio test.}
Put $r=x+y$, $q=x-y$, and
\[
 F_1=q^2+\delta r^j,\qquad F_2=q^2+2\delta r^j,
                   \qquad j\ge3,\quad\delta>0 .
\]
The first homogeneous damping terms coincide, the leading angular
field is identically zero, and both leading terms vanish at $x=y$.
Yet $F_2-F_1=\delta r^j$ gives \eqref{f:testineq}. The exact model is
attracting by direct radial descent. The proposition applies also
when further terms are present, as long as the test and the sink
assumption hold. To see the role of the trace in a separate example,
take $F_1=q^3+r^j q$ and $F_2=-F_1$ with $j\ge3$. Then the positive
common branch is $q=0$ and $T|_{q=0}=-2r^{j+1}$. The leading
angular zero is multiple but the trace test passes. This last pair
illustrates the formal test only: the exact equivariant system has
invariant tori along $q=0$, so is not a sink.

\section{An analytic obstruction at fixed frequency}\label{f:freq}
We prove Theorem~\ref{f:kam}. The argument uses the modifying-terms
method of Moser \cite{Moser,Wag}. We supply the version needed here
because the nilpotent normal block need not be diagonalizable and we
need analyticity in the auxiliary parameters. The tangential
frequency stays fixed throughout the analytic iteration.

\subsection{An analytic finite system}
Write $(\theta,r)\in\T^2\times\R^3$ in this section only. Set
\[
 A_0=\diag(0,0,-\lambda),\qquad
 A=\diag(J,d),\qquad J\in M_2,\quad J^2=0 ,
\]
where $J$ is small and $d$ is close to $-\lambda$. Let $J,d$ depend
analytically on finitely many parameters, with $J^2=0$ identically,
including for their complex extensions. Suppose $X$ is an analytic
family of analytic real vector fields near the zero torus and
$X=(\omega,A_0 r)$ at the base parameter, where $A=A_0$.

\begin{lemma}[Modifying terms for a nilpotent normal block]\label{f:modify}
For all small parameter values and small prescribed means $\mu$
there exist analytic families
\[
 g(\theta,r)=(\theta+a(\theta),b(\theta)+(I+C(\theta))r),
 \qquad \Lambda=(l,p+Pr)
\]
close to the identity and zero respectively. Here $l,p,P$ are
constant in $\theta,r$, and $\av{a,b,C}=\mu$ denotes the componentwise
mean on the real torus. They satisfy
\begin{equation}\label{f:jet}
 g^*(X+\Lambda)=(\omega+O(r),Ar+O(|r|^2)).
\end{equation}
Along any formal one-parameter substitution through the base
parameter and zero means at the origin, the Taylor solution is
unique among formal solutions with $g(0)=\mathrm{id}$,
$\Lambda(0)=0$ in the parameter and analytic periodic coefficients.
\end{lemma}

\begin{proof}
Let $\Pi Y=(Y^\theta|_0,Y^r|_0,\partial_rY^r|_0)$.
Use maximum norms on complex angular strips $|\Im\theta_i|<s$,
with a fixed small complex normal neighborhood for the original
field. The unknown functions are the three coefficient functions
of $g$. Their $C^j$ strip norms include angular derivatives up to
$j$. For $g$ close in $C^2$ to the identity on the strip write
$Y=g^*(X+\Lambda)=(Dg)^{-1}(X+\Lambda)\circ g$,
$E=\Pi Y-(\omega,0,A)$ and
$\widetilde Y=Y-(E_\theta,E_0+E_1r)$. These expressions are analytic
with uniform bounds on a fixed smaller normal neighborhood, because
$g$ is fiber affine and $Dg$ is close to the identity. Write
$B=\partial_r\widetilde Y^\theta|_0$,
$Q=\partial_r^2\widetilde Y^r|_0$. Both are small near the base.

Use a correction $\Delta g=Dg\,h$ with
$h=(\alpha,\beta+\Gamma r)$, and a constant affine correction
$\Delta\Lambda$. The variation of the pullback is
$DY\,h-Dh\,Y+g^*\Delta\Lambda$. Replacing $Y$ by $\widetilde Y$
in its first two terms gives the following jet operator, up to the
sign of these two terms:
\[
 {\cal L}h=\Pi(Dh\,\widetilde Y-D\widetilde Y\,h)=
 \begin{pmatrix}
  \partial_\omega\alpha-B\beta\\
  (\partial_\omega-A)\beta\\
  \partial_\omega\Gamma+\Gamma A-A\Gamma+
                 D_\theta\beta\,B-Q[\beta,\cdot]
 \end{pmatrix}.
\]
In particular no derivative of a variable normal linear part occurs.
Solve
\begin{equation}\label{f:lin}
 -{\cal L}h+\Pi(g^*\Delta\Lambda)=-E,\qquad
 \av{Dg\,h}=\mu-\av{a,b,C},
\end{equation}
where the last average uses the three affine coefficients of
$\Delta g$. The correction remains in the same class of maps.

For fixed trial values of $\Delta\Lambda$ and of the means of $h$,
solve the nonconstant modes of the three rows, in the order
$\beta,\alpha,\Gamma$. Projection onto nonconstant modes is taken
after each multiplication. For a nonzero Fourier index $\nu$ put
$z=i\nu\cdot\omega$. On the two-dimensional neutral block the
inverse of $zI-J$ is $I/z+J/z^2$. The commutator with $J$ has cube
zero. On the mixed blocks use the analogous finite expansions
with denominators $z\pm d$, bounded away from zero since
$|\operatorname{Re}d|\ge\lambda/2$. Thus all multipliers are bounded
by $C(1+|\nu|)^{3\tau}$, uniformly on the complex parameter
neighborhood. For a strip loss $\sigma\in(0,1)$, a multiplier of
order $q$ is bounded from width $s$ to $s-\sigma$ by
$C_q\sigma^{-q-2}$ by summing the exponential Fourier bound.
Cauchy's estimate handles $D_\theta\beta$. Using a fixed fraction
of the strip loss for each operation gives a bound
$C\sigma^{-p_0}$ for some fixed $p_0$ on this finite triangular
solve, including two derivatives of $h$.

The zero modes of \eqref{f:lin} and the average condition are a
square finite linear system in the trial constants. The sizes of
the three blocks are $2,3,9$, respectively. Thus there are
fourteen prescribed means and fourteen jet equations for the
fourteen means of $h$ and the fourteen entries of
$\Delta\Lambda$. At the base
$g=\mathrm{id}$, $B=Q=0$, the average condition prescribes all
means of $h$ and the three mean equations then prescribe every
entry of $\Delta\Lambda$. This system remains uniformly invertible.
Indeed its matrix entries can be estimated on a fixed inner strip,
independently of the current loss $\sigma$: when the working strips
all have width at least $s_*>0$, compute the trial solutions for
the matrix on the strip of width $s_*/2$, and their means on the
real torus. The Fourier bounds with this fixed loss give uniform
continuity at the base. The Fourier coefficients and the means
are the same on every smaller strip. The corresponding right side
is bounded by a constant times the size $e$ of the two residuals.
It follows, allowing an additional loss for derivatives of $g$, that
\[
     \|\Delta g\|_{C^2,s-\sigma}+|\Delta\Lambda|
            \le C\sigma^{-p_1} e .
\]
All operations are analytic in the parameters, with reality preserved.

For completeness, update additively by $(\Delta g,\Delta\Lambda)$.
The average equation is linear and hence exact after the update.
The discarded term in the linearization is the projected bracket
of $h$ with $(E_\theta,E_0+E_1r)$. Its norm on the smaller strip
is at most $C\sigma^{-1}e\|h\|_{C^1}$ with a further fractional
loss. The nonlinear remainder is bounded by
$C(\|\Delta g\|_{C^1}+|\Delta\Lambda|)^2$ there: the jet of
$(Dg)^{-1}(X+\Lambda)\circ g$ is a composition of analytic
functions of the affine coefficients and their first angular
derivatives with a uniformly invertible matrix. Use an initial
strip strictly inside the domain of $X$ and keep the total
correction small, leaving a fixed margin in the arguments of $X$.
Enlarging the exponent gives
\[
    e_{\rm new}\le C\sigma^{-p}e^2,\qquad
    \|\Delta g\|_{C^2,s-\sigma}+|\Delta\Lambda|
          \le C\sigma^{-p}e .
\]
Take losses $\sigma_j=\sigma_0 2^{-j}$ with total loss less than
half the starting width. Then $d_j=C2^p\sigma_j^{-p} e_j$
satisfies $d_{j+1}\le d_j^2$. In particular
$e_j\le C^{-1}2^{-p}\sigma_j^p d_0^{2^j}$, so the loss
in the bound for the corrections is summable after multiplication
by $e_j$. Starting at the identity and zero,
choose a small complex parameter polydisk and means so $d_0$ is
sufficiently small. The corrections are summable, the stipulated
bounds hold inductively, and the limit on a fixed positive width
is analytic jointly in the parameters. This proves \eqref{f:jet}.
Finally at the base the exact linearized system is the invertible
system just solved, with no discarded term. At the first order
where two formal solutions could differ their difference solves
its homogeneous version. Induction proves formal uniqueness.
\end{proof}

\subsection{From a formal arc to real tori}
\begin{proof}[Proof of Theorem~\ref{f:kam}]
Suppose to the contrary that \eqref{f:bad} holds and the frequency
ratio is formally constant on this arc. Ramify the parameter so
\[
 \begin{gathered}
 x=t^{2a_1}c_1(t)^2,\quad y=t^{2a_2}c_2(t)^2,\quad
 a_i\in\mathbb N_{>0},\quad c_i(0)>0,\\
 \Omega(\gamma(t))=\nu(t)\omega,\qquad \nu(0)=1 .
 \end{gathered}
\]
The scalar series $c_i,\nu$ need not converge. First perform an
actual polynomial normalization to order $L_0$ so high that
$(L_0+1)\min(a_1,a_2)>\max(a_1,a_2)$. The remaining formal
normalizing map starts above degree $L_0$. In these finite coordinates
introduce the analytic family of rescalings
\begin{equation}\label{f:scales}
 z_i=t^{a_i}c_i \exp(r_i+i\theta_i),\qquad
 w=t^{a_3}r_3,\qquad a_3=\min(a_1,a_2),
\end{equation}
and divide the vector field by $\nu$. For the analytic family,
$t,c_1,c_2,\nu$ are independent variables near $0,c_1(0),c_2(0),1$.
This field $X$ extends analytically to $t=0$ on a common complex
neighborhood of the torus. Indeed in the real complexification use the
two factors $\exp(r_i\pm i\theta_i)$ for $z_i,\bar z_i$. Passing
to log amplitudes and angles divides by at most $t^{a_i}$, and
the real coordinate costs $t^{a_3}$. The finite resonant terms
already have the required factors, and the remainder has strictly
higher order than every such loss. At the base the field is
$(\omega,A_0 r)$.

Substitute the formal values of the parameters for the moment.
In the formal normal form the torus $r=0$ is invariant with angular
velocity $\omega$. Its normal linear part is $\diag(J,d)$, where,
with $x_1=x,x_2=y$,
\[
    J_{ij}=-2x_j\,(\partial_j F_i)(\gamma(t))/\nu(t),\qquad
    d=L(\gamma(t))/\nu(t).
\]
Here all actions are evaluated on the arc. The matrix $J$ is
similar over the Laurent field to $DV(\gamma)/\nu$ by diagonal
scaling. Its trace and determinant vanish, so $J^2=0$. One can
parametrize this formal block inside an analytic family of
square-zero matrices. If $J\ne0$, divide it by the lowest power
of $t$ occurring in its entries. The leading nonzero nilpotent
matrix has an off-diagonal entry nonzero. After interchanging
the neutral coordinates if necessary use
\[
    J=\kappa\begin{pmatrix}q&1\\-q^2&-q\end{pmatrix},\qquad
       \kappa=J_{12},\quad q=J_{11}/J_{12}.
\]
The quotient is a formal power series by the entry choice.
If $J=0$ take $\kappa=q=0$. In Lemma~\ref{f:modify} treat
$\kappa,q,d$ as independent variables near $0,q(0),-\lambda$.
This maintains exact nilpotence throughout the complex iteration.

The tail of the inverse formal normalization in \eqref{f:scales}
gives a formal change $G$ from the formal normal form to $X$,
identity at $t=0$. At each order in $t$ only finitely many original
degrees enter, by the strict inequality on $L_0$, and the coefficients
are analytic periodic functions of the angles. It suffices to retain
the torus and its normal derivative modulo tangent vectors. To see
this explicitly, precompose $G$ with
\[
   (\theta,r)\longmapsto(\theta+B(\theta)r,r),\qquad
   B=-(D_\theta G^\theta|_0)^{-1}D_rG^\theta|_0 .
\]
This change fixes the zero torus pointwise and induces the identity
on the normal quotient. It preserves the specified tangential value
and normal first jet of the pulled-back field, since the base
derivative of its normal value on the torus is zero. Now the angular
normal derivative of the composite vanishes. Dropping terms of order
two and higher in $r$ in the composite does not change \eqref{f:jet}:
on differentiating the pullback in a normal direction, the second
derivative of the map is evaluated with the other argument tangent
to the torus. Thus a formal fiber-affine $g$ solves \eqref{f:jet}
with $\Lambda=0$. Choose its coefficient means as a formal $\mu(t)$.

By the uniqueness part of Lemma~\ref{f:modify}, the finite analytic
map of modifying terms
\[
      (t,c_1,c_2,\nu,\kappa,q,d,\mu)\longmapsto \Lambda
\]
vanishes formally on these parameter series. Apply the real analytic
Artin approximation theorem \cite{Artin} to the finite
equations $\Lambda=0$ with independent variable $t$, translating
the constants of the other unknowns first. It gives convergent real
series solving the equations with the same constant terms. No
approximation theorem is being applied to the infinite collection
of Fourier coefficients. For all small $t>0$, \eqref{f:jet} with
zero modifying terms yields a genuine compact invariant torus of
the original field after undoing the rescaling, with both amplitudes
positive. These tori shrink to zero, contradicting attraction.
\end{proof}

\paragraph{Limit of the argument.}
If the ratio varies on the branch, the Fourier divisors for the
tangential equation vary as well. A complex parameter neighborhood
with the fixed estimates of Lemma~\ref{f:modify} is then unavailable.
Whitney smooth dependence on a Cantor set does not supply the
finite real analytic system used in the Artin step. Thus the result
leaves open nilpotent branches with varying ratio, and also the
general non-Diophantine case. Theorems~\ref{f:main} and \ref{f:size}
require only rational independence.

\section{Lyapunov functions and power bounds on maximal excursion}\label{f:lyap}
Return to the incommensurable frequencies in \eqref{f:spec}. The Diophantine assumption of Section~\ref{f:freq} is dropped. In this section assume the stronger isolation condition
\begin{equation}\label{f:iso}
 \text{there is no positive formal arc with }
 F_1\circ\gamma=F_2\circ\gamma=0 .
\end{equation}
By the proof of Proposition~\ref{f:test} this amounts to the two-term
version of \eqref{f:testineq}. No chart of type \eqref{f:branch} occurs.
Call a corner of two exceptional invariant faces \emph{of saddle-node
type with expanding strong direction} if, after exchanging coordinates
if necessary, the sign data in Section~\ref{add:arcs} are
\begin{equation}\label{f:sn}
        \alpha>0,\quad\beta=0,\quad B(0,v)=-b_0v^m+\cdots,\quad b_0>0 .
\end{equation}
The signs are taken on the lifted positive quadrant, using a positive
clock. A physical axis does not count as an exceptional face.

\begin{theorem}\label{f:dicho}
Assume \eqref{f:spec}, \eqref{f:iso} and that the origin is a real analytic
sink. For every prescribed finite integer $k\ge1$ it has a local strict
$C^k$ Lyapunov function definable in $\Ran$. Moreover, the following
statements are equivalent.
\begin{enumerate}
\item The resolution of Section~\ref{add:actions} has no corner \eqref{f:sn}.
\item For every finite $k\ge1$ there is a semialgebraic strict $C^k$
Lyapunov germ.
\item There is a continuous positive definite weak Lyapunov germ
definable in some polynomially bounded o-minimal expansion of the
real field.
\item For some $C,\eta>0$ the physical flow satisfies
$\sup_{t\ge0}|\Phi_t(p)|\le C|p|^\eta$ for all sufficiently small $p$.
\end{enumerate}
The equivalence is independent of the choices of resolution of the
specified kind. In (3) the same test results if one allows an arbitrary
local bi-Lipschitz change of chart fixing zero. A weak function is
nonincreasing on forward orbit segments. Strictness means negative
Lie derivative off zero.
\end{theorem}

\begin{proof}
\emph{An expanding strong direction forces logarithmic excursions.}
In a chart \eqref{f:sn}, for the true reduced action velocities on the
center graph, the bounds of Lemma~\ref{f:res} imply on a small square
\[
 c_1\le\dot u/u\le c_2,\qquad
           -C(v^m+u)\le\dot v/v\le -c_3v^m+C u .
\]
Choose a small fixed $v_0$ and then $u_1>0$ so small that the side
$v=v_0$ is inward for $u\le u_1$. Start with $u=e^{-L}$, $v=v_0$,
at any phases. The trajectory reaches $u_1$ after a reduced time
$S=O(L)$ with $\int_0^S u\,\dd t\le u_1/c_1$. It stays at $v>0$
by the lower bound. More precisely $Z_*=v^{-m}$ satisfies
$\dot Z_*\le m C(1+u Z_*)$. Gronwall's inequality gives
$Z_*(S)\le C'(1+L)$. Each segment is compactly contained off the
exceptional set, so the change back to physical time is legitimate.
Since $r$ is comparable to $u^av^b$ with $a,b>0$, the initial
physical norm is at most $C_4 e^{-aL/2}$ and the final one is at
least $c_4 (1+L)^{-b/(2m)}$. The center graph and finite coordinate
changes preserve the comparison constants. This excludes (4).

\emph{From definability to a power bound.}
For a weak function as in (3) take half its minimum on each small
sphere of radius $\rho$. By continuity, the corresponding sublevel
inside that sphere contains a ball of a positive definable radius
$d(\rho)$, using definable choice. It cannot reach the sphere from
that ball. Polynomial boundedness applied to $1/d(1/t)$ gives
$d(\rho)\ge c\rho^M$ eventually. This implies (4), also after
bi-Lipschitz coordinate changes by comparison of norms. Thus
$(2)\Rightarrow(3)\Rightarrow(4)\Rightarrow(1)$.

\emph{Families of arcs.}
We prove the positive assertions, giving details of the parameter
dependence. Work in $\Ran$ in general, or in the semialgebraic category
when (1) holds. Real constants are allowed. We use definable choice, monotonicity and finite differentiability cell decomposition as in \cite{vdD}. Use algebraic projective
blow-up charts and semialgebraic cuts, independent of parameters.
Local functions at ordinary one-face points can be taken polynomial:
replace $\exp P$ in $U$ by its Taylor polynomial to order greater
than $2m+2$ at the chart origin. The error in the logarithmic
derivative is $o(u^m+v^{2m})$ because the model vanishes there.
Take positive integer exponents at the ordinary corners.
In \eqref{f:exp} the same truncation is allowed for $V_*/v$.
Use levels $D_*=\log\epsilon$. These exponential corners are the
only local construction here requiring exponentials or logarithms.
At every block, levels move strictly outward with nonzero normal
speed as $\epsilon$ increases, and both end heights are strictly
increasing functions of $\epsilon$ with positive derivative.
For the exponential corner this follows in the coordinates
$(u,V_*)$ on cuts $u=\text{constant}$ and $V_*=\text{constant}$.
All statements hold for sufficiently small positive parameters.

For clarity about the strip coordinates, a compact regular subinterval
of any one exceptional face avoids subsequent blow-up centers in its
interior. In the chart where that face was created one can use
direction and a positive normal coordinate on any compact subinterval
of an affine direction chart. The real transition maps at ordinary
cuts are rational before any extra polynomial changes. Subdivide a
long strip into finitely many such strips, inserting small regular
blocks if needed. A regular tangent block has local transverse levels
$a=\epsilon(1+s)^P$ in an increasing coordinate $s$ near zero,
with $P$ large. A transverse block has levels $a=\epsilon$.
To adapt two end cuts that are graphs $s=s_i(a)$, use
$(s-s_0(a))/(s_1(a)-s_0(a))$ and retain $a$. The coordinate
changes and their inverses are analytic semialgebraic on small
strips. The same applies to a polynomial change at a corner.

On a tangent strip with prescribed end heights $h_0,h_1$ use
\[
 h(s)=(1+s)^P\big((1-s)h_0+s\,2^{-P}h_1\big),\quad 0\le s\le1,
\]
where $P$ is an integer with $P/2>C/c_0$ in the strip estimate
and $h_1>2^P h_0$. This gives the required logarithmic slope bound.
On a transverse strip use linear interpolation. Both choices have
positive parameter derivative whenever both end heights do.
In the reverse topological order choose the free block sizes as
functions of one parameter $t\downarrow0$. At an unconstrained
block take $\epsilon=t$ after a constant rescaling. At a constrained
block each outgoing edge gives an upper bound on $\epsilon$ obtained
by inverting the upstream height at a fixed small multiple of the
already chosen downstream height. Take $t$ times the product of those
bounds rescaled to be less than one. This defines analytic functions
for $t>0$ small with positive derivatives and satisfies all inequalities.
No solutions of nonalgebraic differential equations enter the
interpolations.

\emph{Definable smoothing preserving the parameter.}
At each seam, in strip coordinates let $h_-(s,t)$ and $h_+(s,t)$ be
the analytic extensions of the neighboring graphs, meeting at $s=0$.
Here $s$ is translated at the cut. For each fixed $t>0$ these extensions
exist on a neighborhood, possibly depending on $t$, by transversality
to the cut. The branches of implicit graphs are definable by local
uniqueness, taking the connected interval of continuation at the
given endpoint. Write $h_+-h_-=sG(s,t)$ with analytic definable
$G$ by removable division. For an integer $l>k+2$ choose a
semialgebraic $C^l$ function $M$ equal to $s_+=\max(s,0)$ outside
$[-1,1]$ with $0\le M'\le1$. For instance let $M'$ on this interval
be the normalized integral from $-1$ of $(1-s^2)^l$, and integrate
from $M(-1)=0$. Symmetry gives $M(1)=1$.
Use instead of the joined graph
\begin{equation}\label{f:smooth}
       h_-+\delta(t) M(s/\delta(t)) G(s,t).
\end{equation}
For $|s|\le\delta$ the slope differs from the convex combination
of the two slopes with weights $1-M',M'$ by $O(\delta |G_s|)$.
The parameter derivative differs from $\partial_t h_-$ by at most
$C(\delta|G_t|+|\delta'|\,|G|)$. Outside that strip the old graphs
are unchanged.

All tolerances in these two estimates can be taken definable.
For the sign test, bound the action error in the chart by the closed
ball of the monomial size in Lemma~\ref{f:res}, increasing its constant
once. Every earlier strict sign holds for all velocities in this
ball on sufficiently small blocks and strips. This uses solely the
displayed estimates, with the normalization order chosen before the
block parameters. It is consequently a definable sign test on the
finite model. At $s=0$ both slopes have a strict common margin for
all velocities in this ball, and $\partial_t h_->0$. By continuity
and definable choice there is a positive definable tolerance
$\sigma(t)\le1$ so that $\delta,|\delta'|<\sigma(t)$ suffice for
strictness, positive parameter speed, and containment in the seam
chart. One can also require the displacement to be smaller than $t$.
For example choose a small interval for the two analytic extensions
and then use suprema of $G,G_s,G_t$ and minima of the margins there.
To meet both tolerances, take a positive nondecreasing definable
$C^l$ minorant $b(t)\le\sigma(t)$ near zero and put
$\delta(t)=t^2 b(t)^2$. Such a minorant follows by one-variable
monotonicity and $C^l$ cell decomposition, using a small constant
if the lower limit is positive. Since $b$ is bounded and $b'$ is
eventually monotone, $t b'(t)\to0$ by integration on $[t/2,t]$ or
$[t,2t]$. Hence $|\delta'|/b\to0$. This proves all required claims
about \eqref{f:smooth}. The same construction at the finitely many
cuts remains within the selected structure.

The arcs now form a $C^l$ family with positive outward normal speed,
converging uniformly to $E$ on the resolution. They are nested:
on each block they are disjoint ordered levels, and on strips
and seam charts the graph heights increase. Equivalently a first
contact would contradict strict outward normal speed. Their projections
therefore foliate a punctured quadrant neighborhood, including the
axes, by the intermediate value theorem and the implicit function
theorem. The leaf parameter $s_0(x,y)$ is positive, definable, $C^l$
off the origin, tends to zero and extends locally across either
axis away from zero. Its differential is strictly negative on the
tested velocities.

\emph{Lifting to the full field.}
Use the full finite analytic normal coordinates of \eqref{f:nf}, not
a parametrization by a center graph. Write $z=(z_1,z_2)$ and
$S(z)=s_0(|z_1|^2,|z_2|^2)$. In $|w|\le 2|z|$ the same normalized
remainder estimate \eqref{f:err} holds with an enlarged fixed
constant, since the retained center terms are independent of $w$.
Thus $\dot S<0$ there off zero. In $|w|\ge |z|$,
$(|w|)^{\cdot}\le-\lambda |w|/2$ for small arguments. On the
overlap $(\log |z|)^{\cdot}=o(1)$ by the skew linear part, so
$|w|/|z|$ decreases strictly. Let
\[
 b_1(q)=q+\max_{|z|\le q} S(z),\qquad S(0)=0 .
\]
It is definable, tends to zero and has derivative at least one
where smooth. Shrink the interval so it is $C^l$ for $q>0$.
Take a nondecreasing semialgebraic $C^l$ cutoff $\chi$ equal to
zero up to one and one from two on. The function
\[
  W=(1-\chi(|w|/|z|))S(z)+\chi(|w|/|z|) b_1(|w|)
\]
with the evident value on $z=0$ is $C^l$ off zero, continuous and
positive definite. It decreases strictly: on the overlap
$b_1(|w|)\ge S(z)$ gives the correct sign to the derivative of
the cutoff. This avoids a definability assumption on a center graph.

\emph{Regularity at the origin.}
On a small fixed closed ball, maxima of all derivatives of $W$
through order $k$ on $W=s$ are finite definable functions of $s>0$
small. In the semialgebraic case these maxima are bounded by
$C s^{-M}$ for some $M$. A large integer power $W^p$ has all
derivatives of orders one through $k$ tending to zero, by the
chain rule with $p>k(M+1)$. In $\Ran$ the corresponding bound is
$E_j(1/s)$ for a fixed iterate $E_j$ of the exponential
\cite{vdDMexp,vdDMcorr}. Use $\exp(-E_{j+1}(1/W))$ instead. Indeed derivatives
of the outer scalar function through order $k$ are bounded by
the same decaying exponential times a fixed polynomial in
$1/s,E_1(1/s),\ldots,E_{j+1}(1/s)$, which still dominates the chain
rule factors in the sense of decay. Extension by zero is $C^k$
by induction using the mean value theorem. The scalar changes
are strictly increasing. Finally the finite normalizations may be
chosen polynomial with analytic semialgebraic local inverses. Pullback
preserves the claimed structures. This proves the theorem.
\end{proof}

\subsection{An explicit polynomial example with integer coefficients}
Here is an elementary model for the loss in \eqref{f:exp}. It also
demonstrates directly that allowing the exponential in
Theorem~\ref{f:dicho} can be necessary. Take $x=|z_1|^2$, $y=|z_2|^2$,
$w\in\R$ and
\begin{equation}\label{f:simplefield}
 \dot z_1=(i\omega_1+xy-x^3)z_1,\qquad
 \dot z_2=(i\omega_2+xy-x^3-y^2)z_2,\qquad
 \dot w=-w .
\end{equation}
All coefficients are integers for $\omega_1=1,\ \omega_2=2$.
The argument is identical for irrational ratio, e.g.\ $\omega_2=\sqrt2$,
in which case the example falls under Theorem~\ref{f:dicho}. The two
damping polynomials have no positive common branch.

\begin{proposition}\label{f:example}
For arbitrary real frequencies \eqref{f:simplefield} has a locally
asymptotically stable zero and a standard section. For each finite
$k\ge1$ it admits a strict $C^k$ Lyapunov germ in $\Ran$, but even a
continuous positive definite weak Lyapunov germ in any polynomially
bounded o-minimal expansion is impossible, including after any
bi-Lipschitz change of chart. For small $\delta>0$ the maximal
excursion from $|(z,w)|\le\delta$ is comparable to
$(\log(1/\delta))^{-1/2}$.
\end{proposition}
\begin{proof}
Divide the physical field by two for the following computations.
Then
\[
  \dot x=x(xy-x^3),\quad\dot y=y(xy-x^3-y^2),\quad
  (x/y)^{\cdot}=xy,\qquad (\log x-x/y)^{\cdot}=-x^3
\]
on the open quadrant. For an integer $n>k$ use
\[
    W_n=(x+y)^n e^{-n x/y}+e^{-(n+1)/x}+ w^2 ,
\]
where the first term is zero at $y=0$ and the second at $x=0$.
The first term is homogeneous of degree $2n$ in $z$ with smooth
angular part, so is $C^k$. Its derivative in the open quadrant is
\[
  -n(x+y)^n e^{-n x/y}\big(x^3+y^3/(x+y)\big).
\]
The second term has derivative $(n+1)e^{-(n+1)/x}(y-x^2)$.
Where this is positive one has $x/y\le1/x$. The ratio of the
positive derivative to the magnitude of the negative one is at most
$C_n e^{-1/x} x^{-n-3}$ for $y\le1$, and tends to zero.
Both axes have the required strict sign by direct restriction.
This proves the Lyapunov assertion and local asymptotic stability.
The positive levels are standard by strict increase along ordinary
rays (the angular ratio is constant on them). Smoothness off zero
for this last argument may be obtained on the central space $w=0$,
where $W_n$ is smooth off $z=0$, followed by interval thickening.
Alternatively the displayed function is $C^1$ and the radial
sections admit strict collar smoothing.

For the upper bound, if $x$ first reaches $X>x(0)$ it must have
$y\ge X^2$ there. Thus monotonicity of $x e^{-x/y}$ gives
$X e^{-1/X}\le\delta^2$. For $L=\log(1/\delta)$ large this excludes
$X=1/L$. Also $y$ cannot cross above $\max(y(0),\sup x)$ by its
equation. The axes and the stable variable satisfy the same bound.

For the reverse inequality start with $x(0)=y(0)=e^{-A}$ and $w=0$.
Put $p=x/y$, so $\dot p=xy$ and
\[
       \frac{\dd\log x}{\dd p}=1-xp .
\]
Until $x$ reaches $1/(8A)$ or $p$ reaches $3A$, this derivative is
at least $5/8$. The second event cannot occur first since
$-A+(5/8)(3A-1)>\log(1/(8A))$ for large $A$. One event occurs in
finite time since $\dot p=x^2/p\ge e^{-2A}/(3A)$ while both
thresholds are unmet. Taking $A=\log(2/\delta^2)$ proves the lower
bound. The first-exit argument for (3) in Theorem~\ref{f:dicho} now
rules out the indicated weak functions without any frequency
assumption.
\end{proof}

\section{Planar sinks with a characteristic trajectory}\label{f:planar}
The argument on the resolved quadrant gives a separate converse
theorem in the physical plane. Call an orbit characteristic if it
is nonconstant, tends to zero in forward time and its unit direction
has a limit.

\begin{theorem}\label{f:planarthm}
Let a real analytic planar vector field have an asymptotically stable
equilibrium and at least one characteristic orbit. Then it has a local
strict $\Ran$-definable $C^k$ Lyapunov function for each prescribed
finite $k\ge1$. Conditions (2), (3) and (4) of Theorem~\ref{f:dicho}
are equivalent for this field. They are also equivalent to absence
of \eqref{f:sn} in the circle resolution described below.
\end{theorem}
\begin{proof}
Blow up the physical origin using oriented directions. The exceptional
set is a subdivided circle instead of an interval. Resolve the
analytic planar field as in Lemma~\ref{f:res}, keeping the sign of
the original field on each real chart. Its zero is isolated. An
analytic common factor can have no strict real branch over the
punctured plane, since such a branch would consist of equilibria.
Here one can use the convergent plane curve resolution throughout.
In particular there are no exceptional patches \eqref{f:branch}.
The Euclidean norm pulls back to $u^a$ times a positive unit in a
face chart and to $u^a v^b$ times a positive unit at a corner.
The sign and arc arguments of Section~\ref{add:arcs} use only these properties
and apply directly to this field, with no phase error.
One can also work with finite polynomial models and high order
errors as in Lemma~\ref{f:res}.

We verify that the directed constraints on the heights may be made
acyclic. A transverse face removes the constraint on each of its
regular strips. If the entire exceptional circle is transverse,
a sufficiently small coordinate circle in the first blow-up is
already inward. A singularity in the interior of a tangent face
with nonzero tangential eigenvalue has two incident arrows both
entering or both leaving, which also breaks a directed circuit.
At a smooth point with zero tangential eigenvalue the normal
eigenvalue $\alpha$ is negative by the escape test. After a linear
shear the equations are
$\dot u=u(\alpha+O(u+|v|))$, $\dot v=O((u+|v|)^2)$.
Blow up this one point again. In $v=u z$ the new face has
$\dot z=-\alpha z$ at $u=0$, so a smooth point with two outgoing
arrows results. The two new corners in charts $u=|v|s$ have
nonzero eigenvalue $\alpha<0$ and zero eigenvalue along the old
face. Neither is of type \eqref{f:sn}. This step avoids any use of
the possibly nonalgebraic strong separatrix in joining the arcs.

It remains to exclude a consistently directed circle with only
corners, or no singularities at all. In the latter case the reduced
angular speed is bounded away from zero near the circle and every
orbit tending to zero goes around it repeatedly. In the former,
at each corner label the incoming face $u=0$ and the outgoing
one $v=0$. On $u=0$ the $v$ velocity is negative and on $v=0$
the $u$ velocity is positive. Consequently $\alpha\ge0,\ \beta\le0$
and at least one inequality is strict. If $\alpha>0$ the $u$
coordinate grows at a uniform positive logarithmic rate. If
$\alpha=0$, the center on $v=0$ has positive leading sign, so
\eqref{f:semi} gives a comparable $U$ with
$\dot U\ge c U^{m+1}$. In either case no interior orbit stays
forever at this corner. On a sufficiently small square the entry
side $v=v_0$ is strictly inward near $u=0$, and the exit side
$u=u_0$ is strictly outward near $v=0$. The part of either side
away from the exceptional set is avoided eventually by every
orbit tending to zero. Such an orbit must pass from each incoming
strip through the corner to the next strip; it cannot end inside
a regular strip because of the tangential speed bound in its clock.
On a transverse compact band off the divisor the clocks differ by
bounded positive factors, and along a regular tangent strip
$|\dot a/a|$ is bounded, so the divisor cannot be reached in finite
strip time. The same holds at invariant corners for both normal
coordinates. Repeated circuits follow. The map to the first circle
of directions is onto and collapses only the inserted intervals.
Repeated circuits preclude a limiting direction, in contradiction
with the assumed orbit.

Thus the matching is acyclic. The parameter and smoothing construction
of Theorem~\ref{f:dicho} gives a definable foliation by strictly inward
simple closed curves. Each is a small displacement of the resolved
circle toward its interior, with the corner pieces connecting the
adjacent strips. It winds once around the original origin, as follows
also by retracting each block onto its boundary interval on $E$.
The leaf parameter is a positive definite strict function, and the
last reparametrization in that proof gives the claimed finite
regularity. The logarithmic excursion argument at \eqref{f:sn} uses
the monomial for the norm directly, without the square root in the
action case. The power-bound argument is unchanged.
\end{proof}

\subsection{Planar degree five and integer extensions of degrees three and four}

\begin{proposition}\label{f:low}
The following planar vector field has integer coefficients:
\begin{equation}\label{f:quintic}
 \dot a=a(ab-a^4),\qquad \dot b=b(ab-a^4-b^2).
\end{equation}
It is a sink, and its maximum excursion from a ball of radius
$\delta$ has order $(\log(1/\delta))^{-1/2}$. There are also
integer-coefficient polynomial sinks on $\R^5$ of degree three
with one contracting eigenvalue and degree four with zero linear
part, both containing \eqref{f:quintic} on an invariant surface.
Each of the three examples admits local strict $\Ran$-definable
Lyapunov functions of every prescribed finite differentiability
class, but none admits a continuous positive definite weak one
in a polynomially bounded o-minimal expansion, even in bi-Lipschitz
coordinates. The five-dimensional sections are standard.
\end{proposition}
\begin{proof}
For $ab>0$ put $p=a/b$. Then $\dot p=ab$ and
$(\log|a|-p)^{\cdot}=-a^4$. At the first increase to $|a|=X$
one has $ab\ge X^4$, so $p\le X^{-2}$ and
$X e^{-1/X^2}\le\delta$. This excludes $X=(2/\log(1/\delta))^{1/2}$
for small $\delta$. Also $|b|$ cannot cross above
$\max(|b(0)|,\sup|a|)$. For $ab\le0$ both moduli are nonincreasing.
For a lower bound take $a(0)=b(0)=e^{-A}$ and $A$ large.
Until $a=(8A)^{-1/2}$ or $p=3A$ one has
\[
      \frac{\dd\log a}{\dd p}=1-a^2p\ge5/8 .
\]
As in Proposition~\ref{f:example} the amplitude threshold is reached
first in finite time, now using $\dot p=a^2/p$. This proves the
two-sided estimate, and rules out the weak functions by the
power-bound implication.

Here are explicit strict functions, also useful for the extensions.
Fix $n>k+1$. Choose a nonnegative semialgebraic $C^{k+2}$ function
$h$ on the line with $|h'|\le1$ and $h(p)=|p|$ for $|p|\ge1/4$.
One choice is $h(p)=2d M(p/d)-p$ with $d=1/4$ and $M$ as in
\eqref{f:smooth}. Put
\[
  U=(a^2+b^2)^n e^{-2n h(a/b)},\qquad
  D=e^{-K/a^2},\qquad K=8n+1 ,
\]
using zero for each expression on its missing axis. The first is
$C^k$ by homogeneity and angular regularity, the second is smooth.
In the formulas below write $P$ for the damping in place of $a^4$
in both equations. For $b\ne0$,
\[
 \frac{\dot U}{2n U}
   = -P+b^2\left[p(1-h'(p))-\frac{1}{1+p^2}\right]\le -P .
\]
The bracket is strictly negative. For $p\le0$ or $p\ge1/4$ this is
immediate and for $0<p<1/4$ use $p(1-h')\le1/2$.
Where $P\ge a^4/4$ and $\dot D>0$, one has $0<p\le4/a^2$
and $U\ge |a|^{2n}e^{-8n/a^2}$ for sufficiently small $|a|$.
Since $\dot D=2K D(ab-P)/a^2$, its positive part is then
$o(U a^4)$ uniformly for $|b|\le1$. On $b=0$ use the strict
decrease of $D$ when $a\ne0$ and $P\ge a^4/4$. Thus $U+D$ proves
attraction as well as stability for \eqref{f:quintic}.

For the extensions use coordinates $(a,b,w,s,t)$, set
$P=w^2$ in the two planar equations and put
\begin{equation}\label{f:lowext}
 \begin{gathered}
 \dot w=H(a^2-w)+2w(ab-w^2),\qquad
 \dot s=-s^3,\quad\dot t=-t^3 ,\\
 H=1\quad\text{or}\quad H=2(a^2+b^2+w^2).
 \end{gathered}
\end{equation}
Indeed $\zeta=w-a^2$ satisfies
$\dot\zeta=(-H+2ab-2w^2)\zeta$. Thus $\zeta=s=t=0$
is the indicated invariant surface. In a sufficiently small
neighborhood the coefficient is at most $-1/2$ in the cubic case
and at most $-(a^2+b^2+w^2)$ in the quartic case. Use
\[
            U+D+\zeta^2+s^2+t^2 .
\]
For $w^2\ge a^4/4$ the preceding estimate applies. When
$w^2<a^4/4$, one has $|\zeta|>a^2/2$. Consequently the negative
derivative of $\zeta^2$ has magnitude at least $c|a|^6$ for
$|a|$ small, which absorbs the possible positive derivative of
$D$ bounded by $2K e^{-K/a^2}/|a|$. The remaining zero-coordinate
cases follow by restriction. These functions are positive definite,
definable in $\Ran$ and strictly increasing along rays in the
coordinates $(a,b,\zeta,s,t)$. Their small levels bound $C^1$
disks, so the sections are standard by collar smoothing. The
obstruction persists on the invariant surface, whose parametrization
is locally bi-Lipschitz. These examples concern polynomially bounded
structures. They do not exclude $\Ran$.
\end{proof}

\begin{corollary}[Exact leading excursion]\label{f:sharp}
For a field in Euclidean coordinates define
\[
  \mathcal E_f(\delta)=
  \sup\{|\Phi_\tau(p)|:\ |p|\le\delta,\ \tau\ge0\},\qquad
  L=\log(1/\delta).
\]
In the original coordinates and Euclidean norms of
\eqref{f:quintic} and both extensions \eqref{f:lowext},
\[
        \lim_{\delta\downarrow0}\sqrt L\,\mathcal E_f(\delta)=1 .
\]
For \eqref{f:simplefield} the limit is $1/\sqrt2$.
\end{corollary}
\begin{proof}
On the planar invariant surface for $ab>0$ the variable $R=a^{-2}$
satisfies $\dd R/\dd p=-2R+2p$, where $p=a/b$. Thus
\[
 R=p-\tfrac12+(R_0-p_0+\tfrac12)e^{-2(p-p_0)}.
\]
For $a(0)=b(0)=\delta/2$, and the other coordinates on the
invariant surface, the initial norm is less than $\delta$.
The minimum of $R$ occurs at
$p_*=p_0+\tfrac12\log(2(R_0-p_0)+1)=L+O(1)$ and is $p_*$.
It is reached in finite time because $\dot p=1/(Rp)>0$ on this
finite segment. This proves the claimed lower bound in all three
cases.

For the upper bound consider $ab>0$. The identity
$(\log|a|-p)^{\cdot}=-P$ gives $|a|\le\delta e^p$.
In the extensions, the exact identity
$(\zeta/a^2)^{\cdot}=-H(\zeta/a^2)$ and the bound
$H\ge 4ab$ on a sufficiently small neighborhood imply
\[
   \frac{|\zeta(\tau)|}{a(\tau)^2}
       \le \frac{|\zeta(0)|}{a(0)^2}
                    \left|\frac{a(0)}{a(\tau)}\right|^4
       \le \frac{2\delta^3}{|a(\tau)|^4}.
\]
Stability keeps the orbit in this neighborhood. Fix $\epsilon>0$.
At a first hit of $|a|=X=(1+\epsilon)/\sqrt L$ one would have
$P\ge(1-o(1))X^4$ in all cases. Nonnegative growth requires
$ab\ge P$, hence $p\le (1+o(1))X^{-2}$. But
$p\ge\log(X/\delta)=L+O(\log L)$, a contradiction.
For $p\le\sqrt L$ one has $|b|\le\delta e^{\sqrt L}$ since
$(\log|b|)^{\cdot}\le\dot p$. For $p>\sqrt L$ one has
$|b|=|a|/p=O(1/L)$. The sign sectors $ab\le0$ have nonincreasing
moduli. Also $|w|\le a^2+2\delta$ by the $\zeta$ equation, and
$|s|,|t|\le\delta$. This proves the matching upper bound by
letting $\epsilon$ decrease.

For \eqref{f:simplefield} take $p=x/y$ in the open quadrant and use
$R=1/x$. Then $\dd R/\dd p=-R+p$, giving
$R=p-1+(R_0-p_0+1)e^{-(p-p_0)}$. For $x(0)=y(0)=\delta^2/2$
and $w=0$ the minimum $R=p_0+\log(R_0-p_0+1)=2L+O(1)$ is reached
in finite time. Conversely at a first hit
$x=(1+\epsilon)/(2L)$ one needs $p\le1/x$ and
$p\ge\log(x/\delta^2)=2L+O(\log L)$, which are incompatible.
The bounds $y\le\delta^2 e^{\sqrt L}$ for $p\le\sqrt L$ and
$y=x/p$ otherwise give $y=o(1/L)$. The axes follow directly.
This proves the last assertion.
\end{proof}

\begin{corollary}[Standard marked geometry and logarithmic excursion at resonance]\label{add:separation}
There is a polynomial five-dimensional sink with integer
coefficients, invertible linearization and semisimple resonance
$1:1$ for which the marked central pair is standard. The positive
saturation of each sufficiently small closed ball centered at zero
is globally subanalytically homeomorphic to $\Disk^5$ and hence
admits a collapsible definable triangulation. Nevertheless,
\[
  \mathcal E_f(\delta)\sim(2\log(1/\delta))^{-1/2}.
\]
It has strict $\Ran$-definable Lyapunov germs of every prescribed
finite differentiability class. Even after an arbitrary bi-Lipschitz
change of chart it admits no continuous positive definite weak
Lyapunov function in a polynomially bounded o-minimal expansion.
\end{corollary}
\begin{proof}
Set $\omega_1=\omega_2=1$ in \eqref{f:simplefield}. Real and
imaginary parts of the two equations have integer coefficients.
The two rotation blocks have determinant one and the last
eigenvalue is $-1$. Proposition~\ref{f:example} verifies
asymptotic stability and the assertions about Lyapunov functions
directly, since its calculation only uses the two squared
amplitudes. The explicit function $W_n$ there has positive ordinary
radial derivative off zero. Its restriction to $w=0$ therefore
gives the standard marked pair by Lemma~\ref{bg:lift}. In fact the
center equations are independent of $w$, so the same reduced test
works on any chosen center graph.

We give a direct description of the saturation. Write $\phi_t$ for
the flow of the two complex coordinates and $B_r^j$ for a closed
Euclidean ball. Let
\[
 K=\bigcup_{t\ge0}\Phi_t(B_r^5),\qquad
 D=\bigcup_{t\ge0}\phi_t(B_r^4).
\]
Take $r>0$ small. Uniform attraction puts all images of $B_r^5$
inside its interior after some common time $T$, and the same is true
on $w=0$. Both unions can be taken over $[0,T]$. They are compact
and globally subanalytic by analytic dependence of the flow on
a neighborhood of this compact cylinder.

First, for every $z\in D$ and $0\le b<1$, one has $bz\in\Int D$.
This holds on the axes since the nonzero amplitude there decreases.
In the open quadrant put $p=x/y$, where $x=|z_1|^2$ and $y=|z_2|^2$.
Along a segment from the initial ball to $z$, $p$ increases and
the action equation reduces to
\[
             \frac{dx}{dp}=x-px^2 .
\]
Indeed $\dot p=2xy$ in physical time. For $0<b<1$ solve this
scalar equation backwards from the same final $p$ with final value
$b^2x$. By uniqueness the new solution stays positive and strictly
below the original on the entire ratio interval. The upper bound
gives continuation and the zero solution prevents a zero at finite
$p$. Thus $y=x/p$ is also smaller, and the new initial point lies
strictly inside $B_r^4$. The new travel time is finite since both
actions are positive on the compact interval. Initial phases can be
chosen to give the prescribed final phases, since their velocities
are constant. The flow at this new fixed time is open near the new
initial point. This proves the assertion, including a segment of
zero length. Consequently the radial endpoint of $D$ is continuous
on $\Sphere^3$: compactness gives upper semicontinuity and the strict
interior property gives lower semicontinuity. Radial extension
yields a globally subanalytic homeomorphism
$g:\Disk^4\to D$ carrying interior to interior.

The projection of $K$ on the complex coordinates is $D$.
The fiber over $z$ is $[-h(z),h(z)]$, where
\[
 h(z)=\max\{e^{-t}(r^2-|a|^2)^{1/2}:
       a\in B_r^4,\ 0\le t\le T,\ \phi_t(a)=z\}.
\]
In fact the fifth coordinate evolves independently by multiplication
by $e^{-t}$. The maximum is globally subanalytic and upper
semicontinuous by compactness. At a positive maximum the initial
point is interior. Keeping the maximizing time fixed and varying
the initial point by the local inverse of $\phi_t$ proves lower
semicontinuity there, automatic at height zero. The height is
positive precisely on $\Int D$: an interior preimage gives both positive height and
an interior image under an open flow map. Every interior point has such a preimage by the strict contraction argument
applied to a slightly longer radius. The allowed time can be taken
in $[0,T]$, since any later image is already in the initial open ball.

It follows that the map on $\Disk^5$ given for $|u|<1$ by
\[
       (u,v)\longmapsto
       \left(g(u),\frac{v}{\sqrt{1-|u|^2}}h(g(u))\right)
\]
and by $(u,0)\mapsto(g(u),0)$ for $|u|=1$ is a globally subanalytic
homeomorphism onto $K$. Continuity at the rim follows from the
height tending to zero, and compactness turns the fiberwise
bijection into a homeomorphism. A simplex is semialgebraically
homeomorphic to a closed ball by radial projection from an interior
point. This gives a collapsible definable triangulation of $K$.

Finally, the last case in
Corollary~\ref{f:sharp} gives the stated asymptotic in the
original Euclidean norm. In particular
$\mathcal E_f(\delta)/\delta^\eta\to\infty$ for every $\eta>0$.
This also gives the weak-function obstruction directly by
the first-exit argument in Theorem~\ref{f:dicho}.
\end{proof}

\subsection{Converse statements without a prior attraction hypothesis}
An advantage of the absence of a common branch is that no dynamical
hypothesis is needed on a lower-dimensional family of tori.

\begin{corollary}[Stability, attraction and a common power margin]\label{f:robust}
Consider either of the following classes.
\begin{enumerate}
\item A $C^\infty$ germ in $\R^5$ with \eqref{f:spec}, both axial
damping series of finite order, and \eqref{f:iso}.
\item A $C^\infty$ planar germ having a characteristic orbit and
satisfying $|f(p)|\ge c|p|^d$ near zero for some $c,d>0$.
This includes analytic isolated zeros with such an orbit.
\end{enumerate}
For each fixed finite $k\ge1$, Lyapunov stability is equivalent both
to asymptotic stability and to the existence of a positive definite
$\Ran$-definable $C^k$ function $W$ with
\begin{equation}\label{f:margin}
       \nabla W(p)\cdot f(p)\le
          -c_1 |p|^L |\nabla W(p)|<0\qquad (0<|p|\ll1)
\end{equation}
for some finite $L$ and $c_1>0$. In these classes the power bound
on maximal excursion is equivalent to being able to take $W$
semialgebraic, and to existence of a continuous weak germ in a
polynomially bounded o-minimal expansion. A single such $W$ with
\eqref{f:margin} works for all perturbations pointwise bounded by
$c_1|p|^L/2$, including time-dependent ones.
\end{corollary}

\begin{proof}
Assume Lyapunov stability only. In the first class the axial orders
are supplied as assumptions. The sign part of Lemma~\ref{t:le:axis}
uses only stability, via the two escape tests. The resolution
and the sign tests of Section~\ref{add:arcs} then apply with no exceptional
patch. Every forbidden sign produced a finite trajectory segment
from arbitrarily small initial data to a fixed outer radius.
The construction of Theorem~\ref{f:dicho} consequently gives the
strict function before attraction has been deduced.

In the second class a real formal common zero arc of the two
components would violate the assumed inequality on sufficiently
long polynomial truncations of that arc, by Taylor's formula.
Use the formal resolution and high-order estimates of
Lemma~\ref{f:res} now on the oriented physical circle, with the
Euclidean radius in place of $x+y$. The Jacobian argument for the
errors is identical. In checking the directed circuit in
Theorem~\ref{f:planarthm} one needs only the given characteristic
orbit. At a corner the signs and escape rates persist by the
monomial estimates, and the repeated-circuit conclusion would
contradict its limiting direction. All other exclusions again use
only stability. Thus the same construction applies. The analytic
case satisfies the power lower bound by the real analytic
\L ojasiewicz inequality, or by resolving the sum of squares.

For the margin, fix the finite resolved charts and the finitely
many exponents $D$ needed in the sign tests. On the plane a ball
of velocity errors of radius $|p|^L$ is carried into the tested
monomial bounds by increasing $L$, by the same pole estimate.
For the five-dimensional construction, the finite normal change
has bounded derivative and inverse derivative. In $|w|\le 2|z|$
a physical velocity error $O(|p|^L)$ gives an action error bounded
by $C |z|^{L+1}$. In $|w|\ge |z|$ the estimate on $|w|$ and the
cutoff sign on the overlap persist for $L>1$. Choose $L$ large
enough for all these requirements and include twice the resulting
error allowance when setting up the family. The construction tests
all velocities in the resulting balls. Its final differential is
strictly negative on each ball, since the scalar reparametrizations
have strictly positive derivative off zero. Maximizing a linear
functional over the ball gives \eqref{f:margin}. Strict Lyapunov
descent on compact annuli gives asymptotic stability in the usual
way. Now the logarithmic lower bound and the definable first-exit
argument give the remaining equivalences. The final assertion
follows by Cauchy--Schwarz.
\end{proof}

\paragraph{Consequences for converse Lyapunov theorems.}
The quantifier over $k$ permits a different function for each $k$.
The conclusion includes finite-jet robustness of every stable germ
in these two classes, since identical sufficiently high jets give a
perturbation of order $o(|p|^L)$. It does not assert existence of a
single $C^\infty$ semialgebraic function. A power margin in the
normal direction and a power bound on the excursion are distinct
conditions, as the examples above illustrate.

\section{Analytic planar equilibria and their five-dimensional extensions}\label{sec:example}

We next consider the planar setting of a regular weighted polar cylinder. In this setting the scalar return decides attraction. Its partial-turn transfers will determine which functions can certify attraction in the original coordinates. We first prove the weighted converse theorem, then compare the nilpotent and cubic polynomial examples and their five-dimensional extensions.

\subsection{Weighted polar coordinates and the planar converse theorem}\label{subsec:planar-converse}

Let $p,q$ be positive integers, let $\delta_r(u,v)=(r^pu,r^qv)$, and let
$\Gamma$ be a compact real-analytic semialgebraic oval surrounding zero. Assume that each outgoing weighted ray meets $\Gamma$ once and transversely.
Choose a regular analytic parametrization $\xi(\theta)$ of $\Gamma$ with period $T$, traversing it once. In the punctured chart
\[
 (x,y)=\delta_r\xi(\theta),\qquad r>0,
\]
the maps between $(x,y)$ and $(r,\xi)$ are analytic and semialgebraic. The coordinate $\theta$ itself need not be semialgebraic as a function of $\xi$.
Suppose the analytic field takes the form
\begin{equation}\label{eq:weighted-cylinder}
 \dot\theta=r^\ell B(r,\theta),\qquad
 \frac{dr}{d\theta}=r b(r,\theta),\qquad B(0,\theta)>0,
\end{equation}
where $\ell\ge0$ is an integer and $b,B$ are analytic on a signed radial collar and periodic in $\theta$. The orientation can be chosen to make $B$ positive. For $p=q=1$, $\Gamma=\Sphere^1$, a sufficient condition in terms of the first ordinary homogeneous term $F_d$ is
\begin{equation}\label{eq:angular-nonvanishing}
             \det(\omega,F_d(\omega))\ne0\qquad(\omega\in\Sphere^1).
\end{equation}
In this case $\ell=d-1$. We use $U\asymp V$ for two positive quantities bounded above and below by constant multiples of one another. A globally subanalytic germ is a germ definable in $\R_{\rm an}$, the real field with restricted analytic functions \cite{vdD}.

\begin{theorem}[Weighted planar converse Lyapunov theorem]\label{thm:planar-converse}
Suppose \eqref{eq:weighted-cylinder} holds, possibly after a local analytic change of Cartesian coordinates. For each prescribed finite $k\ge1$, Lyapunov stability is equivalent to the existence in the original coordinates of a positive definite globally subanalytic $C^k$ function $V$ with $\Lie_f V\le0$. Asymptotic stability is equivalent to the same statement with $\Lie_f V<0$ off zero. In either stable case there is also a flat $C^\infty$ function of the corresponding sign definable in $\R_{\rm an,exp}$. At a center the constructed functions are first integrals. These conclusions hold for every isolated real-analytic planar monodromic nilpotent equilibrium with nonzero nilpotent linear part.
\end{theorem}

\begin{proof}
Let $R(\alpha;\theta,r)$ denote the radius after angular increment $\alpha$. Boundedness of $b$ gives $e^{-CT}r\le R\le e^{CT}r$ for $0\le\alpha\le T$. Analytic dependence on signed initial data and the scalar variational equation give an analytic transfer with $\partial_rR>0$, uniformly over one turn. Define
\begin{equation}\label{eq:turn-integral}
 P_\theta(r)=R(T;\theta,r),\qquad
 W(r,\theta)=\int_0^T R(\alpha;\theta,r)\,d\alpha .
\end{equation}
Adjoining the integral as a coordinate of the angular ODE shows that $W=r h(r,\theta)$ with $h$ analytic and uniformly positive. Local analytic expressions on a finite covering of the compact oval make $h$ globally subanalytic on a smaller collar in $(r,\xi)$. Put $D=\partial_\theta+r b\partial_r$. Shifting the integration interval gives
\begin{equation}\label{eq:angular-displacement}
 DW=P_\theta(r)-r,\qquad \Lie_f W=r^\ell B\big(P_\theta(r)-r\big).
\end{equation}
The return maps are conjugate by the increasing transfers $T_\theta(s)=R(\theta;0,s)$. Analyticity gives three possibilities on $r>0$ small. If $P_0(r)<r$, its iterates decrease to zero, and the bound within each turn gives stability and attraction. Each turn from positive radius takes finite physical time, while bounded angular speed prevents infinitely many turns in finite time. If $P_0$ is the identity, all nearby punctured trajectories are periodic. If $P_0(r)>r$, iterates of every sufficiently small positive radius eventually leave a fixed interval. This proves instability.

To check differentiability in Cartesian coordinates put $w_1=p,w_2=q$. Inverting the two columns $\partial_r(\delta_r\xi),\partial_\theta(\delta_r\xi)$ gives
\[
 \partial_{x_i}=r^{-w_i}\big(a_i(\theta)r\partial_r+b_i(\theta)\partial_\theta\big).
\]
The coefficients are analytic since $\det((p\xi_1,q\xi_2),\xi')$ never vanishes. Iteration shows that the derivative of multi-index $\nu$ of $r^NH(r,\theta)$, for an analytic collar function $H$, is $O(r^{N-p\nu_1-q\nu_2})$. Take $V=W^N$, $N>k\max(p,q)$. All derivatives through $k$ tend uniformly to zero. Continuous extension of these derivatives gives a $C^k$ germ with zero $k$-jet, by integrating the derivatives on line segments ending at zero, successively from order zero upward. Equation~\eqref{eq:angular-displacement} gives the required sign. For $V=\exp(-1/W)$ every differentiated expression is bounded by $C r^{-M}e^{-c/r}$ for some $C,M,c>0$ depending on the order. The extension is smooth, flat and definable in $\R_{\rm an,exp}$. A local analytic coordinate change and its inverse are restricted analytic on a sufficiently small compact neighborhood. The direct Lyapunov theorem proves the converses.

For the nilpotent assertion, straighten the first equation analytically to $\dot x=y$ using the first velocity as the second coordinate after a linear normalization. Write
\[
 \dot y=a(x)+b_0(x)y+y^2 c(x,y).
\]
Andreev's monodromy criterion \cite{Andreev}, in these coordinates, gives an integer $n\ge2$,
$a(x)=-A x^{2n-1}+O(x^{2n})$ with $A>0$, and $b_0(x)=b_*x^{n-1}+O(x^n)$ with $b_*^2<4nA$ (including $b_*=0$); see \cite[Theorem~22]{AGRsurvey} and \cite[Section~1.2]{GGG}. In $x=r\cos\theta$, $y=r^n\sin\theta$, remove the factor $r^{n-1}$ from the angular velocity. With $C=\cos\theta$, $S=\sin\theta$ its leading coefficient is
\[
 \frac{-A C^{2n}+b_* C^n S-n S^2}{C^2+nS^2}.
\]
The numerator is negative definite in $(C^n,S)$. Reversing the orientation gives \eqref{eq:weighted-cylinder}, since the radial equation also has a factor $r^n$ and the remaining coefficients extend analytically to signed $r$. This checks the hypotheses in the borderline case $b_*\ne0$ as well.
\end{proof}

Menini and Tornamb\`e \cite{MTnil} derive an asymptotic stability test for a class of nilpotent planar systems by constructing Darboux polynomials for a first approximation under dilation. The classical generalized polar reduction and analyticity of the return map are treated in \cite{GGG,GM}. Smooth Lyapunov functions for nilpotent families and obstructions to analytic integrability of nilpotent centers are discussed in \cite[Theorems~23--24, Proposition~31]{AGRsurvey}. The assertion above concerns the definability and the differentiability of a function after descent to the original plane. For an attracting focus, the function $W$ in \eqref{eq:turn-integral} has $\partial_r W>0$ and $DW<0$ on a sufficiently small punctured collar. A sufficiently high integral power as in the proof gives a strict $C^1$ function with the same levels. In the weighted coordinates these are radial graphs. Applying Lemma~\ref{bg:lift} and composing with the initial analytic coordinate change gives a time-preserving radial conjugacy analytic in both directions off zero.

\begin{corollary}[Perturbations of an attracting focus]\label{cor:planar-jet}
Suppose $P_0(r)-r=-\beta r^j+O(r^{j+1})$, $\beta>0$, $j\ge1$, and work in the weighted chart of \eqref{eq:weighted-cylinder}. For $N>\max(p,q)$ one has
\[
 W^N\asymp r^N,\qquad |\partial_{x_i} W^N|=O(r^{N-w_i}),\qquad
 -\Lie_f W^N\asymp r^{N-1+\ell+j}.
\]
Every locally $C^1$ perturbation $g$ with $g_i=o(r^{w_i-1+\ell+j})$ retains this strict $C^1$ Lyapunov function. In ordinary polar coordinates, $W^2$ works for $g=o(|x|^{d+j-1})$. For smooth perturbations the ordinary jet of order $d+j-1$ then suffices.
\end{corollary}

\begin{proof}
Writing $T_\theta(s)=a_\theta s+O(s^2)$ gives
$P_\theta(r)-r=-\beta a_\theta^{1-j}r^j+O(r^{j+1})$ uniformly in phase by conjugacy, with $a_\theta>0$. Multiply \eqref{eq:angular-displacement} by $NW^{N-1}$ and apply the derivative estimates in the proof of Theorem~\ref{thm:planar-converse}. Each perturbation product is $o(r^{N-1+\ell+j})$.
\end{proof}

\subsection{Which angular transfers admit a definable certificate?}\label{subsec:finite-transport}

Fix the Cartesian coordinates in \eqref{eq:weighted-cylinder} and an o-minimal expansion $\mathcal R$ of the ordered real field, allowing real parameters. Definability of a function of direction always refers to its graph over $\xi\in\Gamma$. This convention matters even for the ordinary circle. If a preliminary change of planar coordinates is used, conclusions for this fixed structure transfer through a change definable in $\mathcal R$.

Suppose the origin is an attracting focus and choose the ray $\theta=0$. Let $m$ be the order of its return displacement, so $P_0(s)=s-\beta s^m+O(s^{m+1})$, $\beta>0$. On a cut angular interval write the inverse of $T_\theta$ as
\begin{equation}\label{eq:inverse-turn-jet}
 S_\theta(r)=T_\theta^{-1}(r)=\sum_{j\ge1}a_j(\theta)r^j.
\end{equation}
For $j<m$ these coefficients are single-valued analytic functions on $\Gamma$. Indeed $T_{\theta+T}=T_\theta\circ P_0$ and $P_0^{-1}(s)=s+O(s^m)$. We denote these functions by $a_j(\xi)$.

\begin{theorem}[Finite criterion for a prescribed o-minimal structure]\label{thm:finite-transport}
For a focus as above the following three properties are equivalent.
\begin{enumerate}
\item There is a continuous positive definite $\mathcal R$-definable weak Lyapunov germ.
\item Each of $a_1,\ldots,a_{m-1}$ in \eqref{eq:inverse-turn-jet} is $\mathcal R$-definable.
\item For each prescribed finite $k\ge1$ there is a positive definite $\mathcal R$-definable $C^k$ germ with strictly negative Lie derivative off zero.
\end{enumerate}
For $m=1$ the list in the second condition is empty. If one of these angular coefficients is not semialgebraic, every smooth positive definite weak Lyapunov germ is flat at the origin.
\end{theorem}

\begin{proof}
Suppose $V$ satisfies the first condition. The restriction $v(s)=V(\delta_s\xi(0))$ is positive for $s>0$ with limit zero. By o-minimal monotonicity it is strictly increasing on a smaller interval. After restriction, the ranges permit the normalization
$J(r,\xi)=v^{-1}(V(\delta_r\xi))$. Along the part of a turn from the section point of radius $s$ to its next return, weak monotonicity gives
\begin{equation}\label{eq:normalized-squeeze}
 P_0(s)\le J(T_\theta(s),\xi(\theta))\le s
 \qquad(0\le\theta\le T).
\end{equation}
The transfers and their inverses are uniformly comparable to the radius. Thus $J(r,\xi)=S_\theta(r)+O(r^m)$ uniformly on the cut. For $j<m$, subtract the already recovered lower-degree terms from $J$, divide by $r^j$, and take the limit at $0^+$. Induction gives $a_j$ as a definable function by the quantified limit condition. The two endpoint values agree as observed above.

For the converse use the analytic collar function $W$ from \eqref{eq:turn-integral}. With $w(s)=W(s,0)$ put $J_*(r,\theta)=w^{-1}(W(r,\theta))$. It is periodic, $J_*(r,0)=r$, and its radial derivative is uniformly positive. By \eqref{eq:angular-displacement} and conjugation of the displacement there are positive constants $c_1,c_2$ with
\[
             -c_2 r^m\le D J_*\le -c_1 r^m .
\]
Here $D$ denotes angular differentiation along a trajectory as in the preceding proof. Integrating over a partial turn gives $J_*=S_\theta+O(r^m)$, hence
\[
 J_*(r,\theta)=\sum_{j<m}a_j(\xi)r^j+e(\xi)r^m+O(r^{m+1}).
\]
The coefficient $e$ is analytic and single valued on $\Gamma$. The differentiated remainder under $D$ is still $O(r^{m+1})$, since $D$ is tangent to $r=0$. Approximate $e$ in $C^1(\Gamma)$ by the restriction of a polynomial $Q$ in the two coordinates of $\xi$. Such approximation follows by extending $e$ smoothly to a box and applying polynomial $C^1$ approximation there. Replacing $e$ by $Q$ changes the order-$m$ term of $DJ_*$ by at most
$C\|Q-e\|_{C^1}r^m$, since $D(r^m)=m b r^m$. Take this error smaller than $c_1 r^m/2$ and shrink the collar to absorb the remainder. The function
\[
               J_Q=\sum_{j<m}a_j(\xi)r^j+Q(\xi)r^m
\]
then satisfies $D J_Q<0$ and $J_Q\asymp r$. For $m=1$ choose the approximation also small enough to preserve the positive minimum of $e=\partial_r J_*(0,\cdot)$. By hypothesis $J_Q$ is definable in $\mathcal R$. Raising it to an integer power $N>k\max(p,q)$ gives the third condition by the Cartesian derivative bound. Strict descent implies weak monotonicity.

Finally suppose a smooth weak $V$ is nonflat, without any definability assumption. If its section trace $v$ were flat, weak monotonicity would give $0\le V(\delta_r\xi)\le v(S_\theta(r))=O(r^M)$ uniformly for every $M$. Since $|(x,y)|\ge c r^{\max(p,q)}$, this would force $V$ to be flat. Hence $v(s)=s^d h(s)$, $d\ge1$, $h(0)>0$, with $h$ smooth. It is increasing for small positive $s$ and \eqref{eq:normalized-squeeze} applies again. Even for $m=1$, $P_0'(0)>0$, so $V(\delta_r\xi)\asymp r^d$ uniformly. Smooth division gives $V(\delta_r\xi)=r^d H(r,\xi)$ with $H(0,\xi)>0$. Every radial Taylor coefficient of $H$ is a polynomial restricted to $\Gamma$, obtained from the finite weighted Taylor terms of $V$. If $L(s)=s h(s)^{1/d}$, then $J=L^{-1}(r H(r,\xi)^{1/d})$. Each of its radial Taylor coefficients is semialgebraic: at any finite order only real constants from $L^{-1}$ and polynomial operations, division by a nonzero factor, and a positive $d$th root of $H(0,\xi)$ occur. The squeeze identifies these coefficients through degree $m-1$ with $a_j$. This proves the flatness assertion.
\end{proof}

The criterion uses functions on an oval rather than just the scalar coefficients of a full return. They can be computed successively: insert \eqref{eq:inverse-turn-jet} and the radial Taylor expansion of $b$ into $D S_\theta=0$, with $S_0(r)=r$. A finite number of linear equations and angular integrations gives the list for a specified return order. Definability of their solutions is a separate condition. At a center $P_0=\mathrm{id}$, the squeeze is an equality on each orbit, so a continuous $\mathcal R$-definable weak function exists exactly when the full normalized first integral $S_\theta(r)$ is definable in these coordinates.

\begin{corollary}[Smooth certificates in a prescribed structure]\label{cor:smooth-transfer}
Suppose \eqref{eq:weighted-cylinder} holds in the given coordinates at an attracting focus and at least one of $a_1,\ldots,a_{m-1}$ is not semialgebraic. In any o-minimal expansion $\mathcal R$ of the ordered real field the following are equivalent.
\begin{enumerate}
\item A positive definite $\mathcal R$-definable $C^\infty$ weak Lyapunov germ exists.
\item A positive definite $\mathcal R$-definable $C^\infty$ strict Lyapunov germ exists.
\item $\mathcal R$ defines all $a_1,\ldots,a_{m-1}$ on the oval and the full real exponential.
\end{enumerate}
\end{corollary}
\begin{proof}
Theorem~\ref{thm:finite-transport} recovers every listed coefficient and forces any smooth weak germ $V$ to be flat. Its positive trace $v(s)=V(\delta_s\xi(0))$ on the section is definable and flat at zero. The definable germ $1/v(1/t)$ exceeds every power of $t$ for sufficiently large $t$. By Miller's growth dichotomy \cite{Miller} the full exponential is definable. Conversely the proof of Theorem~\ref{thm:finite-transport} constructs a definable $J_Q\asymp r$ with $DJ_Q<0$. These angular coefficients and the polynomial correction are analytic on the compact oval. At each fixed derivative order, conversion to Cartesian coordinates introduces only finitely many negative powers of $r$ by the weighted estimate in the proof of Theorem~\ref{thm:planar-converse}. All derivatives of $\exp(-1/J_Q)$ are consequently bounded by $C r^{-M}\exp(-c/r)$ for suitable order-dependent $C,M$ and some $c>0$. They extend by zero at the origin and vanish there to every order, since $|(x,y)|\ge c' r^{\max(p,q)}$. The resulting germ is smooth, positive definite, definable and strictly decreasing. A strict function is weak.
\end{proof}

\subsection{A nilpotent obstruction at arbitrarily high order}\label{subsec:nilpotent-obstruction}

Angular primitives involving arcsine already occur in the cyclicity calculations of Garc\'ia and Shafer \cite{GSnil}. Here their occurrence in an inverse transfer imposes a necessary condition on every weak Lyapunov function in a given structure. The leading Hamiltonian can have polynomial closed levels while a higher angular coefficient precludes every continuous semialgebraic weak function. Put $H=x^4+2y^2$, $E=(x,2y)$, and for $h\in\mathbb Z_{\ge0}$ and $c\in\R$ set
\begin{equation}\label{eq:nil-family}
 X_{h,c}=(-y,x^3)+\big(c x^{4h+5}-(x^2+H)H^{h+1}\big)E.
\end{equation}
By a restricted sine we mean the sine germ on a neighborhood of zero.

\begin{theorem}[Nilpotent foci with the same leading return displacement]\label{thm:nil-obstruction}
For every $h$ and $c$, the origin of \eqref{eq:nil-family} is an attracting nilpotent focus. On the positive $x$-axis its return map satisfies
\[
                 P(s)=s-\beta s^{4h+6}+O(s^{4h+7})
\]
with the same $\beta>0$ for all $h,c$. At fixed $h$ the leading displacement is independent of $c$. Varying $h$ changes its order. For $c=0$ the polynomial $H$ is strict. For $c\ne0$ the following assertions hold in the given coordinates.
\begin{enumerate}
\item An o-minimal expansion admits a continuous positive definite weak function exactly when it defines the restricted sine. In that case it admits a strict $C^k$ function for every finite $k$.
\item Every smooth positive definite weak function is flat. A smooth definable strict function exists exactly when the structure defines both the restricted sine and the full exponential.
\end{enumerate}
For $c\ne0$ the first nonsemialgebraic transfer coefficient is exactly the last coefficient required by Theorem~\ref{thm:finite-transport}, at degree $4h+5$. The cutoff $m-1$ is therefore sharp at arbitrarily large orders. For every prescribed ordinary jet order there are two polynomial nilpotent sinks agreeing through that order, one with a strict polynomial function and one without a continuous semialgebraic weak function.
\end{theorem}

\begin{proof}
Parametrize $\Gamma=\{C^4+2S^2=1\}$ by $C'=-S$, $S'=C^3$, starting at $(1,0)$. This nonvanishing analytic field on a compact oval has period $T$. In $x=rC$, $y=r^2 S$ the Hamiltonian part has $\dot r=0$, $\dot\theta=r$ and $E=r\partial_r$. Thus, writing $j=4h+5$, $m=j+1$,
\[
                    r'=c C^j r^j-C^2r^m-r^{m+2},
\]
where the prime is angular time. Define the periodic analytic primitive
\[
 I(\theta)=\int_0^\theta C(v)^j\,dv
       = F_h(S(\theta)),\qquad
 F_h(s)=\int_0^s(1-2v^2)^{h+1/2}\,dv.
\]
The identity holds round the whole oval because $S'=C^3$ and
$(1-2S^2)^{h+1/2}=C^{4h+2}$. In particular $I(0)=I(T)=0$. The coordinate
\[
 U=r\big(1+(j-1)c I(\theta)r^{j-1}\big)^{-1/(j-1)}
\]
is analytic on a small signed collar with $\partial_r U>0$. It is the inverse transfer of the equation with the damping term omitted, as follows by differentiating $r^{1-j}$. For the full equation,
\[
 DU=-(C^2 r^m+r^{m+2})\partial_r U=-C^2 U^m+O(U^{m+2}).
\]
Over any arc of length at most $T$, $U$ changes by $O(U(0)^m)$. Integration over one turn, with $U=r$ on the section, gives $\beta=\int_0^T C(\theta)^2\,d\theta>0$ and proves attraction. The exact derivative is strictly negative even at $C=0$. Integration over a partial turn also shows that the inverse transfer of the full equation agrees with $U$ through order $m-1$. Consequently $a_1=1$, $a_2=\cdots=a_{j-1}=0$, and $a_j=-cF_h(S)$ at $j=m-1$. For $c=0$, $\Lie_{X_{h,0}}H=-4(x^2+H)H^{h+2}$.

On putting $t=\sqrt2\,s$, the primitive $F_h$ is an algebraic function of $t$ plus a nonzero constant multiple of $\arcsin t$. Indeed, if $K_a(t)=\int_0^t(1-z^2)^a\,dz$, differentiation gives
\[
 (2a+1)K_a(t)=t(1-t^2)^a+2a K_{a-1}(t).
\]
Starting at $a=h+1/2$ and ending with $K_{-1/2}=\arcsin$ gives a positive coefficient. On the arc near $(1,0)$, $C=(1-2S^2)^{1/4}$, so definability of the degree-$j$ coefficient forces definability of the germ of $\arcsin$, equivalently the restricted sine, by local inversion. Conversely this germ defines $\arcsin$ on $[-1,1]$: repeatedly replace $t$ by $t/\sqrt{2(1+\sqrt{1-t^2})}$, the sine of half its principal arcsine, until the image is in the given interval, and multiply the resulting angle by the corresponding power of two. Hence the explicit $U$ is definable. Its large integer powers descend to strict $C^k$ functions by the weighted estimate.

The arcsine germ is not semialgebraic. Otherwise its inverse sine germ would satisfy a nonzero polynomial relation $Q(t,\sin t)=0$ on an interval and hence on the real line by analyticity. For every $v\in(-1,1)$ the polynomial $Q(\cdot,v)$ would then have infinitely many zeros, forcing all coefficients to vanish. Theorem~\ref{thm:finite-transport} gives flatness of every smooth weak function. Corollary~\ref{cor:smooth-transfer} gives the smooth definability assertion. Finally $X_{h,c}-X_{h,0}=c x^{4h+5}E$ is homogeneous of ordinary degree $4h+6$. Choosing $h$ sufficiently large proves the jet statement.
\end{proof}

For the five-dimensional spectral classes $s=0,1$, take the direct product of \eqref{eq:nil-family} with three scalar equations, $s$ of them $\dot z_i=-z_i$ and the others $\dot z_i=-z_i^3$. For $c=0$, $H+|z|^2$ is a strict polynomial function. For $c\ne0$, restriction to $z=0$ rules out continuous semialgebraic weak functions. A sufficiently high power of $U$, plus $|z|^2$, gives a strict globally subanalytic $C^k$ function for any prescribed finite $k$. Under the dilations $(x,y,z)\mapsto(\lambda x,\lambda^2y,\lambda z)$ the derivative at $\lambda=1$ of either chosen certificate is positive off zero, since $H$ has weight four and $\partial_r U>0$. Thus the radial test in Section~\ref{bg:inputs} gives standard smooth sections in both cases. Within each of the two spectral classes this separation occurs for pairs with an arbitrarily long common ordinary jet.

\subsection{The minimum planar field degree}\label{subsec:min-degree}

Global polynomial certification already fails in degree two \cite{AKP}. For local certification, Ahmadi and El Khadir asked whether a rational function always exists for a locally asymptotically stable polynomial field with rational coefficients \cite{AEK}. Their degree-seven example admits a rational certificate, as does the homogeneous cubic of Liu and Fitzsimmons \cite{LF}. A rational certificate here may extend continuously to the origin even if its denominator vanishes there.

\begin{theorem}[Sharp degree for a local algebraic obstruction]\label{thm:min-degree}
Every locally asymptotically stable equilibrium of a real planar polynomial field of degree at most two admits a local strict polynomial Lyapunov function. The integer cubic
\begin{equation}\label{eq:cubic-nil}
 \dot x=y+x^2-(x^2+y^2)x,\qquad
 \dot y=2xy-2x^3-2(x^2+y^2)y
\end{equation}
has a globally asymptotically stable origin and admits no local continuous semialgebraic positive definite weak Lyapunov function. Every smooth positive definite weak Lyapunov germ for this field is flat. Consequently three is the minimum planar field degree for failure of a local rational certificate, and also for failure of a continuous semialgebraic weak certificate.
\end{theorem}

\begin{proof}
First translate the sink to the origin and write $F$ for the field and $\Phi_t$ for its flow. Its planar index is $+1$. Indeed, take a small closed ball in the basin. Uniform attraction takes it strictly inside itself at a sufficiently large time $T$. On its boundary $\operatorname{id}-\Phi_t$ never vanishes for $t>0$, since a nonstationary periodic orbit cannot be in the basin. At time $T$ the degree is that of the identity by straight-line homotopy. As $t\downarrow0$, $(\operatorname{id}-\Phi_t)/t$ converges uniformly to $-F$ on the boundary. Since $-I$ preserves orientation in the plane, the index follows. Stability also excludes eigenvalues with positive real part.

If $DF(0)$ is Hurwitz, the positive quadratic solution of the linear Lyapunov equation gives strict descent near zero. Suppose next that the eigenvalues are $\pm i\omega$, $\omega>0$. In ordinary polar coordinates after a linear change, the signed radial return $P(s)$ is analytic, since the angular speed is bounded away from zero. Attraction gives $P(s)<s$ for small $s>0$. Let $d$ be the finite order of $P(s)-s$. Apply finite Poincar\'e--Dulac normalization through degree $d$. In complex coordinates only the resonant monomials $z|z|^{2j}$ remain, with remainder $O(|z|^{d+1})$. Indeed, at degree $n$ the homological operator on $z^p\bar z^q$ multiplies by $i\omega(p-q-1)$, so each nonresonant monomial can be removed by a polynomial coordinate change tangent to the identity. The displacement order and sign are invariant under a change of section coordinate with positive derivative. This applies also to the transported ray: its angular graph in signed polar coordinates is analytic, and transfer back to angle zero is analytic with positive radial derivative. If all resonant radial coefficients through degree $d$ vanished, the normalized equation would have $dr/d\theta=O(r^{d+1})$, contradicting the definition of $d$. The first nonzero real part of a resonant coefficient has the sign of the first displacement by integration over a turn. Thus it is negative and its monomial has degree $d$. The squared norm in the new coordinates pulls back to an analytic $A$ with positive definite Hessian and $\Lie_F A\le-c|X|^{d+1}$. Its Taylor polynomial of degree $d+1$ has the same properties locally, because $F(X)=O(|X|)$.

Suppose that the eigenvalues are $0,-\lambda$, $\lambda>0$. In real diagonal coordinates write $F=(P,Q)$ and solve $Q(x,\phi(x))=0$, with $\phi(x)=O(x^2)$ analytic. Set $p(x)=P(x,\phi(x))$. It is a nonzero germ by isolation. The orientation-preserving local coordinates $(x,v)=(x,-Q(x,y))$ express the map whose degree is the index as $(\widetilde P(x,v),-v)$. Replacing its first component by $p(x)$ through a linear homotopy introduces no common zero except the origin. Hence $1=-\deg_0 p$, and $p(x)=-a x^j+O(x^{j+1})$ for an odd $j\ge3$, $a>0$. In $w=y-\phi(x)$ the equations read
\[
 \dot x=p(x)+O((|x|+|w|)|w|),\qquad
 \dot w=(-\lambda+o(1))w-\phi'(x)p(x).
\]
Here $P_y(0)=0$ and $Q_y(0)=-\lambda$. For $A=x^{j+1}+w^2$, the two diagonal contributions to $\dot A$ have leading terms $-(j+1)a x^{2j}$ and $-2\lambda w^2$. The remaining mixed terms are $o(1)|x|^j|w|$ and are absorbed by these squares. In the original coordinates $A\ge c|X|^{j+1}$ and $-\Lie_F A\ge c'|X|^{2j}$ on a small ball. Taylor truncation through degree $2j$ preserves positivity and strict descent.

For a double zero eigenvalue with nonzero nilpotent linear part a field of degree at most two has the form
\[
 \dot x=y+a x^2+bxy+cy^2,\qquad \dot y=d x^2+e xy+fy^2.
\]
If $d=0$, the line $y=0$ is invariant and its equation $\dot x=ax^2$ excludes a sink. If $d\ne0$, on the nullcline of the first component one has $y=O(x^2)$, and the second component has the sign of $d$ away from zero. Arbitrarily small target values $(0,-\operatorname{sgn}(d)\epsilon)$ are therefore omitted locally. The local degree is zero, contradicting the index. With zero linear part an isolated equilibrium would have an even homogeneous quadratic field on a small circle. Its normalized angular map factors through the two-fold antipodal quotient, so its degree is even. This exhausts the possible linearizations.

For the cubic field in the statement put $u=x^2$, $v=y$, $q=x^2+y^2$, $\rho=(u^2+v^2)^{1/2}$ and $\varphi=\arg(u+iv)\in[-\pi/2,\pi/2]$. This branch is locally analytic off zero, including on the two boundary rays. Direct substitution yields
\[
 \dot u=2x(u+v)-2qu,\quad \dot v=2x(v-u)-2qv,\quad
 \dot\rho=2(x-q)\rho,\quad \dot\varphi=-2x.
\]
Thus $I=\rho e^\varphi$, extended continuously by zero, satisfies $\dot I=-2q I$. It lies between $e^{-\pi/2}\rho$ and $e^{\pi/2}\rho$. Compact invariant sublevels give forward completeness and stability. On each annulus $0<a\le I\le b$, $q$ has a positive minimum, yielding convergence of every orbit to zero.

With dilation $(x,y)=(rC,r^2 S)$ and $\Gamma=\{C^4+S^2=1\}$, the weighted principal field is $F_0=(y+x^2,2xy-2x^3)$. The determinant $\det((x,2y),F_0)=-2(x^4+y^2)$ gives a regular angular reduction. The damping $-q(x,2y)$ is purely radial. Parametrize the oval in the direction of the principal flow, starting at $(1,0)$, so that $\dot\theta=r B_0(\theta)$ with $B_0>0$. The function $I$ is a first integral of $F_0$, is homogeneous of weight two and equals $x^2$ on the positive axis. Set $a(\theta)=\sqrt{I(C,S)}>0$ and $\sigma=\sqrt I=r a(\theta)$. Then
\[
 \frac{d\sigma}{d\theta}
 =-\frac{C^2}{a B_0}\sigma^2-\frac{S^2}{a^3 B_0}\sigma^4 .
\]
Thus the return in the positive axis coordinate is $s-\beta s^2+O(s^3)$ with $\beta=\int_0^T C^2/(a B_0)\,d\theta>0$. Uniformly over a partial turn, $\sigma=s+O(s^2)$ for initial radius $s$. Hence $m=2$, and the single mandatory coefficient in Theorem~\ref{thm:finite-transport} is $a_1(\xi)=\sqrt{I(\xi)}$.

If $a_1$ were semialgebraic, weighted homogeneity and the semialgebraic radial coordinate would make $I$ semialgebraic. In $(u,v)$ its unit level, restricted to $u>0$, is the arc $e^{-\varphi}(\cos\varphi,\sin\varphi)$, $|\varphi|<\pi/2$. This polynomial image of the corresponding level in $(x,y)$ would be a one-dimensional semialgebraic set, hence satisfy a nonzero polynomial equation \cite{BCR}. Analytic continuation in the real parameter gives the equation for every $\varphi\in\R$. Substitution of $\varphi_0+2\pi k$ makes the restriction of the polynomial to each ray vanish at infinitely many radii. It must vanish identically, a contradiction. Theorem~\ref{thm:finite-transport} gives nonexistence and smooth flatness. A local rational Lyapunov function continuously extended at the origin has a semialgebraic graph, so the example also excludes it.
\end{proof}

The cubic tests just one compulsory angular coefficient. The following quintic example has zero linear part and additionally distinguishes restricted exponential definability and persistence under five-dimensional perturbations.

\subsection{Damped cubic centers and semialgebraic functions}

For the damped cubic centers below, the one-turn construction gives a globally subanalytic Lyapunov function. To determine when a semialgebraic function is possible, we use a directional limit that applies even to a continuous weak Lyapunov function.

Let $F_3$ be a homogeneous cubic planar polynomial field with polar form
\begin{equation}\label{eq:cubic-center}
 \dot r=r^3 a(\theta),\qquad \dot\theta=r^2 b(\theta),\qquad
 b>0,\qquad \int_0^{2\pi}\frac{a(\varphi)}{b(\varphi)}\,d\varphi=0.
\end{equation}
For an integer $\ell\ge2$ consider the damped field
\begin{equation}\label{eq:damped-center}
 \dot u=F_3(u)-|u|^{2\ell}u .
\end{equation}
The positive function
\begin{equation}\label{eq:radial-multiplier}
 m(\theta)=\exp\left(\int_0^\theta\frac{a(\varphi)}{b(\varphi)}\,d\varphi\right)
\end{equation}
is $2\pi$-periodic by \eqref{eq:cubic-center} and is regarded as a function on $\Sphere^1$.

\begin{lemma}[Directional asymptotics]\label{lem:angular-limit}
Let $w$ be a continuous weak Lyapunov function for \eqref{eq:damped-center}. Suppose that for some $\theta_0$, $A>0$, and $\kappa>0$,
\begin{equation}\label{eq:axis-asymptotic}
 w(\rho\omega(\theta_0))=A\rho^\kappa+o(\rho^\kappa)
 \quad(\rho\downarrow0).
\end{equation}
Then for every $\theta$,
\begin{equation}\label{eq:angular-limit}
 \lim_{r\downarrow0}\frac{w(r\omega(\theta))}{r^\kappa}
   =A\left(\frac{m(\theta_0)}{m(\theta)}\right)^\kappa.
\end{equation}
\end{lemma}

\begin{proof}
With angle as the independent variable,
\[
 \frac{dr}{d\theta}=\frac{a(\theta)}{b(\theta)}r
                   -\frac{r^{2\ell-1}}{b(\theta)} .
\]
Let $R_\theta(\rho)$ denote the solution with $R_{\theta_0}(\rho)=\rho$. For all sufficiently small $\rho>0$, it stays positive and uniformly small for $\theta_0\le\theta\le\theta_0+2\pi$. This follows from uniqueness and continuous dependence at the zero solution. Each such turn takes finite forward time because $r^2b(\theta)$ is bounded below by a positive constant along that turn for fixed $\rho$. The linear variational equation at $\rho=0$ gives
\[
 \lim_{\rho\downarrow0}\frac{R_\theta(\rho)}{\rho}
   =\partial_\rho R_\theta(0)=\frac{m(\theta)}{m(\theta_0)}.
\]
At $\theta=\theta_0+2\pi$ the limit is one. Along the turn, monotonicity gives
\[
 w(R_{\theta_0+2\pi}(\rho)\omega(\theta_0))
 \le w(R_\theta(\rho)\omega(\theta))
 \le w(\rho\omega(\theta_0)).
\]
Both bounds divided by $\rho^\kappa$ tend to $A$ by \eqref{eq:axis-asymptotic}. For each angle, the map $\rho\mapsto R_\theta(\rho)$ is locally invertible at zero with positive derivative. Dividing by $R_\theta(\rho)^\kappa$ and using this inverse proves \eqref{eq:angular-limit}.
\end{proof}

\begin{proposition}[Semialgebraic weak Lyapunov functions]\label{prop:angular}
The origin of \eqref{eq:damped-center} is globally asymptotically stable. It admits a continuous semialgebraic weak Lyapunov function near zero if and only if $m$ in \eqref{eq:radial-multiplier} is semialgebraic on $\Sphere^1$.
\end{proposition}

\begin{proof}
The function $I=r/m(\theta)$ extends continuously by zero, is comparable to $r$, and satisfies $\dot I=-r^{2\ell} I$ off zero. Its compact sublevels give forward completeness and stability. The derivative is bounded away from zero in the negative direction on every compact strip of positive values of $I$, so $I$ tends to zero along every forward trajectory. If $m$ is semialgebraic, $I$ is semialgebraic and gives sufficiency.

For necessity, a continuous positive semialgebraic restriction $w(\rho\omega(0))$ has a leading Puiseux term with positive coefficient and positive rational exponent $\kappa$ \cite{BCR}. The limit in \eqref{eq:angular-limit} then defines a semialgebraic function $L$ on $\Sphere^1$. Indeed, its graph is given by the limit condition
\[
 \forall e>0\ \exists d\in(0,r_1)\ \forall r\in(0,d)
 \qquad |w(r\omega)-zr^\kappa|<e\,r^\kappa ,
\]
where $r_1$ is within the domain of $w$. The power $r^\kappa$ is semialgebraic for rational $\kappa$, so the claim follows by quantifier elimination. Since $m(0)=1$, the identity $m=(A/L)^{1/\kappa}$ gives semialgebraicity of $m$.
\end{proof}

\begin{corollary}[Sharp perturbation order for damped cubic centers]\label{cor:damped-jet}
For \eqref{eq:damped-center}, the first return has the expansion
\[
 P_0(r)=r-\beta_\ell r^{2\ell-1}+O(r^{4\ell-3}),\qquad
 \beta_\ell=\int_0^{2\pi}\frac{m(\theta)^{2\ell-2}}{b(\theta)}\,d\theta>0.
\]
Every locally $C^1$ perturbation of order $o(r^{2\ell+1})$ preserves the sink. Among smooth fields the jet of order $2\ell+1$ forces asymptotic stability, and the jet of order $2\ell$ admits an unstable realization.
\end{corollary}

\begin{proof}
With $r=m(\theta)v$ the angular equation reduces to
\[
 \frac{dv}{d\theta}=-\frac{m(\theta)^{2\ell-2}}{b(\theta)}v^{2\ell-1}.
\]
At phases $0$ and $2\pi$ one has $v=r$. By integrating the derivative of $v^{-(2\ell-2)}$ over a turn we obtain
\[
 P_0(r)=r\left(1+(2\ell-2)\beta_\ell r^{2\ell-2}\right)^{-1/(2\ell-2)} .
\]
Since $d=3$ and $j=2\ell-1$, Corollary~\ref{cor:planar-jet} gives the perturbation order. Replacing $-|u|^{2\ell}u$ by $+|u|^{2\ell}u$ leaves the jet of order $2\ell$ unchanged. For that field, $I=r/m(\theta)$ satisfies $\dot I=r^{2\ell}I\ge c I^{2\ell+1}$ for some $c>0$ and every $r>0$. A positive orbit starting near zero must leave a fixed small disc, which proves instability.
\end{proof}

\subsection{The quintic example}

Earlier polynomial counterexamples concern the existence of analytic or polynomial Lyapunov functions \cite{BR,AEK,LF}. The cubic family of Liu and Fitzsimmons \cite[Section~IV-D]{LF} has polar equations $\dot r=r^3(-a+b\cos(2\theta))$ and $\dot\theta=r^2$. Their principal example admits a strict rational Lyapunov function \cite[Section~IV-C]{LF}, in agreement with the rational converse theorem for asymptotically stable homogeneous fields \cite{AEKH}. In the model below, the cubic part is a center, and damping enters at degree five. The derivative of the return map at zero is one. Lemma~\ref{lem:angular-limit} then fixes a directional profile for any continuous weak Lyapunov function with a leading power on one ray.

\begin{proposition}[Planar obstruction]\label{prop:plane}
Write $u=(x,y)$, $r=|u|$, and $Ju=(-y,x)$. The polynomial system
\begin{equation}\label{eq:plane}
 \dot u=(x^2-y^2-r^4)u+r^2Ju
\end{equation}
has a globally asymptotically stable origin and admits no continuous semialgebraic weak Lyapunov function near zero. Every $C^\infty$ weak Lyapunov function for this system is flat at the origin.
\end{proposition}

\begin{proof}
Here $a(\theta)=\cos(2\theta)$, $b(\theta)=1$, and $\ell=2$. Hence
\[
 m(\theta)=e^{\frac12\sin(2\theta)},\qquad
 H(u)=I(u)^2=r^2e^{-\sin(2\theta)},\qquad \dot H=-2r^4H .
\]
Stability follows from Proposition~\ref{prop:angular}. Here $\ell=2$, and Corollary~\ref{cor:damped-jet} gives $j=3$ and the sharp perturbation order five in the plane. The multiplier $m$ is $e^{\omega_1\omega_2}$ on $\Sphere^1$. The polynomial image of its graph under $(\omega,z)\mapsto(\omega_1\omega_2,z)$ is the graph of the exponential on $[-1/2,1/2]$. This graph is not semialgebraic. A semialgebraic graph on an interval satisfies a nonzero polynomial relation \cite{BCR}, and such a relation for $e^t$ would extend by real analyticity to all $t$. Dividing the relation by its highest exponential term and sending $t$ to $+\infty$ would force its nonzero polynomial coefficient to tend to zero. Proposition~\ref{prop:angular} gives the first obstruction.

If a $C^\infty$ weak Lyapunov function $w$ has a first nonzero homogeneous Taylor term $P_j$, then $P_j$ is nonnegative on $\Sphere^1$ by positivity of $w$. Choose $\theta_0$ with $P_j(\omega(\theta_0))>0$. Lemma~\ref{lem:angular-limit} and the Taylor expansion imply
\[
 P_j(\omega)=C e^{-j\omega_1\omega_2},\qquad C>0.
\]
The left-hand side has a semialgebraic graph on the sphere. Projecting that graph again would make the restricted exponential semialgebraic. This is a contradiction, so every Taylor coefficient of $w$ vanishes. In particular there is no real-analytic weak Lyapunov function near zero.
\end{proof}

Proposition~\ref{prop:plane} gives a second negative answer to the local rational question of \cite{AEK}, here in degree five with zero linearization. Theorem~\ref{thm:min-degree} gives the sharp degree without the zero-linearization restriction. We next use this quintic field in five-dimensional examples with prescribed spectra.

\subsection{Extensions with a prescribed stable spectral dimension}

\begin{proposition}\label{prop:poly}
Let $\mu\ge0$, $u=(x,y)$, $r^2=x^2+y^2$, and $Ju=(-y,x)$. The origin of the polynomial system
\begin{equation}\label{eq:poly}
\begin{aligned}
 \dot u&=(1+a^2)\big[(x^2-y^2-r^4)u+r^2Ju\big],\\
 \dot a&=b,\\
 \dot b&=-a-a^2b+qa,\\
 \dot q&=-q^3-ab-\mu q
\end{aligned}
\end{equation}
on $\R^5$ is globally asymptotically stable. Its eigenvalues, counted with multiplicity, are $0,0,i,-i,-\mu$, so $s=0$ for $\mu=0$ and $s=1$ for $\mu>0$. The system admits a positive definite weak Lyapunov function of class $C^3$ definable in $\mathbb R_{\rm an}$, and it admits a local time-preserving conjugacy \eqref{bg:linear} that is real analytic with real-analytic inverse off the origin. No continuous positive definite function that is semialgebraic, or real analytic at the origin, is nonincreasing along all local forward trajectories in a neighborhood of the origin.
\end{proposition}

\begin{proof}
For $u\ne0$ write $\theta$ for the polar angle, and set
\[
 H(u)=r^2\exp(-\sin 2\theta),\qquad H(0)=0,\qquad
 V=H(u)^2+a^2+b^2+q^2 .
\]
The function $H^2$ is positively homogeneous of degree four and smooth for $u\ne0$. Its derivatives of order $j\le3$ are $O(r^{4-j})$ by homogeneity and compactness of the unit circle. The difference-quotient definition of each derivative at the origin then gives a $C^3$ extension with zero derivatives through order three. For definability, use $\mathbb R_{\rm an}$, the real field expanded by all restricted analytic functions \cite{vdD}. Let $E$ be the function equal to $\exp(2t)$ on $[-1,1]$ and zero outside. This is a restricted analytic function, and $|2xy|\le r^2$ gives
\[
 H^2(u)=
 \begin{cases}
 r^4 E(-2xy/r^2),&u\ne0,\\
 0,&u=0 .
 \end{cases}
\]
Thus $H^2$ and $V$ are definable.

For $r>0$ the equations for the planar component are
\[
 \dot r=(1+a^2)(r^3\cos 2\theta-r^5),\qquad
 \dot\theta=(1+a^2)r^2 .
\]
They give $\dot H=-2(1+a^2)r^4 H$. The terms $2bqa$ and $-2qab$ cancel when the derivatives of $b^2$ and $q^2$ are added, and the $ab$ terms from $a^2$ and $b^2$ cancel as well. Hence
\begin{equation}\label{eq:dot}
                  \dot V=-4(1+a^2)r^4H^2-2a^2b^2-2q^4-2\mu q^2\le0 .
\end{equation}
The identity extends to $u=0$ by continuity. The bounds $e^{-2}r^4\le H^2\le e^2r^4$ imply compactness of the sublevels of $V$, so all solutions exist for positive time. In $\{\dot V=0\}$ we have $u=0$, $q=0$, and $ab=0$. If $a=0$ and $b\ne0$, then $\dot a=b\ne0$. If $b=0$ and $a\ne0$, then $\dot b=-a\ne0$. Thus the origin is the only positive orbit contained in $\{\dot V=0\}$. LaSalle's invariance principle gives global attraction, and positive definiteness gives stability. The ordinary radial derivative of $V$ is $4H^2+2(a^2+b^2+q^2)>0$ off zero. Apply the finite-time perturbation on a band in Section~\ref{bg:inputs} and the analytic assertion of Lemma~\ref{bg:lift}.

The plane $a=b=q=0$ is invariant and carries exactly \eqref{eq:plane}. Restriction of a continuous positive definite weak function preserves positivity and monotonicity there, and preserves both analyticity and semialgebraicity. Proposition~\ref{prop:plane} gives the asserted obstructions. The factor $1+a^2>0$ changes the speed of the planar motion, leaving its orbit equation $dr/d\theta$ unchanged. The terms $qa$ and $-ab$ couple the auxiliary equations while cancelling in the energy identity \eqref{eq:dot}. The parameters in those equations give the imaginary pair and the choice of $s$; the full linearization is the direct sum of $0_{2\times2}$, a planar rotation generator and $-\mu$.
\end{proof}

\subsection{Which o-minimal structures admit a weak Lyapunov function?}

Write $\exp_{\rm res}$ for the restriction of the exponential to $[-1,1]$. Its definability is equivalent to that of the exponential on any interval with nonempty interior. One can translate such an interval to contain zero, rescale its argument by an integer, and use powers of positive real numbers to recover the exponential on $[-1,1]$.

\begin{theorem}[Restricted exponential and smoothness]\label{thm:exp-criterion}
For the planar field \eqref{eq:plane} and for each extension \eqref{eq:poly}, let $\mathcal R$ be an o-minimal expansion of the real field.
\begin{enumerate}
\item A continuous weak Lyapunov function near zero is definable in $\mathcal R$ if and only if $\exp_{\rm res}$ is definable in $\mathcal R$. When this holds, for every finite $k\ge1$ there is a $C^k$ definable weak Lyapunov function.
\item A $C^\infty$ weak Lyapunov function near zero is definable in $\mathcal R$ if and only if $\mathcal R$ defines the full real exponential.
\end{enumerate}
\end{theorem}

\begin{proof}
Suppose first that $\exp_{\rm res}$ is definable. The formula
\[
 H(u)=r^2\exp(-2xy/r^2)\qquad (u\ne0)
\]
uses an exponential argument in $[-1,1]$, so $H$ is definable. For each positive integer $N$, the functions $H^N$ in the plane and $H^N+a^2+b^2+q^2$ in dimension five are weak Lyapunov functions. Along the planar dynamics, $\dot H=-2r^4H$. In the extension it is multiplied by the positive factor $1+a^2$, and the derivative of the quadratic sum is $-2a^2b^2-2q^4-2\mu q^2$. The homogeneous function $H^N$ is smooth for $u\ne0$ and has degree $2N$. Its derivatives of order $j\le 2N-1$ are $O(r^{2N-j})$ and extend to zero continuously, with the derivative identities at zero following by induction from difference quotients. Thus the functions have class $C^{2N-1}$.

For necessity, by restriction to the invariant plane it suffices to work with \eqref{eq:plane}. If $\mathcal R$ is not polynomially bounded, Miller's growth dichotomy gives the full exponential \cite{Miller}. If it is polynomially bounded, the same dichotomy applied to the germ $t\mapsto w(1/t,0)$ at $+\infty$ gives $w(\rho,0)\sim A\rho^\kappa$ with $A>0$, $\kappa>0$, and a power $\rho^\kappa$ definable in $\mathcal R$. By Lemma~\ref{lem:angular-limit}, the directional limit is $Ae^{-\kappa\omega_1\omega_2}$. Its graph is definable by the quantified limit condition used in Proposition~\ref{prop:angular}, now interpreted in $\mathcal R$. Projection under $(\omega,z)\mapsto(\omega_1\omega_2,z)$ and rescaling show that $\exp_{\rm res}$ is definable. This proves the first assertion.

If $w$ is $C^\infty$, its restriction to the invariant plane is flat by Proposition~\ref{prop:plane}. In a polynomially bounded structure the positive definable function $t\mapsto 1/w(1/t,0)$ on that plane could not grow faster than all powers of $t$, as flatness would require. Hence the structure must define the full exponential by Miller's dichotomy. Conversely, with the full exponential define $G(u)=\exp(-1/H(u))$ for $u\ne0$ and $G(0)=0$. This is smooth and flat at zero. In fact, $H^{-1}$ is homogeneous of degree $-2$, and each differentiated expression is bounded near zero by a power of $r^{-1}$ times $\exp(-c/r^2)$ for some $c>0$. The scalar map $h\mapsto\exp(-1/h)$ is increasing for $h>0$. Consequently $G$ and $G+a^2+b^2+q^2$ are the required smooth definable weak functions.
\end{proof}

\subsection{A strict Lyapunov function and a sharp five-jet criterion}

Write $f_\mu$ for the vector field in \eqref{eq:poly}, set $X=(u,a,b,q)$
and $\rho^2=a^2+b^2$. In Proposition~\ref{prop:poly} the derivative of
the weak Lyapunov function vanishes on both coordinate axes of the
$(a,b)$-plane. A quartic correction makes the derivative negative in those
directions and produces a common Lyapunov function for perturbations. The resulting estimate extends the planar perturbation order five from Corollary~\ref{cor:damped-jet} to all five coordinates.

\begin{theorem}[Sharp five-jet criterion]\label{thm:five}
For each $\mu\ge0$, every locally $C^1$ field $F=f_\mu+g$ such that
$g(X)=o(|X|^5)$ has a locally asymptotically stable equilibrium at zero. All these fields
admit the same globally subanalytic strict $C^1$ Lyapunov function
\begin{equation}\label{eq:V}
\begin{aligned}
 V(X)&=H(u)+E(a,b,q),\qquad
 E=\rho^2+q^2+\tfrac18(a^3b-ab^3),\\
 H(u)&=
 \begin{cases}
 r^2\exp(-2xy/r^2),&u\ne0,\\
 0,&u=0 .
 \end{cases}
\end{aligned}
\end{equation}
On a sufficiently small ball (depending on $g$) one has
\begin{equation}\label{eq:fivebounds}
 V\asymp |X|^2,\qquad |\nabla V|\le C|X|,\qquad
                    L_F V\le-c |X|^6.
\end{equation}
For smooth germs, the five-jet of $f_\mu$ suffices to force stability and
its four-jet does not.
\end{theorem}

\begin{proof}
The degree-two homogeneous function $H$ has bounded angular derivatives,
so its gradient is $O(r)$ and extends continuously by zero at $u=0$.
Also $e^{-1}r^2\le H\le e r^2$ and the exponential is evaluated in
$[-1,1]$. This proves the stated regularity, comparability and definability.
For the unperturbed field, logarithmic differentiation off $u=0$ gives
$L_{f_\mu}H=-2(1+a^2)r^4H$, since the $\cos 2\theta$ terms cancel.
This identity extends to $u=0$.

The orbital derivative of $\rho^2+q^2$ is
$-2a^2b^2-2q^4-2\mu q^2$. The correction $D=a^3b-ab^3$ has derivative
\[
 L_{f_\mu}D=6a^2b^2-a^4-b^4+(a^3-3ab^2)(qa-a^2b).
\]
Consequently,
\[
 L_{f_\mu}E=-\tfrac18(a^4+10a^2b^2+b^4)-2q^4-2\mu q^2
             +\tfrac18(a^3-3ab^2)(qa-a^2b).
\]
The last term has absolute value at most $C(|q|+\rho^2)\rho^4$.
Since $a^4+10a^2b^2+b^4\ge\rho^4$, shrinking the ball gives
$L_{f_\mu}E\le-\rho^4/16-2q^4-2\mu q^2$.
Near zero, $E\asymp \rho^2+q^2$ and $|\nabla E|=O(\rho+|q|)$.
Adding the planar inequality yields
$L_{f_\mu}V\le-c_0(r^6+\rho^4+q^4)\le-c_1|X|^6$.
Since $\nabla V\cdot g=o(|X|^6)$, the same $V$ works for $F$.

For optimality, replace $-r^4u$ by $+r^4u$ in the square brackets in
\eqref{eq:poly}. The four-jet is unchanged. On the invariant plane
$a=b=q=0$ the modified field has $\dot H=2r^4H\ge 2e^{-2}H^3$.
Every nonzero planar orbit starting sufficiently near zero therefore leaves a
fixed small ball. This produces an unstable polynomial germ with that four-jet.
\end{proof}

\begin{corollary}\label{cor:five-class}
If $F$ in Theorem~\ref{thm:five} is smooth, it has property $(\mathrm L)_F$.
For all sufficiently small initial data and all $t\ge0$,
\[
 |X(t)|\le \frac{C|X(0)|}{(1+c|X(0)|^4t)^{1/4}} .
\]
For $f_\mu$ the exponent $1/4$ is attained on the invariant plane.
\end{corollary}
\begin{proof}
The radial derivative of $V$ in \eqref{eq:V} equals
$2H+2(\rho^2+q^2)+\tfrac12(a^3b-ab^3)$, positive on a small
punctured ball. Its small levels bound $C^1$ trapping disks,
so Lemma~\ref{bg:lift} gives $(\mathrm L)_F$ for smooth $F$.
A small sublevel of $V$ is forward invariant, and
\eqref{eq:fivebounds} implies $\dot V\le-c'V^3$. Integration and the
two-sided quadratic bounds on $V$ give the estimate. On the invariant
plane, $\dot H=-2r^4H$ and $e^{-1}r^2\le H\le e r^2$ give both a positive
lower and a finite upper bound on $-\dot H/H^3$. Thus every sufficiently
small nonzero planar solution has $r(t)\asymp(r(0)^{-4}+t)^{-1/4}$.
\end{proof}

\begin{corollary}[Definability of strict Lyapunov functions]
For $f_\mu$ in \eqref{eq:poly} and any o-minimal expansion $\mathcal R$ of
the real field, the existence of a local $\mathcal R$-definable strict
Lyapunov function of any prescribed finite class $C^k$, $k\ge1$, is
equivalent to definability of the restricted exponential. At class $C^\infty$
it is equivalent to definability of the full exponential.
\end{corollary}
\begin{proof}
Necessity follows by applying Theorem~\ref{thm:exp-criterion} to a strict
function. For sufficiency at finite $k$, choose $N$ with $2N-1\ge k$ and
use $H^N+E$ with $E$ as in \eqref{eq:V}. For smooth sufficiency use
$\exp(-1/H)+E$, extending the first summand by zero at $u=0$.
The regularity follows from the estimates in the proof of
Theorem~\ref{thm:exp-criterion}. Both planar terms are strictly increasing
functions of $H>0$ and $L_{f_\mu}E<0$ whenever $(a,b,q)\ne0$ near zero.
\end{proof}

\begin{corollary}[Definability and Gevrey regularity]\label{cor:gev-poly}
For the planar model \eqref{eq:plane} and its extensions \eqref{eq:poly}, an o-minimal expansion defines a strict Lyapunov function in $\mathcal G^{>1}$ near zero if and only if it defines the full exponential.
\end{corollary}
\begin{proof}
Necessity follows from Theorem~\ref{thm:exp-criterion}. For sufficiency set $G(0)=0$ and
\[
             G(u)=\exp\bigl(-\exp(1/H(u))\bigr)\qquad (u\ne0).
\]
This increasing function of $H>0$ is definable with the full exponential. In dimension five add $E$ from \eqref{eq:V}. Its derivative is strictly negative off $(a,b,q)=0$, and the factor $1+a^2$ preserves the sign of the planar derivative.

For the Gevrey estimate, write $Q(z)=z_1^2+z_2^2$ and $D(z)=Q(z)^{-1}\exp(2z_1z_2/Q(z))$. At a real $u$ with $|u|=r$, one has $D(u)=1/H(u)\ge e^{-1}r^{-2}$. On a complex polydisc of radius $\eta r$ about $u$, for a fixed sufficiently small $\eta>0$, $|Q|\ge r^2/2$ and $|D|\le C r^{-2}$. Cauchy's estimate on the half-sized polydisc gives $|\nabla D|\le C' r^{-3}$. Hence $|D(z)-D(u)|\le1/4$ on a polydisc of radius $\delta r^3$, with $\delta>0$ independent of $u$ for $r$ small. There $\Rea(\exp D(z))\ge c\exp(e^{-1}r^{-2})$. Writing $k=|\alpha|$, we obtain
\[
 |D^\alpha G(u)|\le k!(\delta r^3)^{-k}
                       \exp\bigl(-c\exp(e^{-1}r^{-2})\bigr).
\]
All derivatives extend by zero. For any $N$, the outer decay is at most $\exp(-c_N r^{-N})$ near zero. Putting $s=r^{-N}$, the maximum of $s^{3k/N}\exp(-c_Ns)$ for $k\ge1$ is $(3k/(Ne c_N))^{3k/N}\le C_N^k(k!)^{3/N}$. This gives Gevrey order $1+3/N$. The same $G$ therefore works for every order above one.
\end{proof}

\section{Polynomial obstructions of degrees three and four}\label{t:sec:low}

The following examples use an irrational frequency with a sequence
of exceptionally accurate rational approximations. The large
excursions occur on very small scales. The obstruction persists under
bi-Lipschitz changes of coordinates, although both systems have
standard trapping disks. The cubic field has four zero eigenvalues,
and the linearization of the quartic field vanishes.

Call an o-minimal expansion exponentially bounded if each of its
definable unary functions is eventually bounded in absolute value by
some fixed iterate of the exponential. This includes $\Ran$
\cite[Proposition~9.10 and correction]{vdDMexp,vdDMcorr}.
A continuous weak Lyapunov germ is positive definite at zero and
nonincreasing along forward orbit segments in its domain.

\begin{theorem}\label{t:th:poly}
There are two polynomial vector fields on $\R^5$ with globally
asymptotically stable zero, one cubic with $s=1$, the other quartic
with zero linear part. Each has arbitrarily small standard trapping
disks. Neither has a continuous weak Lyapunov germ definable in any
exponentially bounded o-minimal expansion, even after an arbitrary
local bi-Lipschitz change of coordinates. Neither has a definable
family, in such an expansion, of positively invariant neighborhoods
with arbitrarily small members. All coefficients belong to
$\mathbb Q(\alpha)$ for one irrational $\alpha\in(0,1)$.
\end{theorem}

\paragraph{The fields.}
Put $E_0(t)=t$, $E_{j+1}(t)=\exp E_j(t)$. Choose the partial quotients
of $\alpha$ so its convergents $p_j/q_j$ satisfy
$q_{j+1}\ge E_{j+2}(q_j^2)$ for all sufficiently large $j$. Write
$\delta_j=|q_j\alpha-p_j|<1/q_{j+1}$. On $\C^2\times\R$ set
\begin{align*}
 r^2&=|z_1|^2+|z_2|^2,\qquad D=|z_1|^2-|z_2|^2,\qquad \eta=1/16,\\
 Q_2&=r^2-2\eta\operatorname{Re}(z_1^2+z_2^2),\qquad
 H_2=2\eta\operatorname{Im}(z_2^2).
\end{align*}
Use the same complex equations for both fields,
\begin{equation}\label{t:eq:poly}
 \dot z_1=(iQ_2/2+H_2-D-w^2)z_1,\qquad
 \dot z_2=(i\alpha Q_2/2+H_2+D-w^2)z_2 .
\end{equation}
The real equation is one of
\begin{equation}\label{t:eq:choice}
 \mathrm{(C)}\quad \dot w=r^2-w,\qquad
 \mathrm{(Q)}\quad \dot w=r^4-(4r^2+w^2)w .
\end{equation}
The notation $r$ in this section excludes $w$. The claims about
degrees and linearizations are immediate.

\subsection{An angular integral with uniform return intervals}

On $r>0$ put $u=D/r^2$, $\phi=2\arg z_1$, $\psi=2\arg z_2$,
and use $\dd\tau/\dd t=Q_2=r^2 Q$, where
\[
  Q=1-\eta[(1+u)\cos\phi+(1-u)\cos\psi],\qquad
  H=\eta(1-u)\sin\psi.
\]
At a missing phase one may supply any initial angle and advance it
by the same formula, since its coefficient vanishes. We have
$7/8\le Q\le9/8$ and
\begin{equation}\label{t:eq:polar}
\begin{gathered}
 \phi'=1,\qquad \psi'=\alpha,\qquad
 u'=-2u(1-u^2)/Q,\\
 (\log r)'=A(u,\phi,\psi)-J,\qquad
 A=\frac{H-u^2}{Q},\qquad J=\frac{w^2}{r^2Q}\ge0 .
\end{gathered}
\end{equation}
The prime denotes $\tau$-time. Set
\[
 a(\phi,\psi)=A(0,\phi,\psi)
   =\partial_\psi\log(1-\eta\cos\phi-\eta\cos\psi).
\]
Its mean is zero, without adjusting any coefficient by an integral.

\begin{lemma}\label{t:le:return}
There is a constant $C$ such that on every orbit segment of length
in $[b_j,b_j+1]$, $b_j=2\pi q_j$, the integral of $A$ is at most $C$,
uniformly for all sufficiently large $j$. For $u=0$ the absolute
value of the integral is at most $C$.
\end{lemma}
\begin{proof}
Expand
\[
 \log(1-\eta\cos\phi-\eta\cos\psi)
   =-\sum_{m\ge1}\frac{\eta^m}{m}(\cos\phi+\cos\psi)^m
   =-\sum_{k\in\mathbb Z^2} B_k e^{ik\cdot(\phi,\psi)} .
\]
All $B_k$ are nonnegative, $B_{-k}=B_k$. The absolute Fourier
mass of the differentiated terms of Taylor order $m$ is at most
$(2\eta)^m$. Thus the Fourier tail of $a$ at $|k|_1\ge L$ is
bounded by $C(2\eta)^L$. For $0<|k|_1<q_j/2$ coprimality gives
$|k_1+\alpha k_2|\ge1/(2q_j)$. Over length $b_j$ the numerator
of an integrated Fourier mode has modulus at most
$2\pi|k_2|\delta_j$. Summing the low modes and the tail yields
$Cq_j\delta_j+Cq_j(2\eta)^{q_j/2}$ uniformly. The extra unit of
time is harmless. For general $u$, as long as $|u|\ge1/2$ one has
$A\le-1/9$ and $a\ge-1/14$, so $A\le a$ there. After $|u|\le1/2$
the modulus of $u$ decays exponentially by \eqref{t:eq:polar}.
Hence the integral of $(A-a)_+$ is uniformly bounded on any interval
by the uniform Lipschitz bound in $u$.
\end{proof}

\subsection{Forward completeness, stability and attraction}

\begin{lemma}\label{t:le:bounded}
For either equation in \eqref{t:eq:choice}, fix $0<d\le M$.
On a segment starting at angular time zero on which $0<r\le M$,
the terminal condition $r(S)\ge d$ bounds $S$ from above by a
constant depending only on $d,M$ and the fixed field.
\end{lemma}
\begin{proof}
For every $j$ sufficiently large with $b_j+1\le S$ and every
$v\in I_j=[S-b_j-1,S-b_j]$, Lemma~\ref{t:le:return} gives
\[
 r(v)\ge d e^{-C},\qquad \int_v^S J\dd\tau\le C+\log(M/d).
\]
On each such unit interval $\int_{I_j}J\dd\tau$ is bounded below
by a common positive constant. Indeed for $d e^{-C}\le r\le M$,
\eqref{t:eq:choice} divided by $r^2Q$ gives $w'\ge c_0>0$ whenever
$|w|\le h$, for some small fixed $h>0$. Choose $2h/c_0<1/2$.
The strip can be visited only in one increasing passage, of duration
at most $2h/c_0$, because both boundary derivatives are positive.
On the rest of the interval $J\ge h^2/((9/8)M^2)$.
The disjoint intervals therefore cannot be arbitrarily numerous,
by the upper bound starting at the earliest one. This bounds $S$.
\end{proof}

\begin{proof}[Proof of global asymptotic stability]
At $r=0$ the assertion follows from the real equation alone.
For $r>0$ first note a uniform barrier property independent of the
starting $w$. For each $d>0$, arrival at $r=d$ for the first time
from $r(0)<d$ takes at most $S_d$ angular time by
Lemma~\ref{t:le:bounded} with $M=d$. But
$\log(r(S)/r(0))\le S\sup |A|$. Hence sufficiently small $r(0)$
prevents arrival at $d$ for any $w(0)$. If $r\le d$, the interval
$|w|\le\max(|w(0)|,d^2)$ is forward invariant by
\eqref{t:eq:choice}. This proves stability. Also, any forward complete
trajectory with bounded $r$ tends to zero. If $\tau\to\infty$ use
Lemma~\ref{t:le:bounded} for every $d$. If $\tau$ stays finite, then
$\int_0^\infty r^2\dd t<\infty$ and boundedness of the field along
the trajectory gives $r\to0$ by uniform continuity. In both cases
the scalar equation gives $w\to0$ by inward signs bounded away from
zero on $|w|\ge\epsilon$ once $r$ is sufficiently small.

It remains to show that each trajectory is bounded and complete.
If the maximal angular time is finite, $r\le r(0)e^{\tau\sup|A|}$
and the scalar bound above prevent finite physical escape. If the
maximal angular time is infinite, Lemma~\ref{t:le:return} implies
\[
   r(b_j)\le r(0)e^C\exp\left(-\int_0^{b_j}J\dd\tau\right).
\]
If $\int_0^\infty J\dd\tau=\infty$, these radii become small enough
to apply the barrier property, say with $d=1$. The remaining case
is a finite integral of $J$. On either axis $u=\pm1$ the strictly
negative $A$ already implies $r\to0$. For $|u(0)|<1$, the integral
of $|A-a|$ on the forward angular half-line is finite, since $u$
eventually enters $|u|\le1/2$ and decays exponentially. The
two-sided return estimate for $a$ and the finite integral of $J$
now put $r$ between two fixed positive constants on all intervals
$[b_j,b_j+1]$. The strip argument in Lemma~\ref{t:le:bounded}
contradicts finiteness of the integral of $J$. Thus $r$ remains
bounded in all cases. This also bounds $w$, proves completeness
and finishes the argument.
\end{proof}

\subsection{Recognition of the two sections}

\begin{proof}[Proof of standardness in Theorem~\ref{t:th:poly}]
For (C), an invariant center graph $w=\zeta(z)$ satisfies
$\zeta(z)=r^2+O(r^3)$ by the quadratic invariance equation.
Use $R=r$ on this graph. The torus $u=0$ is invariant and
normally attracting by \eqref{t:eq:polar}. In the angular time $\tau$
the limiting angular motion is the first three equations there and
the limiting radial logarithmic velocity is $A$. Away from $u=0$
all invariant probabilities are supported on the two coordinate
circles $u=\pm1$, where $A<0$. Indeed $u^2$ decreases strictly
for $0<|u|<1$. Apply Lemma~\ref{t:le:outside} and
Theorem~\ref{t:th:patch} on the center graph. Here and below a
trajectory tending to zero cannot do so in finite angular time on
the indicated graph because its logarithmic velocity is bounded.
Uniform attraction on the end in that clock follows from physical
stability and uniform attraction on compact bands. More explicitly,
below a fixed inner threshold stability suffices, and above it the
angular speed relative to physical time has a finite upper bound.
Lemma~\ref{bg:lift} gives the full trapping disk after thickening
the central one in the stable direction.

For (Q) use $R=\sqrt{r^2+w^2}$ and near the torus use
$v=w/r$. In time $\dd\sigma=r^2\dd t$ one has
\[
 u_\sigma=-2u(1-u^2),\qquad
 v_\sigma=r-(4+H-u^2)v,\qquad
 (\log r)_\sigma=H-u^2-v^2 .
\]
The graph will have $u=0$, $v=h(\log R,\arg z_1,\arg z_2)$.
On $u=0$ divide these equations by $Q$, so the phase velocities
are constant. With $Y=\log R$, $r=e^Y/\sqrt{1+v^2}$,
\[
 Y'=a-v^2/Q+v v'/(1+v^2),\qquad
 v'=[r-(4+H)v]/Q .
\]
Here $a$ uses doubled phases. Lemma~\ref{t:le:graph} applies on
$u=0$ with $m=1$. To check the norms take unit length for the
phase coordinates and length $\rho$ for the $Y$ direction.
The angular-to-$Y$ derivative is $O(\rho)$, the angular-to-normal
derivative is $O(|v|+e^Y)$, and the $Y$-to-normal derivative is
$O(e^Y/\rho)$. The normal derivative is bounded above by a negative
constant. Fix small $\rho$, then a small tube, then a sufficiently
negative cutoff as in Corollary~\ref{t:co:graph}. This gives $h,Dh\to0$.
In the full tube the limiting normal derivative of
$(u,v-h)$ at $(u,v)=(0,0)$ is triangular with diagonal entries
$-2/Q,-(4+H)/Q$ and zero off-diagonal entries, since the $u$ derivative
of the second numerator is proportional to $v$ and $Dh\to0$.
Uniform continuity in the normal variables and the mean value formula
give strict decrease of $u^2+(v-h)^2$ on the punctured normal fibers.

For the exterior use the globally nonsingular angular clock
$\dd s=R^2\dd t$ on the punctured space. On the limiting sphere,
$w^2/R^2=v^2/(1+v^2)$ decreases strictly when $r w\ne0$, by the
$v$ equation with its forcing removed and the positive factor
$r^2/R^2$. Thus invariant probabilities are supported on the two
poles and the equator. At the poles $(\log R)_s=-1$.
On the equator $u^2$ again decreases except on the balanced torus
and the two axes. On those axes the logarithmic radial velocity is
strictly negative. Lemma~\ref{t:le:outside} applies. The invariant
graph has bounded logarithmic velocity in its local clock.
Theorem~\ref{t:th:patch} proves the assertion for (Q).
\end{proof}

\subsection{Long growth intervals and definability}

\begin{proof}[Proof of the obstruction in Theorem~\ref{t:th:poly}]
Use the exact invariant condition $u=0$ in the full equations.
Let $k_j=(-p_j,q_j)$, $d_j=p_j+q_j$ and
$\lambda_j=q_j B_{k_j}$. The term of Taylor order $d_j$ gives
\[
  \lambda_j\ge (q_j/d_j)\binom{d_j}{p_j}(\eta/2)^{d_j}
            \ge \tfrac12(\eta/2)^{d_j} .
\]
Choose initial phases with $k_j\cdot(\phi,\psi)=\pi/2$ modulo $2\pi$.
The pair $\pm k_j$ in $a$ contributes
$2\lambda_j\cos(\delta_j\tau)\ge\lambda_j$ for
$0\le\tau\le L_j=\pi/(3\delta_j)$.
All higher multiples together contribute at most
$C(2\eta)^{2d_j}=o(\lambda_j)$ because $8\eta<1$.
For all other modes with $0<|k|_1\le q_j^2$, the integer
$q_j k_1+p_j k_2$ is nonzero and $|k_2|\delta_j=o(1)$.
Thus their total integral on any subinterval is bounded by $Cq_j$.
The remaining tail has sup norm $O((2\eta)^{q_j^2})=o(\lambda_j)$.
Writing $I(S)=\int_0^S a\dd\tau$, we obtain
\begin{equation}\label{t:eq:growth}
 I(S)-I(v)\ge \tfrac12\lambda_j(S-v)-Cq_j
       \qquad(0\le v\le S\le L_j).
\end{equation}

Take initial data $w=0$, $r_j=\exp(-\lambda_j L_j/4)$ and the phases
above. For either real equation the strip $0\le w\le 2r^2$ is
forward invariant as long as $r$ is small and $u=0$. At the upper
face the physical derivative of $w-2r^2$ equals
$-r^2-4Hr^4+16r^6$ for (C), and
$(-7-4H)r^4+8r^6$ for (Q). At zero the derivative of $w$ is positive.
Stability already proved keeps these trajectories small. Hence
$0\le J\le C r^2$ and $\tau$ runs to infinity, since a finite terminal
angular time would leave $r$ bounded below by the bounded logarithmic
velocity. The inequality for the inverse squared radius gives
\[
  r(S)^{-2}
   \le r_j^{-2} e^{-2I(S)}
       + C\int_0^S e^{-2(I(S)-I(v))}\dd v .
\]
For $L_j/2\le S\le L_j$ the right side is at most
$e^{2Cq_j}(1+C/\lambda_j)$. Thus for a fixed $C_*>0$,
\begin{equation}\label{t:eq:exposure}
 r(S)\ge e^{-C_*q_j},\qquad
 r_j^{-1}>E_m(2e^{C_*q_j})\quad\text{eventually for each fixed }m.
\end{equation}
The second estimate follows from $d_j\le2q_j$,
$L_j\ge(\pi/3)q_{j+1}$ and the choice of partial quotients.
The same estimates persist under fixed multiplicative changes in
the two radii, by enlarging $C_*$ or using one more exponential.

A definable family as in the theorem would, by definable choice, give
for each small $\rho>0$ an invariant set inside the ball of radius
$\rho$ containing a ball of definable radius $d(\rho)>0$.
Then $1/d(1/t)$ is eventually bounded by $E_m(t)$ for some fixed $m$.
Taking $\rho=\tfrac12 e^{-C_*q_j}$ contradicts
\eqref{t:eq:exposure}. A definable continuous positive definite weak
function yields such a modulus directly. On a closed ball of radius
$\rho/2$ take the sublevel at half its minimum on the boundary.
This contains an open ball and cannot leave the original ball by the
first-exit argument. A bi-Lipschitz change of chart merely changes the
input and output radii by fixed factors, even if the chart is not
definable. This proves the claimed obstruction.
\end{proof}

\begin{corollary}[Sampling]\label{t:co:sampling}
The two fields also exclude a definable family $B_{d(\rho)}\subset
K_\rho\subset B_\rho$ with $\Phi_{T(\rho)}(K_\rho)\subset K_\rho$
for a positive definable sampling time in the same class of structures.
\end{corollary}
\begin{proof}
The interval in \eqref{t:eq:exposure} has physical length at least
$cL_j$, since $r^2Q$ is bounded above there. This exceeds $T(\rho)$
at the radii just used, by exponential boundedness. Some positive
integer multiple of the sampling time is in that interval.
\end{proof}

\paragraph{Scope.}
The coefficient $\alpha$ is highly Liouville. No claim is made for
rational coefficients or about the least possible polynomial degree.
The obstruction concerns definability. It is consistent with the
smooth converse Lyapunov theorem and the existence of individual
analytic trapping boundaries, obtainable by approximation on a
compact collar of any one strict smooth disk.

\section{Conclusions and open questions}\label{discussion:converse}

\paragraph{Formal damping and actual excursion.}
Several earlier tests have consequences beyond the section type.
Theorems~\ref{thm:twomode} and~\ref{thm:allorders} produce
finite-degree certificates. Corollary~\ref{cor:exact-actions}
treats the exact action case. For incommensurable frequencies
the transverse construction of Theorem~\ref{f:main} leaves open
whether analytic attraction permits a nilpotent formal branch
with varying frequency ratio.
Theorem~\ref{f:kam} handles the fixed Diophantine case.

Corollary~\ref{f:robust} gives an equivalence between stability,
attraction together with stability, and the existence of a
strict function with a power margin in two classes of germs.
The power bound on spatial excursion in Theorems~\ref{f:dicho}
and~\ref{f:planarthm} is a further restriction. It determines
whether the function can be taken semialgebraic at each finite
regularity. The integer examples in Proposition~\ref{f:low}
show the logarithmic alternative. Theorem~\ref{t:th:poly}
excludes even definability in exponentially bounded structures with Liouville
coefficients. The minimum degree for this stronger obstruction
and the role of arithmetic assumptions on coefficients remain
to be determined.

\paragraph{Degrees and regularity.}
Theorem~\ref{thm:min-degree} gives a sharp threshold for a local continuous semialgebraic weak certificate in the plane. The proof gives a strict polynomial below the threshold and a cubic globally attracting counterexample at the threshold. In particular any proposed positive rational converse for planar cubics must restrict the fields further. The quintic model serves a different purpose: its center linearization vanishes and it detects the restricted exponential. The two-mode estimates in Theorems~\ref{thm:twomode} and \ref{thm:allorders} concern the degree of a sufficient certificate. They give upper bounds of six and $2m+4$, respectively; the least possible degrees under those hypotheses remain undetermined. Theorem~\ref{thm:twomode} gives a polynomial certificate under its quintic sign condition, whereas the quintic planar obstruction of Proposition~\ref{prop:plane} rules out even a semialgebraic weak function. The regularity of a strict Lyapunov function and its definability impose different restrictions. For the quintic model of Proposition~\ref{prop:plane} and its extensions in Proposition~\ref{prop:poly}, an o-minimal expansion defines a strict function in $\mathcal G^{>1}$ precisely when it defines the full exponential (Corollary~\ref{cor:gev-poly}). Finite differentiability requires only the restricted exponential.

For a regular weighted polar reduction Theorems~\ref{thm:planar-converse} and \ref{thm:finite-transport} settle the finite-differentiability converse question for $\R_{\rm an}$ and characterize existence in each smaller o-minimal structure at an attracting focus. The restriction to one regular weighted reduction includes all isolated analytic monodromic equilibria with nonzero nilpotent linear part. Corollary~\ref{cor:smooth-transfer} answers the $C^\infty$ definability question whenever one forced coefficient is nonsemialgebraic. If all forced coefficients are semialgebraic, the finite-order criterion alone does not determine the existence of a smooth semialgebraic certificate. Theorem~\ref{f:planarthm} also covers analytic sinks with a characteristic orbit. A remaining planar question concerns monodromic singularities with zero linear part for which singular points persist on the exceptional divisor after a weighted blow-up. There a single regular scalar equation no longer supplies the uniform Taylor expansions used in the squeeze \eqref{eq:normalized-squeeze}. Theorem~\ref{thm:nil-obstruction} also raises a narrower question for polynomial fields of bounded degree: can one decide semialgebraicity of the necessary angular coefficients from their differential equations?

For periodic equations, Theorem~\ref{thm:periodic} treats scalar transverse displacement. Universal analytic weak certificates already fail for two transverse variables. Indeed, apply a putative positive definite analytic periodic certificate $V(t,u)$ to the autonomous system \eqref{eq:nil-family} with $c\ne0$. Averaging over the time period would produce an analytic positive definite weak function of $u$, since the integral of $\partial_tV$ vanishes. This contradicts Theorem~\ref{thm:nil-obstruction}. A higher-dimensional converse theorem in the analytic class thus requires hypotheses on the transverse dynamics.

\appendix
\section{Analytic Lyapunov coordinates near a periodic motion}\label{sec:periodic}

In Section~\ref{subsec:planar-converse} the angle serves as the phase of a scalar equation, and \eqref{eq:angular-displacement} returns the sign of its period map to the original time. A prescribed temporal phase permits the same construction for the displacement from a periodic solution. In this case the integral of the squared displacement is analytic at the reference motion. Its square root, with the sign of the displacement, gives a local analytic coordinate.

Let $\dot x=f(t,x)$ be a scalar real-analytic equation, $T$-periodic in $t$ on a neighborhood of the graph of a $T$-periodic solution $x_*(t)$. Set
\[
 z=x-x_*(t),\qquad g(t,z)=f(t,x_*(t)+z)-\dot x_*(t).
\]
The displacement satisfies $\dot z=g(t,z)$ with $g(t,0)=0$. Write $\mathcal D=\partial_t+g(t,z)\partial_z$. Uniform stability and uniform attraction refer to all initial phases.

\begin{theorem}[Converse criterion for a scalar periodic motion]\label{thm:periodic}
The motion $x_*$ is uniformly Lyapunov stable if and only if there is a real-analytic $T$-periodic $U(t,z)\asymp z^2$ near $z=0$ with $\mathcal D U\le0$. It is uniformly asymptotically stable if and only if such a function exists with $\mathcal D U<0$ for $z\ne0$. In both cases one can choose $U=y(t,z)^2$, where $(t,z)\mapsto(t,y(t,z))$ is a $T$-periodic analytic change of the displacement coordinate with $y(t,0)=0$ and $\partial_z y(t,0)>0$. The function and the change of coordinate are definable in $\R_{\rm an}$ on the compact phase circle times a small displacement interval.
\end{theorem}

\begin{proof}
Let $Z(s;t,z)$ be the displacement after elapsed time $s$, and let $P_t(z)=Z(T;t,z)$. For small initial displacements the solutions are analytic for $0\le s\le T$ on a common neighborhood for all phases. The scalar variational equation gives $\partial_z Z>0$, and $Z(s;t,0)=0$. On the suspended flow with phase $t\bmod T$, integrate the observable $z^2$ over a moving period as in \cite{Massera,Doban}. Differentiating with respect to the initial phase along a solution shifts both integration limits at unit speed. This gives the periodic analytic function and its derivative
\begin{equation}\label{eq:periodic-energy}
 U(t,z)=\int_0^T Z(s;t,z)^2\,ds=z^2 h(t,z),
 \qquad \mathcal D U=P_t(z)^2-z^2 .
\end{equation}
The factor $h$ is analytic, and $h(t,0)=\int_0^T(\partial_z Z(s;t,0))^2\,ds$ has a positive minimum over the phase circle. Thus $U\asymp z^2$.

The transfers from phase zero are increasing analytic diffeomorphisms fixing zero. They conjugate the period maps and preserve the direction of motion toward or away from zero on each side. Since $P_0(z)-z$ is analytic, either $P_0$ is the identity near zero or its displacement has a strict sign on each side for sufficiently small $|z|$. Outward displacement on either side gives instability by iteration. If $P_0$ is the identity, all sufficiently close solutions are periodic and uniform stability follows from continuous dependence over one period. Inward displacement on both sides gives uniform attraction. At phase zero the iterates of both endpoints of a small interval decrease in modulus to zero and bound every intermediate orbit. The phase transfers and the maps over a fraction of a period have uniformly bounded derivatives near $z=0$, so these estimates extend to all phases and to intermediate times. In the stable cases \eqref{eq:periodic-energy} gives the stated weak or strict sign.

Conversely, $U\asymp z^2$ and $\mathcal DU\le0$ yield uniform stability by small sublevel sets. With strict inequality, $\mathcal DU$ has a strictly negative maximum on each compact set $\{\delta\le |z|\le\epsilon\}$ over the phase circle. On a smaller neighborhood this yields a uniform time of entry into any prescribed sufficiently small sublevel and hence uniform attraction. Finally $y=z\sqrt{h(t,z)}$ is the asserted coordinate by the analytic inverse function theorem and compactness. In this coordinate $2y\dot y=P_t(z)^2-z^2$, with $z$ recovered by the inverse change. Definability follows by restricting analytic functions in finitely many charts on the phase circle.
\end{proof}

\section*{Declarations}

\noindent\textbf{Data availability.} This theoretical study did not generate or analyze datasets.

\end{document}